\documentclass[12pt, a4paper]{amsart}
\usepackage{amsmath}
\usepackage{amsthm,graphics,tabularx,amssymb,shapepar}
\usepackage{mathrsfs}
\usepackage{mathtools}
\usepackage{stmaryrd}
\usepackage{fullpage}
\usepackage{enumerate,enumitem}
\usepackage{caption}
\usepackage{tikz-cd}
\usepackage{amscd}
\usepackage[cmyk]{xcolor}
\usepackage{comment}
\excludecomment{review}

\usepackage{hyperref}
\usepackage[
backend=biber,
style=alphabetic,
sorting=nyt,
maxnames=9,
minnames=1,
maxalphanames=99,
]{biblatex}
\makeatletter
\newcommand*{\rom}[1]{\expandafter\@slowromancap\romannumeral #1@}
\makeatother

\newcommand{\BC}{{\mathbb {C}}}
\newcommand{\BD}{{\mathbb {D}}}

\newcommand{\BH}{{\mathbb {H}}}

\newcommand{\BR}{{\mathbb {R}}}

\newcommand{\BZ}{{\mathbb {Z}}}

\newcommand{\CB}{{\mathcal {B}}}

\newcommand{\CE}{{\mathcal {E}}}
\newcommand{\CF}{{\mathcal {F}}}

\newcommand{\CH}{{\mathcal {H}}}

\newcommand{\CP}{{\mathcal {P}}}

\newcommand{\CS}{{\mathcal {S}}}

\newcommand{\RD}{{\mathrm {D}}}

\newcommand{\RO}{{\mathrm {O}}}

\newcommand{\RU}{{\mathrm {U}}}

\newcommand{\alg}{{\mathrm{alg}}}

\newcommand{\CNR}{{\mathrm{CN}}}

\newcommand{\EP}{{\mathrm{EP}}}

\newcommand{\GL}{{\mathrm{GL}}}

\newcommand{\Hom}{{\mathrm{Hom}}}

\newcommand{\Ind}{{\mathrm{Ind}}}
\newcommand{\ind}{{\mathrm{ind}}}

\newcommand{\id}{{\mathrm{id}}}

\newcommand{\Lie}{{\mathrm{Lie}}}

\newcommand{\Mp}{{\mathrm{Mp}}}

\newcommand{\rank}{{\mathrm{rank}}}

\renewcommand{\Re}{{\mathrm{Re}}}

\newcommand{\Rep}{{\mathrm{Rep}}}

\newcommand{\Std}{{\mathrm{Std}}}

\newcommand{\SO}{{\mathrm{SO}}}

\newcommand{\SU}{{\mathrm{SU}}}

\newcommand{\Sym}{{\mathrm{Sym}}}
\newcommand{\Sp}{{\mathrm{Sp}}}

\newcommand{\ab}{{\mathrm{ab}}}

\newcommand{\ov}{\overline}

\newcommand{\lra}{\longrightarrow}

\newcommand{\Trd}{\operatorname{Trd}}

\renewcommand{\det}{\operatorname{det}}

\newcommand{\sgn}{\operatorname{sgn}}

\newcommand{\oH}{\operatorname{H}}

\newcommand{\g}{\mathfrak g}

\renewcommand{\k}{\mathfrak k}
\newcommand{\h}{\mathfrak h}
\newcommand{\p}{\mathfrak p}
\newcommand{\q}{\mathfrak q}
\renewcommand{\a}{\mathfrak a}
\renewcommand{\b}{\mathfrak b}

\newcommand{\n}{\mathfrak n}
\renewcommand{\u}{\mathfrak u}
\renewcommand{\v}{\mathfrak v}

\renewcommand{\l}{\mathfrak l}
\renewcommand{\t}{\mathfrak t}
\newcommand{\s}{\mathfrak s}
\renewcommand{\r}{\mathfrak r}

\newcommand{\m}{\mathfrak m}

\renewcommand{\sl}{\mathfrak s \mathfrak l}

\newcommand{\be}{\begin {equation}}
\newcommand{\ee}{\end {equation}}
\newcommand{\bee}{\begin {equation*}}
\newcommand{\eee}{\end {equation*}}

\newcommand{\fre}{{Fr\'{e}chet }}
\newcommand{\kun}{{K\"{u}nneth }}
\newcommand{\poin}{{Poincar\'{e} }}
\newcommand{\smod}{\CS\mathrm{mod}}

\newcommand{\ta}{\prescript{t}{}{a}}

\newcommand{\one}{\mathbf 1}

\DeclareMathOperator{\otimeshat}{\widehat{\otimes}}
\DeclareMathOperator{\boxtimeshat}{\widehat{\boxtimes}}
\DeclareMathOperator{\Irr}{Irr}

\newcommand{\GammaR}{\Gamma_{\BR}}
\newcommand{\GammaC}{\Gamma_{\BC}}

\usetikzlibrary{matrix}

\newcommand{\fkj}{\mathfrak{j}}
\newcommand{\fky}{\mathfrak{y}}
\newcommand{\iddots}{\reflectbox{$\ddots$}}

\newtheorem{thm}{Theorem}[section]
\newtheorem{cort}[thm]{Corollary}
\newtheorem{lemt}[thm]{Lemma}
\newtheorem{prpt}[thm]{Proposition}

\newtheorem{dfnt}[thm]{Definition}

\theoremstyle{definition}
\newtheorem{example}[thm]{Example}

\theoremstyle{remark}
\newtheorem*{rremark}{Remark}

\begin{document}
\title{Archimedean Homological Theta Lifting for Type II Dual Pairs}

\author[Z. Geng]{Zhibin Geng}
\address{Department of Mathematics and New Cornerstone Science Laboratory, The University of Hong Kong}
\email{gengzb@hku.hk}

\author[K. Wu]{Kaidi Wu}
\address{Department of Mathematics and New Cornerstone Science Laboratory, The University of Hong Kong}
\email{kaidiwu24@connect.hku.hk}

\date{\today}


\begin{abstract}
    In this paper, we study the full theta lifts and their homological aspects for the archimedean Type II dual pairs.
    Firstly, we establish the archimedean rank filtration of the Weil representation and derive an Euler–Poincar\'{e} formula for the homological theta lifting.
    We then show that all higher homological theta lifts vanish when the standard $L$-function of an irreducible representation or its contragredient is holomorphic at a critical point. Under the same condition, we completely determine the full theta lift using the Godement--Jacquet theory.
    Finally, we characterize the quasi-projectivity of the Weil representation.
\end{abstract}

\maketitle

\setcounter{tocdepth}{1}
\tableofcontents

\section{Introduction}
Let $F$ be an archimedean local field and let $\RD$ be a central division algebra over $F$ of dimension $d^2$. 
For positive integers $n,m$, denote by $M_{n,m}$ the space of $n\times m$ matrices with entries in $\RD$.
Let $\operatorname{Nrd}_n:M_{n,n}\to F$ be the reduced norm and denote $\nu_n:=|\operatorname{Nrd}_n|_F$, where $|\cdot|_{F}$ is the normalized absolute value of $F$. 

In this paper, we study full theta lifts and their homological aspects for archimedean Type II dual pairs.
To distinguish the two factors of the dual pair, we set
$$
G_n:=\GL_n(\RD),\qquad G'_m:=\GL_m(\RD).
$$
Then $(G_n, G'_m)$ forms a Type~II dual pair.
Let $S(M_{n,m})$ denote the space of Schwartz functions on $M_{n,m}$.  
The smooth Weil representation $\Omega_{n,m}$ of the dual pair $(G_n, G'_m)$ is realized on $S(M_{n,m})$ by
\[
(\Omega_{n,m}(g,g')\phi)(x)
=
\nu_n(g)^{-\frac{dm}{2}}\nu_m(g')^{\frac{dn}{2}}
\phi(g^{-1}xg'),
\]
where $g\in G_n$, $g'\in G'_m$, $x\in M_{n,m}$, and $\phi \in S(M_{n,m})$.

Denote by $\Irr(G_n)$ the set of equivalence classes of irreducible representations of $G_n$. For $\pi \in \Irr(G_n)$, let $\pi^{\vee}$ denote its contragredient. The coinvariant space
\[
\Theta_{n,m}(\pi) := (\Omega_{n,m} \otimeshat \pi^{\vee})_{G_n}
\]
is called the \emph{full theta lift} of $\pi$ to $G'_m$.
Note that the usual definition of full theta lift is the maximal Hausdorff quotient of this coinvariant space, but it has recently been shown in \cite{GX2026CWtheta} that the above coinvariant space is already Hausdorff.
By Howe's pioneering work \cite{Howe1979thetaseries, Howe1989Remarks, Howe1989TranscendingClassicalInvTheory}, $\Theta_{n,m}(\pi)$ is a Casselman--Wallach representation of $G'_m$. 
When $\Theta_{n,m}(\pi)$ is nonzero, it admits a unique irreducible quotient, which is called the \emph{small theta lift} of $\pi$ and denoted by $\theta_{n,m}(\pi)$.
Moreover, the map $\pi\mapsto\theta_{n,m}(\pi)$ is a bijection between the subsets of $\Irr(G_n)$ and $\Irr(G'_m)$ consisting of representations with nonzero full theta lifts. This bijection is known as the \emph{local theta correspondence}.

The local theta correspondence for archimedean Type~II dual pairs has been explicitly determined in \cite{Moeglin1989ThetaArchimedean, AB1995ExplicitThetaComplex, LiJianShu2003ExplicitQuaternion}.
In these works, the small theta lift is characterized as the
unique irreducible constituent of a certain induced representation
containing a specified $K$-type.
Here, we give a uniform description of the local theta correspondence in terms of the Langlands classification.

\begin{thm}\label{Thm: Intro explicit theta}
Assume that $1 \leq n \leq m$. Let
\[
 \pi= LQ(\pi_1\times\cdots\times\pi_t)
 \in\Irr(G_n),
\]
where the $\pi_i$ are relative discrete series representations of $G_{n_i}$ for $1\leq i\leq t$, with $\sum_{i=1}^t n_i = n$. Then $\theta_{n,m}(\pi)$ is nonzero and
\[
 \theta_{n,m}(\pi) \cong
 LQ\left(
 \pi_1^{\vee}\times\cdots\times\pi_t^{\vee}
 \times\nu_1^{\frac{d(m-n-1)}{2}}
 \times\cdots\times\nu_1^{\frac{d(1-m+n)}{2}}
 \right).
\]
Here, $LQ$ denotes the Langlands quotient obtained after
rearranging the inducing factors in decreasing order of
their exponents, see Subsection~\ref{Subsec: LLC} for the precise definition.
\end{thm}

While the small theta lifts for Type II dual pairs have been explicitly determined, the structure of full theta lifts is much less understood. 

It is natural to ask when a nonzero full theta lift is irreducible and, more generally, how to determine its structure.
Besides being of interest in their own right, these questions
also arise naturally in the study of branching laws and periods.
In this context, seesaw duality \cite{Prasad1996seesaw} provides a useful tool for relating one multiplicity problem to another.
For instance, it has been used to relate Fourier--Jacobi models to Bessel models in the local Gan--Gross--Prasad conjecture \cite{GI2016GGPtheta, Atobe2018GGP, Xue2024FJ, Xue20Bessel, CCZ2026FJ}, to compare local Galois periods \cite{Zhang2026Galois, PWZ2026Galois}, and to relate twisted Shalika periods to linear periods \cite{Gan2019Theta, geng2025Shalika, Lu26Shalika}.
Since it is the full theta lift that enters the seesaw identity, its structure is particularly useful in transferring multiplicity results. Furthermore, in the study of homological branching laws (see \cite{Wu26casselman}), higher homological theta lifts naturally enter into the homological seesaw identities. It is therefore useful to know when these higher homological theta lifts vanish.

\subsection{Homological theta lifts}
A homological approach to theta lifting was initiated by
Adams--Prasad--Savin \cite{APS2017EP} in the non-archimedean setting.
Let $\Rep_{G_n}^{\mathrm{CW}}$ be the category of Casselman–Wallach representations of $G_n$.
In the archimedean setting, it has recently been shown in \cite{GX2026CWtheta} that, for every $\pi \in \Rep_{G_n}^{\mathrm{CW}}$, the Schwartz homology groups
\[
\oH_i^{\CS}(G_n,\Omega_{n,m}\otimeshat\pi)
\]
are Casselman--Wallach representations of $G'_m$ and vanish when $i$ is sufficiently large. 
In particular, one can define the Euler--\poin characteristic
\[
\EP_{G_n}(\Omega_{n,m}\otimeshat\pi)
:=
\sum_{i\geq0}(-1)^i \oH_i^{\CS}(G_n,\Omega_{n,m}\otimeshat\pi)
\]
in the Grothendieck group of $\Rep_{G'_m}^{\mathrm{CW}}$.

Our first main result is the following Euler--\poin formula for homological theta lifting.
The proof is based on the archimedean rank filtration of the
Weil representation introduced in Subsection~\ref{Subsec: rank filtration}.

\begin{thm}[{Theorem~\ref{Thm: rank EP}}]\label{Intro: EP}
    Let $\pi$ be a Casselman-Wallach representation of $G_n$.
    In the Grothendieck group of $\Rep_{G'_m}^{\mathrm{CW}}$, we have 
        \begin{equation*}
            \EP_{G_n}(\Omega_{n,m} \otimeshat \pi)=\begin{cases}
                0, & n>m; \\
               \mathbf{1}_{m-n} \times\pi &n\leq m.
            \end{cases}
        \end{equation*}
\end{thm}

Based on the above Euler--\poin formula, it is natural to ask when the higher homological theta lifts vanish.
In their study of full theta lifts for equal-rank Type II dual pairs, Fang–Sun–Xue \cite{FSX2018godement} established a close connection between the structure of full theta lifts and the holomorphy of Godement–Jacquet $L$-functions.
In the non-archimedean setting, Chen--Li--Long--Tang--Zou \cite{ChenRui2025homologicaltheta} recently related the holomorphy of these $L$-functions to the vanishing of higher Ext groups.
Our next results give a sufficient condition for the vanishing of higher homological theta lifts in terms of these $L$-functions and determine the full theta lifts under this condition.

For $\pi\in\Irr(G_n)$, let $L(s,\pi)$ be its standard local $L$-function. For the ordered pair $(n,m)$, let
\[
s_0:=\frac{d(m-n)+1}{2}.
\]

\begin{thm}[{Theorem~\ref{Thm: GJ irr higher vanishing}}]\label{Intro: higher vanish}
    Assume $n \leq m$. Let $\pi$ be an irreducible representation of $G_n$. If $L(s,\pi)$ or $L(s,\pi^{\vee})$ is holomorphic at $s_0$, then 
    \[
    \oH^{\CS}_i(G_n,\Omega_{n,m} \otimeshat \pi)=0, \quad \forall i \geq 1.
    \]
\end{thm}

Together with the Euler--\poin formula, this vanishing theorem determines the full theta lift at the Grothendieck group level. To determine the representation itself, we construct intertwining maps using normalized Godement--Jacquet zeta integrals. Under the same hypothesis, we obtain the following explicit description of the full theta lifts.

\begin{thm}[{Theorem~\ref{big theta upwards, thm}}]\label{Intro: full theta}
    Assume $n \leq m$. Let $\pi$ be an irreducible representation of $G_n$. If $L(s,\pi)$ or $L(s,\pi^{\vee})$ is holomorphic at $s_0$, then 
    \[
    \Theta_{n,m}(\pi) \cong \begin{cases}
        \mathbf{1}_{m-n}\times \pi^{\vee}, & \text{ if } L(s,\pi) \text{ is holomorphic at }s_0;  \\
        \pi^{\vee}\times \mathbf{1}_{m-n},  & \text{ if } L(s,\pi^{\vee}) \text{ is holomorphic at }s_0 .
    \end{cases}
    \]
    Moreover, if $L(s,\pi)$ and $L(s,\pi^{\vee})$ are both holomorphic at $s_0$, then 
    $$\Theta_{n,m}(\pi) \cong \mathbf{1}_{m-n}\times \pi^{\vee} \cong \pi^{\vee}\times \mathbf{1}_{m-n}$$
    is irreducible.
\end{thm}

On the other hand, when $n > m$, the Euler--\poin formula implies that the higher Schwartz homology groups cannot all vanish whenever the full theta lift is nonzero.

To treat this case, we apply Theorem~\ref{Intro: full theta} to the upward theta lift from $G'_m$ to $G_n$, for which the critical point is $\frac{d(n-m)+1}{2}=1-s_0$. Combining this with a homological reduction along a maximal parabolic subgroup of $G_n$, we study the irreducibility of nonzero downward full theta lifts and compute all higher homological theta lifts under suitable holomorphy assumptions.

\begin{thm}[{Theorem~\ref{theta downward thm}}]\label{theta downward, intro, thm}
    Assume $n > m$. Let $\pi$ be an irreducible representation of $G_n$ such that $\sigma := \theta_{n,m}(\pi) \neq 0$.
    If at least one of $L(s,\sigma)$ and $L(s,\sigma^\vee)$ is holomorphic at both $s_0$ and $1-s_0$, then
    \[
        \Theta_{n,m}(\pi) \cong \sigma.
    \]
    Moreover, if $L(s,\sigma)$ and $L(s,\sigma^{\vee})$ are both holomorphic at $1 - s_0$ and at least one of them is holomorphic at $s_0$, then
    \[
        \oH^{\CS}_i(G_n, \Omega_{n,m} \otimeshat \pi^{\vee}) \cong \sigma \otimes \oH^{\CS}_i(G_{n-m}, \mathbf{1}_{n-m}), \quad \forall i \geq 0.
    \]
\end{thm}

\subsection{Projectivity of Weil representations}
Having established the vanishing of higher homological theta lifts under the holomorphy conditions, we further study when such vanishing holds for all Casselman–Wallach representations. To this end, we introduce the following notion of quasi-projectivity.

\begin{dfnt}\label{Def: quasiproj}
    Let $V$ be a smooth \fre $G_n$-representation of moderate growth. We say that $V$ is \emph{$G_n$-quasi-projective} if, for every $\pi \in \Rep^{\mathrm{CW}}_{G_n}$,
    \[
        \oH_i^{\CS}(G_n,\; V \otimeshat \pi) = 0, \qquad \forall i \geq 1.
    \]
\end{dfnt}

Our final main result provides a complete characterization of the quasi-projectivity of the Weil representation.

\begin{thm}[{Theorem~\ref{Thm: quasi-projectivity}}]\label{Intro: projectivity}
    The Weil representation $\Omega_{n,m}|_{G_n}$ is $G_n$-quasi-projective if and only if $m \geq 2n - 1$.
\end{thm}

The same bound also characterizes the projectivity of the Weil
representation for non-archimedean Type~II dual pairs (see \cite[Theorem~1.10]{ChenRui2025homologicaltheta}).

\subsection{Applications}
In the study of branching laws, one is often led to ask whether a given representation is irreducible or has an irreducible socle.
For instance, the irreducibility of full theta lifts is useful in applications of seesaw duality.
Another example comes from the study of quotient branching laws for $p$-adic general linear groups, where the socle irreducibility of certain parabolically induced representations plays an important role \cite{chan2025construction1,chan2025construction2,chan2026construction}.

As applications of Theorems~\ref{Intro: higher vanish} and~\ref{Intro: full theta}, we obtain some results in these directions for generic and essentially tempered representations.
The key observation is that these representations automatically satisfy the holomorphy condition at $s_0$, under a mild parity condition in the real generic case (the assumption~\eqref{assum on m} in Subsection~\ref{Subsec: application}).
We have the following theorem, which generalizes \cite[Theorem~1.7]{FSX2018godement} from the equal-rank case to the case $n \leq m$.

\begin{thm}[{Theorem~\ref{big theta for generic and tempered thm}}]\label{big theta for generic and tempered thm, intro}
    Assume $n \leq m$. Let $\pi$ be an irreducible representation of $G_n$ that is either generic (under assumption~\eqref{assum on m}) or essentially tempered. Then
    \[
        \oH_i^{\CS}(G_n, \Omega_{n,m}\widehat{\otimes} \pi) = 0 \quad \text{for all } i > 0.
    \]
    Moreover, at least one of the following two cases holds:
    \begin{equation*}
        \begin{cases}
            \Theta_{n,m}(\pi) \cong \mathbf{1}_{m-n}\times \pi^{\vee}, & \text{if } L(s,\pi) \text{ is holomorphic at } s_0;\\
            \Theta_{n,m}(\pi) \cong \pi^{\vee}\times \mathbf{1}_{m-n}, & \text{if } L(s,\pi^{\vee}) \text{ is holomorphic at } s_0.
        \end{cases}
    \end{equation*}
\end{thm}

Combining this theorem with the multiplicity-one property of full theta lifts \cite{geng2026multiplicity}, we obtain the following criterion for the socle and cosocle irreducibility of parabolically induced representations.

\begin{cort}[{Corollry~\ref{socle irr coro}}]
  Assume $n< m$. Let $\pi$ be an irreducible representation of $G_n$ that is either generic (under assumption~\eqref{assum on m}) or essentially tempered. Let $\chi$ be a character of $F^{\times}$, which we also regard as a character of $G_{k}$ via the reduced norm for any $k \in \BZ_{> 0}$. 
  Then the following assertions hold for the induced representations $\chi\times\pi$ and $\pi\times\chi$ of $G_m$.
    \begin{enumerate}
        \item If $L(s,\chi\otimes\pi^\vee)$ is holomorphic at $s_0$, then $\chi\times\pi$ is cosocle irreducible and $\pi\times\chi$ is socle irreducible.

        \item If $L(s,\chi^{-1}\otimes\pi)$ is holomorphic at $s_0$, then $\pi\times\chi$ is cosocle irreducible and $\chi\times\pi$ is socle irreducible.
    \end{enumerate}
    Moreover, at least one of the above two holomorphy
    conditions is satisfied.
\end{cort}

We remark that in the $p$-adic case, a general criterion for socle and cosocle irreducibility is provided in~\cite{lapid2016parabolic} via a detailed analysis of Jacquet modules, which is not directly applicable to the Archimedean case.

\subsection{Strategy of the proofs}
We now briefly outline the main ideas of our proofs.

In Subsection~\ref{Subsec: rank filtration}, we introduce the archimedean rank filtration of the Weil representation, which serves as a general tool for studying theta lifting for Type~II dual pairs.
In the archimedean setting, due to the presence of the transverse derivatives, the filtration is indeed infinite.
Using the rank filtration, we derive the Euler--\poin formula in Theorem~\ref{Intro: EP}.
By analyzing the action of the center of a suitable Levi subgroup, we show that the associated Schwartz homology vanishes for all but finitely many graded pieces. Moreover, no stratum of rank strictly less than $n$ contributes to the Euler--\poin characteristic. The desired formula then follows from an explicit computation for the open orbit of matrices of rank $n$ when $n\leq m$.

The proof of Theorem~\ref{Intro: higher vanish} relies on a different filtration of the Weil representation, namely, the parabolic stable filtration introduced in \cite{GX2026CWtheta}.
The key ingredient is an inductive formula for homological theta lifting (Proposition~\ref{Prop: GJ discrete series and ind}). More precisely, assume that $1\leq t\leq n\leq m$.
Let $\tau$ be a relative discrete series representation of $G_t$ and let $\sigma$ be a Casselman--Wallach representation of $G_{n-t}$. Assuming that $L(s,\tau)$ is holomorphic at $s_0$, we show that
\[
\oH_i^{\CS}(G_n,\Omega_{n,m}\otimeshat(\tau\times\sigma))\cong
\tau\times\oH_i^{\CS}(G_{n-t},\Omega_{n-t,m-t}\otimeshat\sigma), \quad \forall \ i \geq 0.
\]
The main observation is that the holomorphy of $L(s,\tau)$ at $s_0$ implies the vanishing of the Schwartz homology of all graded pieces supported on the boundary.
The general case then follows by embedding an irreducible representation into its costandard module and applying a descending induction on the homological degree, together with the divisibility property of Godement--Jacquet $L$-functions (Proposition~\ref{Prop: L factor divisibility}).

We now turn to Theorem~\ref{Intro: full theta}. Our proof is based on the property of Godement--Jacquet zeta integrals and Howe duality.
Assume that $n\leq m$ and let $\pi\in\Irr(G_n)$.
Suppose that $L(s,\pi)$ is holomorphic at $s_0$. Let $U_n$ be the open orbit of matrices of rank $n$ in $M_{n,m}$.
The key observation is the following commutative diagram
\[
\begin{tikzcd}[row sep=large, column sep=large]
\bigl(\xi_{n,m}\otimes S(U_n)\otimeshat\pi^\vee\bigr)_{G_n}
\ar[r,"i"]
\ar[dr,swap,"{\frac{1}{L(s_0,\pi)}\overline B}"]
& \Theta_{n,m}(\pi)
\ar[d,"\overline Z^\circ"]\\
& \mathbf{1}_{m-n}\times\pi^\vee.
\end{tikzcd}
\]
Here $i$ is induced by the natural inclusion $S(U_n)\hookrightarrow S(M_{n,m})$, $\overline Z^\circ$ is constructed from the normalized Godement--Jacquet zeta integral, and $\overline B$ is the isomorphism obtained from the open piece of the rank filtration.
Consequently, $\mathbf{1}_{m-n}\times\pi^\vee$ is a direct summand of $\Theta_{n,m}(\pi)$. Howe duality then implies that these two representations are isomorphic.
The other case follows from the MVW-involution. When both $L$-functions are holomorphic at $s_0$, the irreducibility follows from the multiplicity-one property of the small theta lift in the full theta lift \cite{geng2026multiplicity}.

We remark that this argument works uniformly in both the archimedean and non-archimedean settings and does not rely on the Euler--\poin formula or the vanishing of higher homological theta lifts. Moreover, unlike the approach in~\cite{ChenRui2025homologicaltheta}, it does not depend on the socle irreducibility of parabolically induced representations~\cite{lapid2016parabolic}, which, to the best of our knowledge, is unknown in the archimedean case.

Finally, the proof of Theorem~\ref{Intro: projectivity} involves an interplay between smooth and algebraic theta lifting.
When $m\geq 2n-1$, using arguments similar to those in \cite{Lang2020ProjectiveWeilRep}, we first establish the projectivity of the algebraic Weil representation.
We then deduce the quasi-projectivity of the smooth Weil representation using the comparison between algebraic and smooth full theta lifts for standard modules and the associated long exact sequence.

For the other direction, when $n>m$, the non-quasi-projectivity follows directly from the Euler--\poin formula in Theorem~\ref{Thm: rank EP}.
When $n\leq m\leq 2n-2$, we return to the rank filtration and show that
\[
\oH_1^{\CS}
(G_n,\Omega_{n,m}\otimes\chi_{n,m})\neq0
\]
for a suitable character $\chi_{n,m}$ of $G_n$.

\subsection{Organization of the paper}
The paper is organized as follows.
In Section~\ref{Sec: Preliminaries}, we recall preliminaries on the local Langlands correspondence, Schwartz homology and Godement--Jacquet zeta integrals.
In Section~\ref{Sec: hom theta}, we describe two filtrations on the Weil representation, establish the Euler--\poin formula and study the compatibility of homological theta lifting with the MVW-involution.
In Section~\ref{Sec: alg theta}, we deal with algebraic theta lifting. We study the explicit theta correspondence and prove a comparison result between algebraic and smooth full theta lifts.
Then in Section~\ref{Sec: GJ hom theta}, we study the relation between Godement--Jacquet $L$-functions and homological theta lifting, together with some applications.
In Section~\ref{Sec: projective Weil rep}, we characterize the quasi-projectivity of the Weil representation.
Finally, in Appendix~\ref{com-app}, we prove some results on branching laws for compact classical groups, which are needed in Section~\ref{Sec: alg theta}.

\subsection*{Notation and conventions}
For a Lie group $G$, we denote its real and complexified Lie algebras by $\g_{\BR} := \Lie(G)$ and $\g := \g_{\BR} \otimes_{\BR} \BC$, respectively. More generally, for a real vector space or a real vector bundle $V$, we denote its complexification by $V_{\BC}:= V \otimes_{\BR} \BC$.

We write $dg$ for a right-invariant Haar measure on $G$, normalized to have total volume $1$ when $G$ is compact. The modular character of $G$ is denoted by $\delta_G$.

For a Nash manifold $X$ and a Nash vector bundle $\CE$ over $X$, we use $S(X)$ to denote the space of Schwartz functions on $X$ and use $S(X,\CE)$ to denote the space of Schwartz sections of $\CE$.

For a Casselman--Wallach representation $\pi$ of a real reductive group, we denote by $\pi^{\alg}$ its underlying Harish-Chandra module. We write $\ind$ for unnormalized Schwartz induction and $\Ind$ for normalized parabolic induction.

\subsection*{Acknowledgments}
ZG and KW thank Professors Xuhua He and Binyong Sun for their constant support and encouragement. They also thank Rui Chen for helpful discussions. KW is grateful to Hongfeng Zhang for valuable conversations regarding the material in the appendix.

ZG and KW are partially supported by the New Cornerstone Science Foundation through the New Cornerstone Investigator Program awarded to Professor Xuhua He. KW is also supported by the National Natural Science Foundation of China (Project No. 123B1004).

\subsection*{Declaration of AI use}
The main ideas, questions, and direction of this work were developed by the authors.
During the preparation of this manuscript, the authors used ChatGPT for converting handwritten notes into LaTeX, polishing, and proofreading. The authors have verified all mathematical statements, proofs, and references and take full responsibility for the contents of the paper.

\section{Preliminaries}\label{Sec: Preliminaries}

\subsection{Local Langlands correspondence for general linear groups}\label{Subsec: LLC}
In this subsection, we recall basic facts about the local Langlands correspondence for $\GL_{n}(\RD)$, $n \in \BZ_{\geq 1}$. For a general reference, see \cite{Knapp1994LLC, Moeglin1997LLC, BR2010LLC} and \cite[Appendix]{Jacquet2009RankinSelberg}.

Let $\Irr(G_n)$ be the set of equivalence classes of irreducible representations of $G_n$, and write $\pi^\vee$
for the contragredient of $\pi$.
For representations $\pi_i$ of $G_{n_i}$ with $\sum_i n_i=n$, write
\[
  \pi_1\times\cdots\times\pi_r
  :=\Ind_{P_{n_1,\ldots,n_r}}^{G_n}
       (\pi_1\boxtimeshat\cdots\boxtimeshat\pi_r)
\]
for the normalized parabolic induction, where $P_{n_1,\ldots,n_r}$ is the standard parabolic subgroup of $G_n$ with Levi subgroup $G_{n_1}\times\cdots\times G_{n_r}$.

We first review the Langlands classification of irreducible representations of $G_n$.
The characters of $\BC^{\times}$ can be uniquely written as 
$$\chi_{k,\lambda}^{\BC}(z) := (\frac{z}{\sqrt{z \bar{z}}})^k |z|_{\BC}^{\lambda}, \quad k \in \BZ,\ \lambda \in \BC,$$ 
the characters of $\BR^{\times}$ can be uniquely written as 
$$\chi_{k,\lambda}^{\BR}(t) := \sgn^k(t) |t|_{\BR}^{\lambda}, \quad k \in \{0,1\},\ \lambda \in \BC.$$
Note that $\BH^\times = \BR_{>0} \times \SU(2)$. For $k \in \BZ_{\geq 1}$, let $\tau_{k,0} :=\BC \boxtimes \Sym^{k-1}(\BC^2)$.
Every irreducible representation of $\BH^\times$ can be uniquely written as 
\[
\tau_{k,\lambda}= \tau_{k,0} \otimes \nu_1^\lambda, \quad k \in \BZ_{\geq 1},\ \lambda \in \BC.
\]

For $k \in \BZ_{\geq 1}$, we write $D_k$ for the discrete series of $\GL_2(\BR)$ with central character $\sgn^{k+1}$, whose minimal $K$-type has highest weight $(k+1)$. Then for $\lambda \in \BC$, we denote $$D_{k,\lambda} := D_k \otimes \nu_2^{\lambda}.$$
Denote the set of relative discrete series of $\GL_2(\BR)$ by 
$$\Irr_{\mathrm{rd}} (\GL_2(\BR)) := \{D_{k,\lambda} \mid k \in \BZ_{\geq 1}, \lambda \in \BC \}.$$

Define
\[
  \Irr_{\mathrm{rd}}^{\RD}:=
  \begin{cases}
    \Irr(\BR^\times)\sqcup
      \Irr_{\mathrm{rd}}\bigl(\GL_2(\BR)\bigr),&\RD=\BR,\\[2pt]
    \Irr(\BC^\times),&\RD=\BC,\\[2pt]
    \Irr(\BH^\times),&\RD=\BH.
  \end{cases}
\]
This is precisely the set of equivalence classes of relative discrete series of the groups $G_a$, $a\geq1$. For $\delta \in \Irr_{\mathrm{rd}}^{\RD}$, define its exponent by $e(\delta) :=\Re\lambda$.

Let $\delta_i\in\Irr_{\mathrm{rd}}^{\RD}$ be a relative discrete series of $G_{a_i}$ for $1\leq i\leq r$, with $\sum_i a_i=n$.
The induced representation $\delta_1\times\cdots\times\delta_r$ is called a \emph{standard module} if $e(\delta_1)\geq\cdots\geq e(\delta_r)$.
The celebrated Langlands classification states that, for each irreducible representation $\pi$ of $G_n$, there exists a unique standard module $\delta_1 \times \cdots \times \delta_r$ (up to permutation of $i,j \in \{1,\cdots,r\}$ with $e(\delta_i)=e(\delta_j)$) such that $\pi$ is the unique irreducible quotient of $\delta_1 \times \cdots \times \delta_r$. If this is the case, we call $\pi$ the Langlands quotient of $\delta_1 \times \cdots \times \delta_r$, and denote 
$$\pi := LQ(\delta_1\times \cdots \times \delta_r).$$ 

More generally, we use the notation $LQ(\delta_1\times\cdots\times\delta_r)$ even when the exponents of the inducing factors are not in decreasing order.
In this case, it denotes the Langlands quotient of the standard module obtained by rearranging the inducing factors in decreasing order of their exponents.

Next, we review the classification of irreducible representations of the Weil groups. Recall that the Weil groups are $W_{\BC}:=\BC^\times$ and
\[
  W_{\BR}: =\BC^\times\sqcup\BC^\times j,
  \qquad j^2=-1,\quad jzj^{-1}=\bar z.
\]
The reciprocity homomorphisms $r_F:W_F\to F^\times$ are given by
$r_{\BC}=\id$ and
\[
  r_{\BR}(z)=z\bar z\quad(z\in\BC^\times),\qquad
  r_{\BR}(j)=-1,
\]
which identify $W_F^{\ab}$ with $F^\times$.
Every irreducible representation of $W_{\BC}$ is a character $\chi^{\BC}_{k,\lambda}$.
Any irreducible representation of $W_{\BR}$ is at most 2-dimensional. They are precisely the one-dimensional representations $\xi_{\epsilon,\lambda}:= \chi^{\BR}_{\epsilon,\lambda}\circ r_{\BR}$ and the two-dimensional representations
\[
  \rho_{k,\lambda}
    :=\Ind_{W_{\BC}}^{W_{\BR}}\chi^{\BC}_{k,\lambda},
  \qquad k\geq1,\quad\lambda\in\BC.
\]
Denote by $\Phi(W_F,N)$ the set of the equivalence classes of $N$-dimensional semisimple representations of $W_F$.

For $\RD=F$, let $\Phi_{\RD}(n)=\Phi(W_F,n)$. For $\RD=\BH$, let
$\Phi_{\BH}(n)\subset\Phi(W_{\BR},2n)$ consist of representations whose irreducible direct summands are all two-dimensional.
The local Langlands correspondence is a bijection
\[
  \Irr(G_n)\longrightarrow\Phi_{\RD}(n),\qquad
  \pi\longmapsto\phi_\pi,
\]
defined as follows.
For the relative discrete series in $\Irr_{\mathrm{rd}}^{\RD}$, it is defined by
\[
\phi_{\chi^{\BR}_{\epsilon,\lambda}}:=\xi_{\epsilon,\lambda},\ \
  \phi_{\chi^{\BC}_{k,\lambda}}:=\chi^{\BC}_{k,\lambda},\ \
  \phi_{D_{k,\lambda}}:=\rho_{k,\lambda},\ \
  \phi_{\tau_{k,\lambda}}:=\rho_{k,\lambda}.
\]
For the Langlands quotient $\pi= LQ(\delta_1 \times \cdots \times \delta_r)$, we define
\[
  \phi_\pi :=\bigoplus_{i=1}^{r}\phi_{\delta_i}.
\]
The representation $\phi_{\pi}$ is called the $L$-parameter of $\pi$.

Now we introduce the local $L$-functions of $W_F$-representations. Let
\[
  \GammaR(s)=\pi^{-\frac{s}{2}}\Gamma(\frac{s}{2}),\qquad
  \GammaC(s)=2(2\pi)^{-s}\Gamma(s).
\]
For irreducible $W_F$-representations, the local factors are defined to be
\begin{equation}\label{Eq: LLC Weil L factors}
\begin{aligned}
  L(s,\xi_{\epsilon,\lambda})  &:=\GammaR(s+\lambda+\epsilon),\\
  L(s,\chi^{\BC}_{k,\lambda})  &:=\GammaC(s+\lambda+\frac{|k|}{2}),\\
  L(s,\rho_{k,\lambda})  &:=\GammaC(s+\lambda+\frac{|k|}{2}).
\end{aligned}
\end{equation}
For a semisimple $W_F$-representation $\phi=\bigoplus_i\phi_i$ with irreducible direct summands $\phi_i$, we define
\[
L(s,\phi):=\prod_iL(s,\phi_i).
\]

\subsection{Schwartz homology}
The theory of Schwartz homology is developed in \cite{CHEN2021108817}. In this subsection, we introduce the necessary tools that will be used in our subsequent proof. We refer the readers to \cite{CHEN2021108817} for more details.

Let $G$ be an almost linear Nash group. Denote by $\CS\mathrm{mod}_G$ the category of smooth \fre representations of $G$ of moderate growth.
For $V \in \CS\mathrm{mod}_G$, consider the space of $G$-coinvariants 
$$V_G := V/(\sum_{g \in G}(g-1)\cdot V),$$
which is given the quotient topology and becomes a locally convex (not necessarily Hausdorff) topological vector space.
In \cite{CHEN2021108817}, the Schwartz homology groups $\oH^\CS_i(G,-)$ are introduced so that
$$\oH^\CS_0(G,V)\cong V_G,$$
and each $\oH^\CS_i(G,V)$ is naturally a locally convex (not necessarily Hausdorff) topological vector space. 
This homology theory possesses the following favorable properties.

\begin{prpt}[Shapiro's Lemma, {\cite[Theorem 7.5]{CHEN2021108817}}]\label{Prop: Shapiro Lem}
    Let $H$ be a Nash subgroup of $G$ and $V \in \CS\mathrm{mod}_H$.  Then for all $i\in \BZ_{\geq 0}$, there is an identification of topological vector spaces
$$
\oH_{i}^\CS(G,  (\ind_H^G (V \otimes \delta_H))\otimes \delta_G^{-1}) \cong \oH_{i}^\CS(H, V).
$$
\end{prpt}

\begin{prpt}[{\cite[Theorem 7.7]{CHEN2021108817}}]\label{Prop: homology comparison}
For every representation $V$ in $\CS\mathrm{mod}_{G}$ and every $i\in \BZ_{\geq 0}$, there is an identification of topological vector spaces
\[
\oH^{\CS}_{i}(G, V) \cong \oH_{i}(\g, K; V).
\]
Here and henceforth, for $V \in \CS\mathrm{mod}_{G}$, $\oH_{*}(\g, K; V)$ denotes the homology groups of the Koszul complex
\[
\cdots \rightarrow (\wedge^{l+1}(\g/\k) \otimes V)_{K}
\rightarrow (\wedge^{l}(\g/\k) \otimes V)_{K}
\rightarrow (\wedge^{l-1}(\g/\k) \otimes V)_{K}
\rightarrow\cdots
\]
\end{prpt}

\begin{prpt}[{\cite[Corollary 7.8]{CHEN2021108817}}]
Every short exact sequence 
$$0\rightarrow V_{1}\rightarrow V_{2}\rightarrow V_{3}\rightarrow 0$$
in the category 
$\CS\mathrm{mod}_{G}$ yields a long exact sequence
\[
\cdots \rightarrow\oH^{\CS}_{i+1}(G, V_{3})\rightarrow\oH^{\CS}_{i}(G, V_{1})\rightarrow\oH^{\CS}_{i}(G, V_{2})\rightarrow \oH^{\CS}_{i}(G, V_{3})\rightarrow\cdots
\]
of (not necessarily Hausdorff)  locally convex topological vector spaces.
\end{prpt}

We will frequently use the \kun formula and the Hochschild--Serre spectral sequence for Schwartz homology.

\begin{prpt}[\kun formula, {\cite[Proposition 3.8]{geng2025Shalika}}]
    Let $G_1$ and $G_2$ be two almost linear Nash groups.
    Assume $V_i \in \CS\mathrm{mod}_{G_i}$, $i = 1,2$, are both NF-spaces. If for all $j \in \BZ_{\geq 0}$, $\oH^{\CS}_{j}(G_i, V_i)$ are NF-spaces, then there is an isomorphism
    $$
    \oH^{\CS}_m(G_1 \times G_2, V_1 \otimeshat V_2) \cong \bigoplus_{p+q=m} \oH^{\CS}_p(G_1, V_1) \otimeshat \oH^{\CS}_q(G_2, V_2), \quad \forall \ m \in \BZ_{\geq 0},
    $$
    as topological vector spaces. In particular, $\oH^{\CS}_m(G_1 \times G_2, V_1 \otimeshat V_2)$ is an NF-space. 
    Here and below, an NF-space means a nuclear Fr\'echet space.
\end{prpt}

\begin{prpt}[Hochschild-Serre spectral sequence for nilpotent normal subgroups, {\cite[Proposition 3.9]{geng2025Shalika}, \cite[Lemma 2.15]{wu2025BZfiltration}}]
    Let $H = L \ltimes N$ be an almost linear Nash group with $N$ being a nilpotent normal subgroup. Let $V \in \CS\mathrm{mod}_H$. If for all $j \in \BZ_{\geq 0}$, $\oH^{\CS}_{j}(N, V) \in \CS\mathrm{mod}_L$, then there exists a convergent first quadrant spectral sequence:
    $$
    E^2_{p,q} = \oH^{\CS}_{p}(L, \oH^{\CS}_{q}(N, V)) \implies \oH^{\CS}_{p+q}(H ,V).
    $$
    Furthermore, assume $V \in \smod_{G \times H}$,
    if for all $p,q \in \BZ_{\geq 0}$, $\oH^{\CS}_{p}(L, \oH^{\CS}_{q}(N, V))$ are Casselman--Wallach representations of $G$, then so is $\oH^{\CS}_{i}(H ,V)$ for all $i \in \BZ_{\geq 0}$.
\end{prpt}

We next recall a result on the compatibility of Schwartz homology with Schwartz induction.

\begin{lemt}[{\cite[Lemma 3.11]{GX2026CWtheta}}]\label{Lem: homology commute ind}
    Let $G, H$ be two almost linear Nash groups, with $H$ acting on $G$ by Nash automorphisms. Let $P$ (resp. $Q$) be a Nash subgroup of $G$ (resp. $H$), and assume that $P$ is stable under the action of $Q$. Take $\pi \in \smod_{Q \ltimes P}$. Assume that $\oH^{\CS}_{i}(P, \pi \otimes \delta_{Q \ltimes G/Q \ltimes P})$ is Hausdorff for all $i \geq 0$. Then for all $i \geq 0$, there is an identification in $\smod_H$
    $$
    \oH^{\CS}_{i}(G, \ind^{H \ltimes G}_{Q \ltimes P}\pi) \cong \ind^H_Q \oH^{\CS}_{i}(P, \pi \otimes \delta_{Q \ltimes G/Q \ltimes P}).
    $$
    Here, $\delta_{Q \ltimes G/Q \ltimes P} := (\delta_{Q \ltimes G})|_{Q \ltimes P} \cdot \delta_{Q \ltimes P}^{-1}$.
\end{lemt}

The following lemma gives a sufficient condition under which Schwartz homology commutes with inverse limits.

\begin{lemt}[{\cite[Lemma 3.12]{GX2026CWtheta}}]\label{Lem: homological filtration}
    Assume that $V \in \smod_{G \times H}$ admits a decreasing filtration by closed $G\times H$-stable subspaces
\[
V =: V_0 \supseteq V_1 \supseteq \cdots \supseteq V_k \supseteq \cdots
\]
such that $V \cong \varprojlim_k V / V_k$. Suppose that:
\begin{enumerate}
    \item For all $i$ and $k$, $\oH^{\CS}_{i}(G, V_k / V_{k+1})$ is a Casselman--Wallach representation of $H$;
    \item There exists an integer $K$ such that for all $k > K$ and all $i$, $\oH^{\CS}_{i}(G, V_k / V_{k+1}) = 0$.
\end{enumerate}
Then, for all $i$, we have a natural topological isomorphism
\[
\oH^{\CS}_{i}(G,  \varprojlim_k V / V_{k}) \;\cong\;  \varprojlim_k \, \oH^{\CS}_{i}(G, V / V_{k}),
\]
and the space on either side is a Casselman--Wallach representation of $H$.

\end{lemt}

We conclude this subsection by recalling a lemma concerning the action on coinvariant spaces.

\begin{lemt}\label{Lem: GL action on coinv}
    Let $\RD = \BR, \BC$ or $\BH$, and set $G := \GL_n(\RD)$. Then $S(G)$ carries the natural left and right translation actions of $G \times G$. 
    Write $G_l$ for the subgroup $G \times \{1\}$ of $G \times G$.
    For $\pi \in \smod_G$, we have
    $$
    (S(G) \otimeshat \pi)_{G_l} \cong \pi,
    $$
    as representations of $G$.
\end{lemt}

\begin{proof}
This is proved in \cite[Lemma~2.5]{FSX2018godement}.
For later use, we record explicitly the integral realizing this isomorphism, which is induced by
\[
S(G)\otimeshat\pi\longrightarrow\pi,\qquad
f\otimes v\longmapsto\int_G f(g)\pi(g^{-1})v\,dg.
\]
\end{proof}

\subsection{Godement--Jacquet local zeta integral}
In this subsection, we recall some basic properties of the Godement--Jacquet local zeta integrals.

Let $\pi$ be an irreducible representation of $G_n$.
For $\Phi\in S(M_{n,n})$, $\lambda\in\pi^\vee$, and $v\in\pi$, the Godement--Jacquet local zeta integral is defined to be 
\[
Z(\Phi,\lambda,v; s)
=\int_{G_n}\Phi(g)\langle\lambda,\pi(g)v\rangle
  \nu_n(g)^{s+\frac{dn-1}{2}}\,dg,
\]
where $dg$ is a fixed Haar measure on $G_n$. Note that if $\Phi\in S(G_n)$, then this integral is absolutely convergent and is holomorphic in the variable $s\in\BC$.

Using these zeta integrals, Godement--Jacquet \cite{GJ1972integral} defined a local $L$-factor attached to $\pi$.
The following proposition identifies this $L$-factor with the standard $L$-factor defined in Subsection~\ref{Subsec: LLC} under the local Langlands correspondence.

\begin{prpt}\label{Prop: GJ LLC compatibility}
Let $\phi_{\pi}$ be the $L$-parameter of $\pi$. The Godement--Jacquet local $L$-factor of $\pi$ is given by
\[
L(s,\pi)=L(s,\phi_\pi).
\]
\end{prpt}

\begin{proof}
For $\RD=\BR$ or $\BC$, this is \cite[Theorem~5.1]{Jacquet1979corvallis}.
For $\RD=\BH$, the argument in \cite[Section~5]{Jacquet1979corvallis} also applies, as explained in the proof of \cite[Theorem~19.1(b)]{BR2010LLC}.
\end{proof}

In particular, $L(s,\pi)$ has no zeros. We recall the following result of Godement--Jacquet, as formulated in \cite[Theorem~2.1]{FSX2018godement}.

\begin{thm}\label{Thm: FSX GJ}
When $\Re(s)$ is sufficiently large, the integral $Z(\Phi,\lambda,v; s)$ is absolutely convergent for all $\Phi$, $\lambda$ and $v$.
Moreover, there is a continuous map
\[
Z^\natural:
S(M_{n,n})\times\pi^\vee\times\pi\times\BC
\longrightarrow\BC,
\]
which is linear in the first three variables and holomorphic in the last, such that
\[
Z^\natural(\Phi,\lambda,v;s)
=\frac{Z(\Phi,\lambda,v; s)}{L(s,\pi)}
\qquad\text{for }\Re(s)\gg0.
\]
For every $s\in\BC$, the trilinear form $Z^\natural(-,-,-;s)$ is nonzero.
\end{thm}

We conclude this subsection by recalling the following divisibility property of local $L$-factors.

\begin{prpt}[{\cite[Subsection~4.4]{Jacquet1979corvallis}, \cite[Corollary~8.9]{GJ1972integral}}]\label{Prop: L factor divisibility}
For $1\leq j\leq r$, let $\sigma_j$ be a relative discrete series representation of $G_{n_j}$.
If $\rho$ is an irreducible subquotient of
$\sigma_1\times\cdots\times\sigma_r$, then
\[
\frac{L(s,\rho)}{\prod_{j=1}^r L(s,\sigma_j)}\in\BC[s].
\]
\end{prpt}

\section{Type II Theta lifting}\label{Sec: hom theta}
In this section, we introduce basic tools in homological theta lifting for Type~II dual pairs.
We first fix the notation for theta lifting, some of which has already been mentioned in the Introduction.
Let $F$ be an archimedean local field and let $\RD$ be a central division algebra over $F$ of dimension $d^2$. Let $\psi:F\to\mathbb{C}^{\times}$ be a non-trivial unitary character of $F$.
For positive integers $n,m$, denote by $M_{n,m}$ the space of $n\times m$ matrices with entries in $\RD$.
Let $\operatorname{Nrd}_n :M_{n,n}\to F$ be the reduced norm and denote $\nu_n:=|\operatorname{Nrd}_n|_F$, where $|\cdot|_{F}$ is the normalized absolute value of $F$. 
Let $\operatorname{Trd}: M_{n,n}\to F$ be the reduced trace.
For $x \in M_{n,m}$, we write $\prescript{t}{}{x}$ for the transpose of $x$ when $\RD = \BR$ or $\BC$, and conjugate transpose of $x$ when $\RD = \BH$.

For $k \geq 1$, denote by $S(G_k)$ the space of Schwartz functions on $G_k$ and let $\rho_k$ be the natural action of $G_k\times G'_k$ on $S(G_k)$:
\[
(\rho_k(g,g')\phi)(x):=\phi(g^{-1}xg'),
\qquad g,x\in G_k,\;g'\in G'_k,\;\phi \in S(G_k).
\]
Let $S(M_{n,m})$ denote the space of Schwartz functions on $M_{n,m}$.  
Denote by $\sigma_{n,m}$ the natural action of $G_n\times G'_m$ on $S(M_{n,m})$, which is given by
\[
(\sigma_{n,m}(g,g')\phi)(x):=\phi(g^{-1}xg'),
\qquad g\in G_n,\;g'\in G'_m,\;x\in M_{n,m},\;\phi \in S(M_{n,m}).
\]
Let $\xi_{n,m}$ be the following character of $G_n\times G'_m$,
\[
\xi_{n,m}(g,g'):=\nu_n(g)^{-\frac{dm}{2}}\,\nu_m(g')^{\frac{dn}{2}}, \qquad g\in G_n,\;g'\in G'_m.
\]
The Weil representation $\Omega_{n,m}$ of the dual pair $(G_n, G'_m)$ is given by
\[
\Omega_{n,m}(g,g'):=\xi_{n,m}(g,g') \otimes \sigma_{n,m}(g,g').
\]

For $0\leq t\leq n$, let $P_{t,n-t}$ (or $P_t$ when no confusion arises) denote the standard parabolic subgroup of $G_n$ attached to the partition $(t,n-t)$.  
We write the Levi decomposition as $P_t=L_t\ltimes N_t$ with $L_t = G_t \times G_{n-t}$.  
Similarly, we define the standard parabolic subgroup $P'_k$ of $G'_m$ for $0\leq k\leq m$.

\subsection{Two filtrations on the Weil representation}

\subsubsection{Parabolic stable filtration}\label{Subsec: parabolic stable Filtration}
In this subsection, we recall a parabolic stable filtration on the Weil representation introduced in \cite[Section 4]{GX2026CWtheta}.

For the rest of this subsection, we fix an integer $0 < t \leq n$.
We write elements of $M_{n,m}$ in column-block form as $\begin{bmatrix} a\\ b \end{bmatrix}$, where $a \in M_{t,m}, b \in M_{n-t,m}$.
For $f\in S(M_{n,m})$, we define the partial Fourier transform in the $M_{t,m}$-variable by
\[
\widehat f\!\begin{pmatrix} a\\ b\end{pmatrix}
:=\int_{M_{t,m}} f\!\begin{pmatrix} x\\ b\end{pmatrix}\,
\psi(\Trd(\ta x))\,dx.
\]
Conjugating the natural action \(\sigma_{n,m}\) by this partial Fourier transform yields an equivalent model $\sigma^*_{n,m}$ of the \(G_n\times G'_m\)-action on \(S(M_{n,m})\).
This realization is more convenient for our purposes.  Below, we record several explicit formulas for \(\sigma^*_{n,m}\).  
\begin{equation}\label{Eq: Type II reductive action}
    \sigma^{*}_{n,m}\left(\begin{bmatrix}
    g_0 & \\ & g_1
    \end{bmatrix},g'\right) f\left(\begin{bmatrix}
    a\\b
    \end{bmatrix}\right) = \nu(g_0)^{dm} \nu(g')^{-dt} f\left(\begin{bmatrix}
    \prescript{t}{}{g}_0 \cdot a \cdot \prescript{t}{}{g'}^{-1}\\g_1^{-1} \cdot b \cdot g'
    \end{bmatrix}\right),
\end{equation}
where $g_0 \in G_t$, $g_1 \in G_{n-t}$, and $g' \in G'_m$.

\begin{equation}\label{Eq: Type II unipotent action}
    \sigma^{*}_{n,m}\left(\begin{bmatrix}
    1&u\\ &1
    \end{bmatrix}, 1\right) f\left(\begin{bmatrix}
    a\\b
    \end{bmatrix}\right) = \psi(\Trd(b \cdot \ta \cdot u)) f\left(\begin{bmatrix}
    a\\b
    \end{bmatrix}\right),
\end{equation}
where $u \in M_{t, n-t}$.

Let $M := M_{n,m}$, and set $e := \min\{t,m\}$. 
For $0 \le i \le e+1$, define
$$
U_i := \left\{
\begin{bmatrix} a \\ b \end{bmatrix} \in M_{n,m} \;\middle|\; \rank(a) \ge i
\right\}.
$$
Then $\{U_i\}$ forms a decreasing sequence of open subsets
\[
M = U_0 \supset U_1 \supset \cdots \supset U_e \supset U_{e+1} = \varnothing,
\]
and thus gives a $P_t \times G'_m$-stable filtration under the action $\sigma^*_{n,m}$
\[
S(M) = S(U_0) \supset S(U_1) \supset \cdots \supset S(U_e) \supset S(U_{e+1}) = \{0\},
\]
For $0 \leq i \leq e$, define
\[
R_i := U_i \setminus U_{i+1} = \left\{
\begin{bmatrix} a \\ b \end{bmatrix} \in M_{n,m}\;\middle|\; \rank(a) = i
\right\},
\]
which is a closed submanifold of $U_i$.
Following Borel's Lemma \cite[Propositions 8.2, 8.3]{CHEN2021108817}, there is a decreasing filtration on $S_{R_i}(U_i) := S(U_i)/ S(U_{i+1})$, denoted by $S_{R_i}(U_i)_k,\ k \in \BZ_{\geq0}$, such that
$$
S_{R_i}(U_i) \cong  \varprojlim_k \, S_{R_i}(U_i)/S_{R_i}(U_i)_k,
$$
with graded pieces
$$
S_{R_i}(U_i)_k / S_{R_i}(U_i)_{k+1} = S(R_i, \Sym^k(\CNR^{U_i}_{R_i})),
$$
where $\CNR^{U_i}_{R_i}$ is the complexified conormal bundle of $R_i$ in $U_i$.

Now we recall the $N_t$-homology groups of all the graded pieces. Denote $\CE_i^k := \Sym^k(\CNR^{U_i}_{R_i})$, and define 
\[
    \n_{t,\BR}^{(i)} := \left\{
    \begin{bmatrix} u_1 \\ 0 \end{bmatrix} \in \n_{t,\BR} = M_{t,n-t}
    \;\middle|\; u_1 \in M_{t-i,n-t} \right\} \subseteq \n_{t,\BR},
\]
with complexification $\n_{t}^{(i)} \subseteq \n_{t}$.

\begin{prpt}[{\cite[Proposition 4.2]{GX2026CWtheta}}]\label{Prop: Type II para filtration homology}
    As a representation of $L_t \times G'_m$,
    \begin{multline*}
        \oH^{\CS}_{j}(N_t, S(R_i, \CE_i^k)) \cong \\
        \ind^{L_t \times G'_m}_{P_{t-i, i} \times G_{n-t} \times P'_{i,m-i}} \bigl(\mu_{t,i} \otimes \rho_i \otimeshat \sigma_{n-t, m-i} \otimeshat \Sym^k((M_{t-i,m-i})_{\BC}^*)\otimes \wedge^j(\n_{t}^{(i)})\bigr).
    \end{multline*}
    Here:
    \begin{itemize}
        \item $G_i \times G'_i$ acts on $\rho_i$;
        \item $G_{n-t} \times G'_{m-i}$ acts on $\sigma_{n-t,m-i}$;
        \item $G_{t-i}\times G'_{m-i}$ acts on $(M_{t-i,m-i})_{\BC}^*$ via
        \[
        ((g_2,g'_4)\cdot P)(X)
        = P\bigl(\prescript{t}{}{g}_2\,X\,\prescript{t}{}{g'_4}^{-1}\bigr),
        \]
        where $g_2\in G_{t-i}$, $g'_4 \in G'_{m-i}$, $P \in (M_{t-i,m-i})_{\BC}^*$ and $X\in (M_{t-i,m-i})_{\BC}$;
        \item $G_{t-i} \times G_{n-t}$ acts on $\n_{t}^{(i)}$ by the adjoint action;
        \item $\mu_{t,i}$ is the character defined by
            \[\mu_{t,i} =
                \begin{cases}
                \nu^{dm} & \text{on } P_{t-i, i} \\
                \nu^{-dt} & \text{on } P'_{i,m-i} 
                \end{cases}.\]
    \end{itemize}
\end{prpt}

We conclude by highlighting the case when $t \leq m$. In this case, $R_t = U_t$ is an open piece in $M$, and the result is parallel to the non-archimedean case.

\begin{prpt}[{\cite[Proposition 4.3]{GX2026CWtheta}}]\label{Prop: Type II open homology}
    When $t \leq m$, as a representation of $L_t \times G'_m$,
    \[
    \oH^{\CS}_{i}(N_t, S(U_t))
    =
    \begin{cases}
    \ind^{L_t \times G'_m}_{L_t \times P'_t}(\mu_{t,t} \otimes \rho_t \otimeshat \sigma_{n-t, m-t}), & i=0; \\
    0, & i>0.
    \end{cases}
    \]
    Here:
    \begin{itemize}
        \item $G_t \times G'_t$ acts on $\rho_t$;
        \item $G_{n-t} \times G'_{m-t}$ acts on $\sigma_{n-t,m-t}$;
        \item $\mu_{t,t}$ is the character
                \[\mu_{t,t} =
                    \begin{cases}
                    \nu^{dm}, & \text{on } G_{t}; \\
                    \nu^{-dt}, & \text{on } P'_{t}.
                    \end{cases}\]
    \end{itemize}
\end{prpt}

\subsubsection{Rank filtration}\label{Subsec: rank filtration}
In this subsection, we study the rank filtration on the Weil representation for Type~II dual pairs and describe the graded pieces explicitly.

Let $M:=M_{n,m}$ and $e:=\min\{n,m\}$.
For $0\leq i\leq e+1$, define
\[
U_i:=\{x\in M\mid\rank(x)\geq i\}.
\]
Then $\{U_i\}$ forms a decreasing sequence of open subsets
\[
M=U_0\supset U_1\supset\cdots\supset U_e
\supset U_{e+1}=\varnothing,
\]
and thus gives a $G_n\times G'_m$-stable filtration under the action $\sigma_{n,m}$
\begin{equation}\label{Eq: rank finite filtration}
S(M)=S(U_0)\supset S(U_1)\supset\cdots\supset S(U_e)
\supset S(U_{e+1})=\{0\}.
\end{equation}
For $0\leq i\leq e$, define
\[
R_i:=U_i\setminus U_{i+1}=\{x\in M\mid\rank(x)=i\},
\]
which is a closed submanifold of $U_i$ and a $G_n\times G'_m$-orbit.
Following Borel's lemma \cite[Propositions 8.2, 8.3]{CHEN2021108817}, there is a decreasing filtration on $S_{R_i}(U_i):=S(U_i)/S(U_{i+1})$, denoted by $S_{R_i}(U_i)_k,\ k \in \BZ_{\geq0}$, such that
$$
S_{R_i}(U_i) \cong  \varprojlim_k \, S_{R_i}(U_i)/S_{R_i}(U_i)_k,
$$
with graded pieces
$$
S_{R_i}(U_i)_k / S_{R_i}(U_i)_{k+1} = S(R_i, \Sym^k(\CNR^{U_i}_{R_i})),
$$
where $\CNR^{U_i}_{R_i}$ is the complexified conormal bundle of $R_i$ in $U_i$.

Consider the action of $G_n \times G'_m$ on $R_i$, which is transitive. Let
\[
a_i:=\begin{bmatrix}I_i&0\\0&0\end{bmatrix}\in R_i.
\]
The stabilizer at $a_i$ is
\begin{equation}\label{Eq: rank stabilizer}
T_i=\left\{
\left(
\begin{bmatrix}g_1&u\\&g_2\end{bmatrix},
\begin{bmatrix}g'_1&\\v&g'_2\end{bmatrix}
\right) \in P_i\times \ov{P'_i}
\;\middle|\;
g_1 = g'_1
\right\}.
\end{equation}

We now study the structure of the conormal bundle. Denote $\CE_i^k:=\Sym^k(\CNR^{U_i}_{R_i})$. Let $\CE_{i,0}^k$ be the fibre of $\CE_i^k$ at $a_i$.

\begin{lemt}\label{Lem: rank conormal bundle}
The normal space $T_{a_i}M/T_{a_i}R_i$ can be represented by
\[
\begin{bmatrix}0&0\\0&X\end{bmatrix},
\qquad X\in M_{n-i,m-i}.
\]
Consequently,
\[
\CE_{i,0}^k\cong\Sym^k((M_{n-i,m-i})_{\BC}^*).
\]
\end{lemt}

\begin{proof}
    The lemma follows by direct calculation.
\end{proof}

Now we describe the graded pieces.

\begin{prpt}\label{Prop: rank graded pieces}
As a representation of $G_n\times G'_m$, 
\[
S(R_i,\CE_i^k) \cong\ind_{P_i\times\ov{P'_i}}^{G_n\times G'_m} \bigl(\rho_i\otimes \Sym^k((M_{n-i,m-i})_{\BC}^*) \bigr).
\]
Here:
    \begin{itemize}
        \item $G_i \times G'_i$ acts on $\rho_i$;
        \item $G_{n-i}\times G'_{m-i}$ acts on $(M_{n-i,m-i})_{\BC}^*$ via
        \[
        ((g_2,g'_2)\cdot P)(X)
        = P\bigl(g_2^{-1}\,X\,g'_2\bigr),
        \]
        where $P \in (M_{n-i,m-i})_{\BC}^*$ and $X\in (M_{n-i,m-i})_{\BC}$.
    \end{itemize}
\end{prpt}

\begin{proof}
    According to the above discussion, we have
    \[
    S(R_i,\CE_i^k)
    \cong\ind_{T_i}^{G_n\times G'_m}\CE_{i,0}^k.
    \]
    Note that
    \[
    T_i\backslash(P_i\times\ov{P'_i})\cong G_i
    \]
    as Nash manifolds. The proposition then follows by induction by stage.
\end{proof}

We conclude by highlighting the case when $n \leq m$. In this case, $R_n = U_n$ is an open piece in $M$, and the result is parallel to the non-archimedean case.

\begin{prpt}\label{Prop: rank open piece}
When $n \leq m$, as a representation of $G_n\times G'_m$, 
\[
S(U_n) \cong\ind_{G_n\times\ov{P'_n}}^{G_n\times G'_m} \bigl(\rho_n  \bigr).
\]
Here, $G_n \times G'_n$ acts on $\rho_n$.
\end{prpt}

In this case, the resulting homology groups associated with the open piece have a clean form.

\begin{prpt}\label{Prop: rank open homology}
    When $n \leq m$, for every $\pi\in\Rep_{G_n}^{\mathrm{CW}}$, one has
    \[
    \oH_j^{\CS}\bigl(G_n,S(U_n)\otimes\xi_{n,m}\otimeshat\pi\bigr)
    =\begin{cases}
    \mathbf{1}_{m-n} \times\pi,&j=0,\\
    0,&j>0.
    \end{cases}
    \]
\end{prpt}

\begin{proof}
    Using Proposition~\ref{Prop: rank open piece} and Lemma~\ref{Lem: homology commute ind}, we obtain
\[
\begin{aligned}
\oH_j^{\CS}\bigl(G_n,S(U_n)\otimes\xi_{n,m}\otimeshat\pi\bigr)
&\cong
\ind_{\ov{P'_n}}^{G'_m}\left(
\oH_j^{\CS}\bigl(G_n,\rho_n\otimeshat
(\pi\otimes\nu_{G_n}^{-\frac{dm}{2}})\bigr)
\otimes\nu_{G'_m}^{\frac{dn}{2}}\right)\\
&\cong
\begin{cases}
\ind_{\ov{P'_n}}^{G'_m}
\bigl((\pi\otimes\nu_{G'_n}^{-\frac{d(m-n)}{2}})
\boxtimes\nu_{G'_{m-n}}^{\frac{dn}{2}}\bigr),&j=0;\\
0,&j>0.
\end{cases}
\end{aligned}
\]
\end{proof}

\subsection{Euler--\poin characteristic formula}\label{Sec: EP formula}
In this subsection, we compute the Euler--\poin characteristics of homological theta lifts using the rank filtration.
We use the same notation as in Subsection~\ref{Subsec: rank filtration}.

For $\pi\in\Rep_{G_n}^{\mathrm{CW}}$, define
\[
    \EP_{G_n}(\Omega_{n,m}\otimeshat\pi) :=
    \sum_{j\geq0}(-1)^j \oH_j^{\CS}(G_n,\Omega_{n,m}\otimeshat\pi)
\]
in the Grothendieck group of $\Rep_{G'_m}^{\mathrm{CW}}$.

\begin{thm}\label{Thm: rank EP}
For every $\pi\in\Rep_{G_n}^{\mathrm{CW}}$, one has
\[
\EP_{G_n}(\Omega_{n,m}\otimeshat\pi)
=\begin{cases}
\mathbf{1}_{m-n} \times\pi,&n\leq m;\\
0,&n>m,
\end{cases}
\]
\end{thm}

\begin{proof}
According to the rank filtration in Subsection~\ref{Subsec: rank filtration}, we first consider
\[
\begin{aligned}
    \oH_j^{\CS}\bigl(G_n, S(R_i,\CE_i^k)\otimes\xi_{n,m}\otimeshat\pi\bigr)
    &\cong 
    \oH_j^{\CS}\bigl(G_n, \ind_{P_i\times\ov{P'_i}}^{G_n\times G'_m} \bigl(\rho_i\otimes \CE_{i,0}^k \bigr)\otimes\xi_{n,m}\otimeshat\pi\bigr)\\
    &\cong
    \ind_{\ov{P'_i}}^{G'_m} \oH_j^{\CS}\bigl(P_i, \rho_i\otimes \CE_{i,0}^k \otimeshat\pi \otimes \eta\bigr)
\end{aligned}
\]
where $\eta$ is a character collecting the modular character and normalization character. Since it does not affect the vanishing argument below, we denote it by $\eta$ for simplicity.
We denote its restriction to $G_{i}$ (resp. $G_{n-i}$) by $\eta_{i}$ (resp. $\eta_{n-i}$).

Note that $N_{i}$ acts trivially on $\CE^k_{i,0}$.
Using the Hochschild--Serre spectral sequence again, we now consider
    $$
    \oH^{\CS}_{p}(G_{i} \times G_{n-i}, \rho_i\otimes \CE_{i,0}^k \otimeshat \oH^{\CS}_{q}(N_{i}, \pi) \otimes \eta) .
    $$
By Casselman's comparison conjecture, which was recently proved in \cite{Wu26casselman, XY2026casselmanscomparison, Xue20casselman}, $\oH^{\CS}_{q}(N_{i}, \pi)$ is a Casselman--Wallach representation of $G_{i}\times G_{n-i}$.
Let $\lambda \boxtimeshat  \tau$ be an irreducible constituent of $\oH^{\CS}_{q}(N_{i}, \pi)$. By the \kun formula, we reduce to studying
    $$
    \oH^{\CS}_{a}(G_{i}, \rho_i  \otimeshat \lambda \otimes \eta_i) \otimes 
    \oH^{\CS}_{b}(G_{n-i},  \CE_{i,0}^k \otimes \tau \otimes \eta_{n-i}).
    $$
Let
\[
A_{n-i}:=\{aI_{n-i}\mid a\in\BR_{>0}^{\times}\}
\subset G_{n-i}.
\]
This subgroup acts on $\CE_{i,0}^k$ by $a\mapsto a^{-k}$. Thus, there exists an integer $K$ such that for all $p \geq 0$ and $k\geq K$,
    $$
    \oH^{\CS}_{p}(G_{n-i},  \CE_{i,0}^k \otimes \tau \otimes \eta_{n-i}) = 0.
    $$
Consequently, for all $j \geq 0$ and $k \geq K$,
    $$
    \oH_j^{\CS}\bigl(G_n, S(R_i,\CE_i^k)\otimes\xi_{n,m}\otimeshat\pi\bigr) = 0.
    $$
Thus, the homology vanishes for all but finitely many graded pieces. We can therefore compute the whole Euler--\poin characteristic as the sum of their Euler--\poin characteristics.

Using the \kun formula, to compute the alternating sum of 
    $$
    \oH_j^{\CS}\bigl(G_n, S(R_i,\CE_i^k)\otimes\xi_{n,m}\otimeshat\pi\bigr),
    $$
we only need to consider the following two factors:
    $$
    \EP_{G_{i}}(S(G_i) \otimeshat \lambda \otimes \eta_{i}), \qquad \EP_{G_{n-i}}(\CE_{i,0}^k \otimes \tau \otimes \eta_{n-i}).
    $$
Since $i < n$, we have 
    $$
    \EP_{G_{n-i}}(\CE_{i,0}^k \otimes \tau \otimes \eta_{n-i})=0.
    $$
Consequently, all such tensor products vanish, and the graded
pieces with $i<n$ make no contribution to the Euler--\poin
characteristic.

Now we consider the remaining case $i = n$, which occurs only when $n \leq m$. According to the discussion above, we have
\[
\sum (-1)^j \oH^{\CS}_{j}(G_n, \Omega_{n,m} \otimeshat \pi)  = \sum (-1)^j \oH^{\CS}_{j}(G_n, \xi_{n,m} \otimes S(U_n)  \otimeshat \pi)
\]
According to Proposition~\ref{Prop: rank open homology}, for $n \leq m$, we have
\[
\EP_{G_n}(\Omega_{n,m}\otimeshat\pi) = \mathbf{1}_{m-n} \times\pi.
\]
\end{proof}

\subsection{MVW-involution}\label{Subsec: MVW involution}
Recall that there is an outer automorphism of $G_n$ given by
\[
c : G_n \xrightarrow{} G_n, \quad g \mapsto \prescript{t}{}{g}^{-1}.
\]
It induces an involutive covariant functor, also denoted by $c$,
\[
c: \smod_{G_n} \xrightarrow{} \smod_{G_n},
\]
which is defined by 
\[
    \pi^c(g):=\pi(\prescript{t}{}{g}^{-1}).
\]
We will also use the same notation for the MVW-involution on $\smod_{G_n \times G'_m}$.
According to \cite[Theorem 2.4.2]{AGS2008GLGelfandpair} and \cite[Theorem 1.2, Proposition 2.4]{LST2014MVW}, every irreducible $G_n$-representation $\pi$ satisfies
\[
    \pi^c\cong\pi^\vee.
\]
For $\pi_j\in\smod_{G_{n_j}}$, one has
\[
    (\pi_1\times\cdots\times\pi_r)^c
    \cong\pi_r^c\times\cdots\times\pi_1^c.
\]

\begin{lemt}\label{Lem: MVW Fourier transform}
As representations of $G_n\times G'_m$, one has
\[
    \Omega_{n,m}\cong\Omega_{n,m}^c.
\]
\end{lemt}

\begin{proof}
The proof is analogous to the non-archimedean case as in \cite[Lemma~3.1]{ChenRui2025homologicaltheta}.
For completeness, we recall the Fourier transform which realizes the isomorphism.
The Fourier transform
\[
    \CF:S(M_{n,m})\longrightarrow S(M_{n,m})
\]
is defined by
\[
    (\CF\phi)(x)
    :=\int_{M_{n,m}}\phi(y)
    \psi\bigl(\Trd(\prescript{t}{}{x}y)\bigr)\,dy.
\]
Using a change of variables, we obtain
\[
    \CF\circ\Omega_{n,m}(g,h)
    =\Omega_{n,m}^c(g,h)\circ\CF.
\]
\end{proof}

The following proposition shows the compatibility of the MVW-involution with homological theta lifting.

\begin{prpt}\label{Prop: MVW Schwartz homology}
For every $\rho\in\smod_{G_n}$ and every $i\geq0$, there is a natural $G'_m$-equivariant topological isomorphism
\[
    \oH_i^{\CS}(G_n,\Omega_{n,m}\otimeshat\rho^c) \cong \oH_i^{\CS} (G_n,\Omega_{n,m}\otimeshat\rho)^c.
\]
\end{prpt}

\begin{proof}
We regard $\rho$ as a representation of $G_n\times G'_m$ with trivial $G'_m$-action. By Lemma~\ref{Lem: MVW Fourier transform},
\[
    \Omega_{n,m}\otimeshat\rho^c
    \cong\Omega_{n,m}^c\otimeshat\rho^c
    =(\Omega_{n,m}\otimeshat\rho)^c.
\]

For $V\in\smod_{G_n\times G'_m}$, take a strong projective resolution $P_\bullet\to V$ in $\smod_{G_n\times G'_m}$. Applying the MVW-involution, $P_\bullet^c\to V^c$ is again a strong projective resolution in $\smod_{G_n\times G'_m}$. 
Moreover, we have
\[
    (P_\bullet^c)_{G_n}
    =\bigl((P_\bullet)_{G_n}\bigr)^c
\]
as complexes of topological vector spaces with $G'_m$-actions.
Consequently, we obtain natural $G'_m$-equivariant topological isomorphisms
\[
    \oH_i^{\CS}(G_n,V^c)
    \cong\oH_i^{\CS}(G_n,V)^c
    \qquad \forall \ i\geq0.
\]
The proposition follows by applying this to $V=\Omega_{n,m}\otimeshat\rho$.
\end{proof}

\section{Algebraic theta lifting}\label{Sec: alg theta}
In this section, we give an explicit description of the local theta correspondence for Type~II dual pairs and establish a comparison result between algebraic and smooth full theta lifts under certain assumptions.
We first fix some notation. Let
\[
    (G,G'):=(G_n,G'_m)
    \quad\text{and}\quad
    \Sp:=\Sp_{2nm\dim_{\BR}\RD}(\BR).
\]
We fix a Cartan involution $\theta$ of $\Sp$ whose restrictions to $G$ and $G'$ are Cartan involutions of $G$ and $G'$, respectively.
Let $U:=\Sp^\theta$ and set
\[
    K:=K_n=G\cap U,\qquad K':=K'_m=G'\cap U.
\]
Then $K$ and $K'$ are maximal compact subgroups of $G$ and $G'$, respectively.
We denote by $\Omega_{n,m}^{\alg}$ the Fock model of the algebraic Weil representation, which is isomorphic to the $U$-finite part of $\Omega_{n,m}$.
We temporarily omit the metaplectic cover, which will be discussed in Subsection~\ref{cover and split sec}.

Recall that for a Casselman--Wallach representation $\pi$ of a real reductive group, we use $\pi^{\alg}$ to denote its underlying Harish-Chandra module.
The full theta lift of $\pi$ is defined to be
\[
    \Theta_{n,m}(\pi):=
    \oH_0^{\CS}(G,\Omega_{n,m}\otimeshat\pi^\vee).
\]
Similarly, we define the \emph{algebraic full theta lift}
of $\pi$ by
\[
    \Theta_{n,m}^{\alg}(\pi):=
    \oH_0(\g,K;\Omega_{n,m}^{\alg}\otimes(\pi^\vee)^{\alg}).
\]
We omit the subscripts $n,m$ when there is no confusion.
The natural inclusion induces a surjective $(\g',K')$-map
\begin{equation}\label{Eq: natural comparison}
    \Theta_{n,m}^{\alg}(\pi)
    \lra\Theta_{n,m}(\pi)^{\alg}.
\end{equation}

\subsection{Covers and Splittings}\label{cover and split sec}
We further fix the following notation.
\begin{itemize}
    \item Let $\mathfrak{sp}:= \Lie(\Sp)_{\BC}$,
    $\g:= \Lie(G)_{\BC}$ and $\g' := \Lie(G')_{\BC}$.
    The corresponding Cartan decompositions are
    \[
        \mathfrak{sp}=\u\oplus \r
        =\u\oplus \r_{+}\oplus\r_{-}
        \qquad\text{and}\qquad
        \g=\k\oplus \s,
    \]
    where $\u$ and $\k$ are the $(+1)$-eigenspaces of $\theta$,
    and $\r_{+}$ and $\r_{-}$ are the irreducible
    $\u$-modules in $\r$.
    We use the convention that, in the Fock model, $\r_{-}$ acts by second order differential operators~\cite[(2.2)]{Howe1989TranscendingClassicalInvTheory}.

    \item Let $M$ and $M'$ be the centralizers of $K'$ and $K$
    in $\Sp$, respectively. Then $(M,K')$ and $(K,M')$ are compact dual pairs (see~\cite[Section 3]{Howe1989TranscendingClassicalInvTheory}).
    Let $J:=M^\theta$ and $J':=(M')^\theta$ be the corresponding maximal compact subgroups of $M$ and $M'$, respectively.

    \item The Cartan decomposition of $\m$ is
    \[
        \m=\fkj\oplus\p
        =\fkj\oplus\p_+\oplus\p_-,
    \]
    where $\fkj$ is the $(+1)$-eigenspace and $\p_\pm:=\m\cap\r_\pm$. Let $\q:=\p_-\oplus\fkj$, which is a parabolic subalgebra of $\m$. We use analogous notation for $\m'$.
\end{itemize}

More explicitly, the compact dual pair $(M,K')$ is given as follows.
\begin{itemize}
    \item When $G=\GL_n(\BR)$,
    $(M,K')=(\Sp_{2n}(\BR),\mathrm{O}(m))$.
    \item When $G=\GL_n(\BC)$,
    $(M,K')=(\RU(n,n),\RU(m))$.
    \item When $G=\GL_n(\BH)$,
    $(M,K')=(\mathrm{O}^*(4n),\Sp(m))$.
\end{itemize}

The theta correspondence occurs in the metaplectic group with genuine representations, not just the ambient group $\Sp$. Since the Type~II dual pair has a canonical Siegel splitting:
\[
 s_G: G_n \lra \Mp^{\BC^1}, \quad s_{G'} :G'_m\lra \Mp^{\BC^1},
\]
 it is convenient if one can directly work on the pair $(M,K')$ rather than on their cover. Here, $\Mp^{\BC^1}$ is the $\BC^1$-cover of $\Sp$ given by the push-forward of the metaplectic 2-cover. Therefore, we introduce appropriate splittings. In practice, the splitting of $J$ is enough for our application.
\begin{dfnt}
  A Lie group homomorphism  $s_J: J\lra\Mp^{\BC^1} $ is called a compatible splitting, if 
    \[
    s_J|_{K}=s_G|_{K} \quad \text{ and } \quad c\circ s_J =\id_J,
    \]
    where $c$ is the projection from $\Mp^{\BC^1}$ to $\Sp$.
\end{dfnt}
We now fix a compatible splitting for this article. For a unitary dual pair $(\RU(V),\RU(W))\subset \Sp$, given a unitary character
\[
\chi_W: \BC^{\times}\lra \BC^1 
\]
such that $\chi_W|_{\BR^{\times}}= \sgn^{\dim W}$, in~\cite{Kudle1994splitting}, Kudla introduces a splitting $s_{\chi_W}$ of $\RU(V)$ to $\Mp^{\BC^1}$. 
\begin{example}\label{compatible splitting exa}
    \begin{enumerate}
     \item When $\mathrm{D}=\BR$, we consider the dual pair $(J,J')=(\RU(n),\RU(m))$. Choose $\chi(z):= \left(\frac{z}{|z|}\right)^m $. Then there is a splitting $s_{\chi}$ from $J=\RU(n)$ to $\Mp^{\BC^1}$. Moreover, by~\cite[Theorem 3.1, section 5]{Kudle1994splitting},
     \[
    ( \omega(s_{\chi}(g))f)(X)= \chi(
    \det g^{-1}) |\det g|^{-m/2} f(g^{-1} X) \text{ for } f\in \Omega_{n,m},g\in \mathrm{O}(n).
     \]
     Thus, $s_J(g):= s_{\chi}(g) \cdot \chi(\det g),g\in\RU(n)$ is a compatible splitting.
     \item When $\mathrm{D}=\BC$, for simplicity, we consider the dual pair $(M,K')=(\RU(n,n), \RU(m))$. Choose $\chi(z):= \left(\frac{z}{|z|}\right)^m $. Then there is a splitting $s_{\chi}$ from $M=\RU(n,n)$ to $\Mp^{\BC^1}$. Moreover, by~\cite[Theorem 3.1, section 5]{Kudle1994splitting},
     \[
    ( \omega(s_{\chi}(g))f)(X)= \chi(
    \det g^{-1}) |\det g|^{-m/2} f(g^{-1} X) \text{ for }f\in \Omega_{n,m}, g\in G_n.
     \]
     Thus, $s_J(j_1,j_2):= s_{\chi}(j_1,j_2) \cdot \chi(\det j_2),(j_1,j_2)\in J=\RU(n)\times \RU(n)$ is a compatible splitting.
     \item When $\mathrm{D}=\BH$, the pre-image of $M$ in $\Mp^{\BC^1}$ is canonically isomorphic to $M\times \BC^1$. Therefore, there is a natural choice of splitting 
     \[
     s_M: M\lra M\times \BC^1 \quad m\mapsto (m,1).
     \]
     Let $s_J:=s_M|_J$. Consider 
     \[
     s: K \lra \Mp^{\BC^1} \quad s(k):= s_J(k) s_G(k)^{-1}.
     \]
     Since $s_J$ and $s_G$ are splittings, $s(k)\in \BC^1$ for any $k\in K$ and $s$ is a Lie group homomorphism. We observe that $K=\Sp(n)$ is connected and semi-simple. Thus any Lie group homomorphism from $K$ to $\BC^1$ is trivial. This shows that $s_J$ is a compatible splitting.
    \end{enumerate}
\end{example}
We fix the compatible splitting as in Example~\ref{compatible splitting exa} throughout the article.  We will use the same notation for a Lie group homomorphism and its Lie algebra derivative. Let $\widetilde{M},\widetilde{J}$ be the inverse image of $M,J$ in $\Mp^{\BC^1}$. We denote the corresponding complexified Lie algebras also by Gothic letters with a tilde. 

By~\cite{KV1978WeilRepHarmonicPoly}, we know that
\begin{equation}\label{compact theta}
   \Omega^{alg}|_{K' \times \widetilde{M}}\cong \bigoplus_{\gamma\in \widehat{K'}} \gamma\boxtimes F_{\gamma}, 
\end{equation}
where $F_{\gamma}$ is the irreducible lowest weight module with respect to $\widetilde{\q}$ whose lowest weight space is denoted by $E_{\gamma}$. In particular, $E_{\gamma}$ is an irreducible representation of $\widetilde{J}$. Here, we set $E_{\gamma}=0$ when $\gamma$ does not appear in the decomposition. 

Since $\BC^1$ is central in $\widetilde{J}$, after pulling back $E_{\gamma}$ through $s_J$, we obtain an irreducible representation $\tau(\gamma)$ of $J$. We will also use $\tau(\gamma)$ to denote its highest weight.
The detailed computation is given by the following. See Appendix~\ref{com-app} about the parametrization of irreducible representations of compact classical groups.
\begin{prpt}\label{computation of tau}
    \begin{enumerate}
        \item $\mathrm{D}=\BR$: When $\ell({}^{\circ}\gamma)\leq n$, 
        \[
        \tau:\gamma\mapsto ({}^{\circ}\gamma, 0);
        \]
         otherwise, $\gamma$ does not appear in the correspondence.
        \item $\mathrm{D}=\BC$: When $\ell(\gamma^+)\leq n$ and $\ell(\gamma^-)\leq n$, 
        \[
        \tau:\gamma\mapsto (\gamma^-,0)\boxtimes (0,\gamma^+);
        \]
         otherwise, $\gamma$ does not appear in the correspondence.
        \item $\mathrm{D}=\BH$: When $\ell(\gamma)\leq 2n$, 
        \[
        \tau:\gamma\mapsto (\gamma,0)+m \mathbf{1}_{2n} ;
        \]
        otherwise, $\gamma$ does not appear in the correspondence.
    \end{enumerate}
\end{prpt}
    \begin{proof}
        Let $\eta_J$ be the character of $J$ acting on the space of constant polynomials in the Fock model $\Omega_{n,m}^{\alg}$. Since the constant polynomial corresponds to the Gaussian in the Schr\"odinger model $\Omega_{n,m}$ under the Bargmann transform, we have
\[
\eta_{J} = \begin{cases}
    \mathbf{1}, & \text{if } \mathrm{D}=\BR \text{ or } \BC,\\
    (\det)^m, & \text{if } \mathrm{D}=\BH,
\end{cases}
\]
with respect to the splitting fixed in Example~\ref{compatible splitting exa} (see~\cite{Kudle1994splitting}). Note that as representations of $J\times K'$,$\Omega_{n,m}^{\alg}\cong \eta_J \otimes \CP$, where $\CP$ is the polynomial model (an ordinary representation independent of the splitting $s_J$) introduced in~\cite[Chapter II, Section 5]{KV1978WeilRepHarmonicPoly}. Then the result follows from~\cite[Chapter II, Theorem 6.9, 6.13]  {KV1978WeilRepHarmonicPoly} when $\mathrm{D}=\BR$, ~\cite[Chapter III, Theorem 6.3]  {KV1978WeilRepHarmonicPoly} when $\mathrm{D}=\BC$ and~\cite[Theorem 3.8.5.3]{howe1995perspectives} when $\mathrm{D}=\BH$.
    \end{proof}

Since $F_{\gamma}$ is an irreducible lowest weight module, there is a surjective map
\[
\RU(\widetilde{\m})\otimes_{\RU(\widetilde{\q})} E_{\gamma} \lra F_{\gamma}.
\]
The following lemma describes the restriction of $\RU(\widetilde{\m})\otimes_{\RU(\widetilde{\q})} E_{\gamma}$ as a $(\g,K)$-module.
\begin{lemt}\label{restriction iso cover lem}
    The map 
    \[
   R_{\gamma}: \RU(\g)\otimes_{\RU(\k)} \tau(\gamma)|_K \lra \RU(\widetilde{\m})\otimes_{\RU(\widetilde{\q})} E_{\gamma}
    \]
    induced by $s_G: \RU(\g)\hookrightarrow \RU(\widetilde{\m})$ is an isomorphism as $(\g,K)$-modules.
\end{lemt}
\begin{proof}
   Since $s_J$ is a compatible splitting, $R_{\gamma}$ is well-defined. Then a similar proof as~\cite[Section 5]{Lang2020ProjectiveWeilRep} applies. The crucial point is that
    \[
    s_G(\s) \oplus \widetilde{\q}= \widetilde{\m}
    \]
    since the composition
\[
\s\hookrightarrow \p\twoheadrightarrow \p_{+}
\]
is an isomorphism.
\end{proof}

\subsection{Explicit theta correspondence}
In this section, we study the explicit theta correspondence for Type~II dual pairs in terms of Langlands classification. Although this description is well known to experts, we are not aware of a reference where it is explicitly stated in this form.
For completeness, we give a proof of the following theorem.

\begin{thm}\label{explicit small theta}
    Assume $n \leq m$. Let $\pi=LQ(\pi_1\times \cdots\times \pi_t)$ be an irreducible representation of $G_n$, where $\pi_1,\cdots,\pi_t$ are relative discrete series.
    Then
\[
\theta_{n,m}(\pi)=LQ(\pi_1^{\vee}\times \dots\times\pi_t^{\vee}\times \nu_1^{\frac{d(m-n-1)}{2}}\times\dots\times \nu_1^{\frac{d(1-m+n)}{2}}).
\]
\end{thm}
We remark that the explicit theta correspondence for Type~II dual pairs has been explicitly determined in \cite{Moeglin1989ThetaArchimedean, AB1995ExplicitThetaComplex, LiJianShu2003ExplicitQuaternion}.
In these works, the small theta lift is characterized as the unique irreducible constituent of a certain parabolically induced representation containing a specified $K'$-type.
Moreover, when $\RD=\BC$ or $\BH$, the explicit formulas in \cite[Theorem 2.9]{AB1995ExplicitThetaComplex} and \cite[Theorem 6.12]{LiJianShu2003ExplicitQuaternion} are given in terms of the inducing data of principal series representations and can be readily reformulated in the form of Theorem~\ref{explicit small theta}.
In what follows, we mainly focus on the case $\RD=\BR$, although several arguments apply uniformly to all three cases.

We first recall Howe's degree and Vogan's norm for
irreducible representations of compact classical groups.
We will freely use the notation in Appendix~\ref{com-app} about the parametrization of irreducible representations of compact classical groups.

Let $\sigma$ be an irreducible representation of $K=\mathrm{O}(n), \RU(n)$ or $\Sp(n)$. Let $\t\subset \b$ be a pair of Cartan subalgebra and Borel subalgebra in $\k$.  Let $2\rho_c$ be the sum of positive roots in $\t^*$ corresponding to $\b$ and denote one of the highest weights of $\sigma$ by $\mu\in\t^*$. We remark that both $\RU(n)$ and $\Sp(n)$ are connected, while $\mathrm{O}(n)$ has two connected components. For a partition $\lambda=(\lambda_1,\dots,\lambda_n)$, let $|\lambda|:=\sum_{i=1}^n \lambda_i$.

\begin{enumerate}
    \item Howe's degree: 
    \[
    \deg(\sigma):= \begin{cases}
        |{}^{\circ}\sigma| & K=\mathrm{O}(n)\\
        |\mu^+|+|\mu^-| & K=\RU(n) \\
        |\mu| & K=\Sp(n).
    \end{cases}
    \]
    \item Vogan's norm: 
    \[
    \| \sigma\| :=\langle \mu+2\rho_c,\mu+2\rho_c\rangle.
    \]
\end{enumerate}
\begin{rremark}
    Howe's degree is genuinely defined as the minimal polynomial degree in the relevant Fock model, which depends on the choice of the ambient symplectic group. However, if we consider the Type~II dual pair $(G,G')$ with the Siegel splitting, then the degree of a type of the maximal compact subgroup $K\subset G$ is independent of the size of $G'$. 
\end{rremark}

In general, an irreducible Harish-Chandra module may have several minimal $K$-types and several $K$-types of lowest degree.
Moreover, neither of these two sets necessarily contains the other. For $G_n$, however, we have the following results.

\begin{prpt}[{\cite[Theorem 4.9]{Vogan1986unitarydual}}]\label{unique minimal K-type prop}
    Every irreducible representation of $G_n$ has a unique minimal $K$-type, which occurs with multiplicity one.
\end{prpt}

In fact, since the $R$-group of $G_n$ is trivial, every standard module of $G_n$ has a unique minimal $K$-type, which occurs with multiplicity one.
Moreover, its Langlands quotient is the unique irreducible constituent containing this $K$-type \cite[Theorem~6.4]{Vogan1986unitarydual}.

\begin{lemt}\label{minimal is lowest deg}
    The unique minimal $K$-type of an irreducible representation of $G_n$ is of lowest degree.
\end{lemt}
\begin{proof}
    When $\mathrm{D}=\BR$, it is proved in~\cite[Section II.3]{Moeglin1989ThetaArchimedean}. When $\mathrm{D}=\BC$, it is proved in~\cite[Lemma 4.1]{AB1995ExplicitThetaComplex}. When $\mathrm{D}=\BH$, it is proved in~\cite[Lemma 6.13]{LiJianShu2003ExplicitQuaternion}.
\end{proof}

The following example illustrates that irreducible representations of $\GL_n(\BR)$ may have several lowest degree $K$-types.
\begin{example}
    Let $\pi=\sgn \times \sgn$ be an irreducible principal series of $\GL_2(\BR)$. Then the minimal $\mathrm{O}(2)$-type is $\det$, which is parametrized by $(0;-1)$. The two lowest degree $\mathrm{O}(2)$-types are $(0;-1)$ and $(2;+1)$.
\end{example}

 Assume $\gamma_{\pi}$ is a lowest degree $K$-type of $\pi$. Let 
\[
 \CH_{K,K'}:=\CH(K)\cap \CH(K')
\]
be the joint harmonics, where $\CH(K)$ is the harmonic space of $K$ defined as
\[
 \CH(K):=\{ f\in \Omega^{alg}\mid X\cdot f=0,\forall X\in \p_{-}'\}.
\]
Then there is a correspondence between $\gamma_{\pi}$ and a lowest degree $K'$-type $\gamma$ in $\theta_{n,m}(\pi)$ such that $\gamma_{\pi}\boxtimes\gamma$ is a direct summand in $\CH_{K,K'}$. See~\cite[section 3]{Howe1989TranscendingClassicalInvTheory} or~\cite[Theorem 7.3]{Adams2007ThetaNotesR} for details. 
By \cite[(7.7),(7.8)]{Adams2007ThetaNotesR}, the correspondence is given by
\begin{equation}\label{joint harmonic corres}
   \gamma=\begin{cases}
 \text{ the } \mathrm{O}(m)\text{-type corresponding to } ({}^{\circ}\gamma_{\pi}^+,0)\in \widehat{\RU(m)}, \quad &\mathrm{D}=\BR;\\
 (\gamma_{\pi}^+,\gamma_{\pi}^-)^{\vee}=((\gamma_{\pi}^{\vee})^+,(\gamma_{\pi}^{\vee})^-)\in \widehat{\RU(m)}, \quad& \mathrm{D}=\BC;\\
 (\gamma_{\pi},0)\in \widehat{\Sp(m)}, \quad& \mathrm{D}=\BH.
\end{cases} 
\end{equation}
  To prove Theorem~\ref{explicit small theta}, we will need the following lemma concerning the minimal $K'$-type in the standard modules.
\begin{lemt}\label{K-type std minimal lem}
     Assume $n \leq m$.  Let $\pi=LQ(\pi_1\times \dots\times \pi_t)$ be an irreducible representation of $G_n$ with minimal $K$-type $\gamma_{\pi}$. Then 
     \[
\sigma:=\pi_1^{\vee}\times \dots\times\pi_t^{\vee}\times \nu_1^{\frac{d(m-n-1)}{2}}\times\dots\times \nu_1^{\frac{d(1-m+n)}{2}}
\]
has a unique minimal $K'$-type, which is $\gamma$ given by~\eqref{joint harmonic corres}.
\end{lemt}
\begin{proof}
We follow the argument as in~\cite[Theorem 7.16]{Vogan1979algstructureI}, which determines the minimal $K'$-type of a standard module. We first consider the case $\mathrm{D}=\BR$. For simplicity and clarity, we assume $m$ is even. The proof also works for odd $m$ by modifying the root system. 

Since we are only concerned with the restriction of $\sigma$ to $K'$, we may realize $\sigma$ as a representation induced from a cuspidal parabolic subgroup $P$:
\[
  D_1\times \dots\times D_k\times \chi_{2k+1}\times \dots\times\chi_{n}\times \nu_1^{\frac{m-n-1}{2}}\times \nu_1^{\frac{m-n-3}{2}}\times\dots\times \nu_1^{\frac{1+n-m}{2}},
\]
where each $D_i$ is a relative discrete series representation of $\GL_2(\BR)$ with minimal $\mathrm{O}(2)$-type $a_i+1$ ($a_i\in\BZ_{\geq 1}$), and each $\chi_j$ is a character of $\GL_1(\BR)$.
Moreover, we can assume 
\[ a_1\geq a_2\geq  \dots \geq a_k.
\]

Let $P=M_PAU$ be the Langlands decomposition. Let $\mathfrak{m}_{\BR}:=
\Lie(M_P)$. Let $\t^+_{\BR}:=\m_{\BR}\cap \k_{\BR}'$, which is a compact Cartan subalgebra of $\m_{\BR}$. Extend it by block diagonal $\mathfrak{so}(2)$ into a Cartan subalgebra $\t_{\BR}$ of $\k_{\BR}'$, and let 
\[
\h_{\BR}:= \Lie(Z_{G_m'}(\t_{\BR}))=\t_{\BR}\oplus (\s_{\BR}')^{\t_{\BR}}
\]
be the corresponding fundamental Cartan subalgebra of $G_m'$. The standard coordinate of $i\t_{\BR}^*$ is denoted by $e_1,\dots,e_p$, and the standard coordinate of $((\s_{\BR}')^{\t_{\BR}})^*$ is denoted by $f_1,\dots,f_p$, where $m=2p$. Then $\lambda$ in~\cite[Lemma 7.3]{Vogan1979algstructureI} is 
\[
\lambda= \sum_{i=1}^k a_i e_i.
\]
We say that two positive integers $i,j$ ($i,j\leq k$) are in the same block if $a_i=a_j$. Then the root system of $\l$, which is the Levi subalgebra of the $\theta$-stable parabolic $\fky$ corresponding to $\lambda$, is defined by
\[   \begin{aligned}
  & \Delta(\l)=\{\pm e_i\pm e_j \pm (f_i-f_j)\mid j> i\geq k+1\} \cup \{\pm 2e_i\mid i\geq k+1\}\, \\
  & \{ \pm (e_i-e_j)\pm (f_i-f_j)\mid i<j\leq k,\text{ and }i,j \text{ are in the same block}\}.
\end{aligned}   \]
Let $L$ be the corresponding real group of $\l$, then $L\cap K'$ is a product of $\mathrm{O}(m-2k)$ with some unitary groups corresponding to blocks. Let $M_L:=(L\cap K')^{\a_{\BR}}$. Then
\[
M_L\cong \underbrace{\SO(2)\times \dots\times \SO(2)}_{k}\times \underbrace{\BZ/2\BZ\times \dots\times \BZ/2\BZ}_{m-2k}.
\]
Suppose the signatures of characters $\chi_{2k+1},\dots,\chi_n$ are
$\epsilon_{2k+1},\dots,\epsilon_n$. Then the representation $\mu$ of $M_L$ defined in~\cite[page 49]{Vogan1979algstructureI} is 
\[
 \mu:=(a_1+1,\dots,a_k+1, \epsilon_{2k+1},\dots,\epsilon_n,\underbrace{+1,\dots,+1}_{m-n}).
\]
 By a direct computation, we observe that the claimed $K'$-type $\gamma$ satisfies that
\begin{enumerate}
    \item $\beta+ 2\rho(\n\cap \k')$ is a small $L\cap K'$-type, where $\beta\in \t^*$ is the highest weight of $\gamma$;
    \item and it contains the $M_L$-type $\mu\otimes \wedge^{top} (\n\cap \k')$.
\end{enumerate}
Consequently, the statement follows from~\cite[Theorem 7.16]{Vogan1979algstructureI}. 

The case when $\mathrm{D}=\BC$ or $\mathrm{D}=\BH$ follows from the following combinatorial lemma (Lemma~\ref{combinatorial lemma}).
\end{proof}

\begin{lemt}\label{combinatorial lemma}
    Let $\mathrm{D}=\BC$ or $\BH$. Then the minimal $K$-type of
    \[
    \delta_1\times \cdots \times \delta_n
    \]
 is the non-increasing reordering of $(a_1,\cdots,a_n)$, where $a_i$ is the highest weight of the irreducible $\GL_1(\mathrm{D})$-representation $\delta_i$.
\end{lemt}

We are ready to prove Theorem~\ref{explicit small theta}.
\begin{proof}
    Let $\gamma_{\pi}$ be the minimal $K$-type of $\pi$, whose Howe's degree is lowest by Lemma~\ref{minimal is lowest deg}.  By the induction principle, $\theta_{n,m}(\pi)$ is an irreducible component of $\pi^{\vee}\times \mathbf{1}_{m-n}$(\cite[section 9, Example 5,6]{Adams2007ThetaNotesR}). Note that we have the following surjective morphism
\begin{equation}\label{surjective from standard eq}
    \pi^{\vee}\times \nu_1^{\frac{d(m-n-1)}{2}}\times\dots\times \nu_1^{\frac{d(1-m+n)}{2}} \twoheadrightarrow \pi^{\vee}\times \mathbf{1}_{m-n}.
\end{equation}
Since $\pi=LQ(\pi_1\times \dots\times \pi_t)$, $\theta_{n,m}(\pi)$ is an irreducible component of 
\[
\pi_1^{\vee}\times \dots\times\pi_t^{\vee}\times \nu_1^{\frac{d(m-n-1)}{2}}\times\dots\times \nu_1^{\frac{d(1-m+n)}{2}},
\]
which contains the minimal $K'$-type $\gamma$ by Lemma~\ref{K-type std minimal lem}. Therefore, $\theta_{n,m}(\pi)$ is the corresponding Langlands quotient by~\cite[Theorem 6.4]{Vogan1986unitarydual}.
\end{proof}

Besides Theorem~\ref{explicit small theta}, we will also need the following multiplicity-one result in~\cite[Theorem 1.2]{geng2026multiplicity}.
\begin{thm}\label{Thm: theta mult one}
    Let $\pi$ be an irreducible representation of $G_n$. If $\theta_{n,m}(\pi)$ is nonzero, then it occurs with multiplicity one in the composition series of $\Theta_{n,m}(\pi)$.
\end{thm}

\subsection{Comparison}
In this subsection, we give a sufficient condition under which the algebraic and smooth full theta lifts agree. This result will be applied to study the quasi-projectivity of the smooth Weil representation.
\begin{prpt}\label{Prop: comparison smooth alg theta}
    Assume $m \geq 2n-1$. Let $\pi$ be a Casselman-Wallach representation of $G_n$. If $$\oH^{\CS}_i(G_n,\Omega_{n,m} \otimeshat \pi)=0, \quad \forall i \geq 1,$$
    then 
    \[
    \Theta^{\alg}_{n,m}(\pi^{\vee})\cong \Theta_{n,m}(\pi^{\vee})^{\alg}.
    \]
\end{prpt}
\begin{proof}
    Recall that there is a surjective map~\eqref{Eq: natural comparison}
    \[
     \Theta_{n,m}^{\alg}(\pi^{\vee}) \twoheadrightarrow \Theta_{n,m}(\pi^{\vee})^{\alg}.
    \]
    It suffices to show that this map is injective. We compare the multiplicities of $K'$-types on the two sides. It suffices to show that for any $\gamma\in \widehat{K'}$,
    \begin{equation}\label{K-type ineq}
            \dim \Hom_{K'}( \Theta_{n,m}^{\alg}(\pi^{\vee}),\gamma)\leq \dim \Hom_{K'}(\Theta_{n,m}(\pi^{\vee})^{\alg},\gamma).
    \end{equation}
    \begin{itemize}
        \item \textbf{Right hand side of~\eqref{K-type ineq}}. By Theorem~\ref{Thm: rank EP}, in the Grothendieck group of Casselman-Wallach representations of $G_m'$, 
    \[
    \Theta_{n,m}(\pi^{\vee})= \mathbf{1}_{m-n}\times \pi.
    \]
    Therefore,
    \begin{multline*}
        \dim \Hom_{K'}(\Theta_{n,m}(\pi^{\vee})^{\alg},\gamma)=\dim \Hom_{K'}(\gamma,\mathbf{1}_{m-n}\times \pi)\\
              =\dim\Hom_{K'}(\gamma,\Ind_{K''\times K}^{K'}(\mathbf{1}\boxtimes \pi|_{K}))
              = \dim\Hom_{K} (\gamma^{K''},\pi)\\
              =\dim\Hom_{K} ((\gamma^{\vee})^{K''},\pi^{\vee}) ,
    \end{multline*}
where $K''=K'\cap G_{m-n}'$.
\item \textbf{Left hand side of~\eqref{K-type ineq}.} Consider the Seesaw pair:
\begin{equation}\label{see saw diagram}
   \begin{tikzpicture}
  \matrix[matrix of math nodes,row sep=2em,column sep=4em,minimum width=2em] (m) {
     \widetilde{M} & G'\\
    G   & K'.\\};
  \draw[-] (m-1-1) -- (m-2-1); 
  \draw[-] (m-1-2) -- (m-2-2); 
  \draw[-] (m-1-1) -- (m-2-2); 
  \draw[-] (m-1-2) -- (m-2-1); 
\end{tikzpicture} 
\end{equation}

Based on the discussion in Subsection~\ref{cover and split sec}, we have the identification
\[   
\begin{aligned}
     \Hom_{K'}(\Theta_{n,m}^{\alg}(\pi^{\vee})&,\gamma)= \Hom_{\g,K} (\Theta^{\alg}(\gamma),\pi^{\vee})\hookrightarrow\Hom_{\g,K}\left( \left(\RU(\widetilde{\m})\otimes_{\RU(\widetilde{\q})} E_{\gamma}\right)|_{G},\pi^{\vee} \right)\\
    &\cong \Hom_{\g,K}(\RU(\g)\otimes_{\RU(\k)} \tau(\gamma)|_{K},\pi^{\vee})\cong  \Hom_K( \tau(\gamma),\pi^{\vee}).
\end{aligned}
\]
    \end{itemize}
Consequently, to prove~\eqref{K-type ineq}, it suffices to prove that for any $\gamma\in \widehat{K'}$, there is an injective map
\begin{equation}\label{K-type embedding eq}
     \tau(\gamma^{\vee})|_{K} \hookrightarrow \gamma ^{K''}.
\end{equation}

When $\mathrm{D}=\BR$, recall that ${}^{\circ}\gamma$
is the partition corresponding to $\gamma$ as in
Appendix~\ref{App: orthogonal}. Denote by ${}^{\circ}\gamma_i^t$ the
length of its $i$-th column. We prove that ${}^{\circ}\gamma^t_2\leq m-n$. If not, then 
\[
 {}^{\circ}\gamma^t_1+{}^{\circ}\gamma^t_2 \geq 2(m-n+1) =m+(m-2n+2)\geq m+1,
\]
which contradicts the condition that $ {}^{\circ}\gamma^t_1+{}^{\circ}\gamma^t_2\leq m$ in the definition of ${}^{\circ}\gamma$. Therefore,~\eqref{K-type embedding eq} follows from Lemma~\ref{orthogonal trivial type} and Proposition~\ref{K-type inclusion real case}.

When $\mathrm{D}=\BC$, we have $\min\{ \ell(\gamma^+),\ell(\gamma^-)\}\leq m-n$. Otherwise,
\[
\ell(\gamma)\geq 2(m-n+1)=m+(m-2n+2)\geq m+1,
\]
which contradicts the assumption that $\gamma\in \widehat{\RU(m)}$. Hence,~\eqref{K-type embedding eq} follows from Lemma~\ref{unitary trivial type} and Proposition~\ref{K-type inclusion complex case}. 

When $\mathrm{D}=\BH$, we have $\ell(\gamma)\leq 2(m-n)+1$. Otherwise,
\[
\ell(\gamma)\geq 2(m-n+1)\geq m+1,
\]
which contradicts the assumption that $\gamma\in \widehat{\Sp(m)}$. Therefore,~\eqref{K-type embedding eq} follows from Lemma~\ref{symplectic case lem} and Proposition~\ref{symplectic case prop}.
\end{proof}

\section{Godement--Jacquet L-function and homological theta lifting}\label{Sec: GJ hom theta}
In this section, we study homological theta lifting using Godement--Jacquet theory. We establish the vanishing of upward higher homological theta lifts under a holomorphy condition on local $L$-functions. In this case, we also determine the full theta lift explicitly. We then apply this result to show that whenever the downward small theta lift is non-zero and satisfies a similar holomorphy condition, the full theta lift is irreducible.

Throughout this section, we always study the lift from $G_n$ to $G_m'$. Set
\[
    s_0:=\frac{d(m-n)+1}{2}.
\]

\subsection{Vanishing of higher homological theta lifts}
Fix $1 \leq n \leq m$.
In this subsection, we show that all higher homological theta
lifts of $\pi$ vanish if either $L(s,\pi)$ or $L(s,\pi^\vee)$
is holomorphic at $s=s_0$.
We begin with an inductive formula for homological theta lifting.

\begin{prpt}\label{Prop: GJ discrete series and ind}
Let $1\leq t\leq n\leq m$, let $\tau$ be a relative discrete series of $G_t$, and let $\sigma$ be a Casselman--Wallach representation of $G_{n-t}$.
If $L(s,\tau)$ is holomorphic at $s=s_0$, then as representations of $G'_m$,
\[
 \oH_q^{\CS}\bigl(G_n,\Omega_{n,m}\otimeshat
       \Ind_{P_t}^{G_n}(\tau\boxtimeshat\sigma)\bigr)
 \cong\Ind_{P'_t}^{G'_m}\bigl(
       \tau\boxtimeshat\oH_q^{\CS}(G_{n-t},
       \Omega_{n-t,m-t}\otimeshat\sigma)\bigr), \quad \forall q\geq0.
\]
\end{prpt}

To prove this proposition, we use the parabolic stable filtration described in Subsection~\ref{Subsec: parabolic stable Filtration}.
The proof will be given after Corollary~\ref{Cor: GJ closed boundary vanish}. We use the same notation as in Subsection~\ref{Subsec: parabolic stable Filtration}.

We first calculate the homology of the open piece.

\begin{prpt}\label{Prop: GJ open piece}
Let $1\leq t\leq n\leq m$.  For any Casselman--Wallach representations $\tau$ of $G_t$ and $\sigma$ of $G_{n-t}$, and every $q\geq0$, we have
\[
 \oH_q^{\CS}\bigl(P_t,\xi_{n,m}\otimes S(U_t)
       \otimes\delta_{P_t}^{-\frac{1}{2}}
       \otimeshat(\tau\boxtimeshat\sigma)\bigr)
 \cong\Ind_{P'_t}^{G'_m}\bigl(
       \tau\boxtimeshat\oH_q^{\CS}(G_{n-t},
       \Omega_{n-t,m-t}\otimeshat\sigma)\bigr).
\]
\end{prpt}

\begin{proof}
Using the Hochschild--Serre spectral sequence and Proposition~\ref{Prop: Type II open homology}, we obtain
\begin{equation*}
\begin{aligned}
&\oH_q^{\CS}\left(P_t, S(U_t)\otimes\xi_{n,m}\otimes\delta_{P_t}^{-\frac{1}{2}} \otimeshat(\tau\boxtimeshat\sigma)\right)\\
\cong &\oH_q^{\CS}\left(L_t, \ind_{L_t\times P'_t}^{L_t\times G'_m} (\mu_{t,t}\otimes\rho_t\otimeshat\sigma_{n-t,m-t}) \otimes\xi_{n,m}\otimes\delta_{P_t}^{-\frac{1}{2}} \otimeshat(\tau\boxtimeshat\sigma)\right)\\
\cong &\ind_{P'_t}^{G'_m}\oH_q^{\CS}\left(L_t, \rho_t\otimeshat\sigma_{n-t,m-t} \otimeshat(\tau\boxtimeshat\sigma) \otimes\xi_{n,m} \otimes \mu_{t,t} \otimes\delta_{P_t}^{-\frac{1}{2}}\right) \\
\cong & \ind_{P'_t}^{G'_m}\left(\delta_{P'_t}^{\frac{1}{2}}\otimes(\tau\boxtimeshat \oH_q^{\CS}(G_{n-t},\Omega_{n-t,m-t}\otimeshat\sigma))\right).
\end{aligned}
\end{equation*}
The first isomorphism follows from Proposition ~\ref{Prop: Type II open homology}, the second isomorphism uses Lemma~\ref{Lem: homology commute ind}, and the last follows from Lemma~\ref{Lem: GL action on coinv} and direct calculation on the character terms.
\end{proof}

Now we turn to the boundary terms. We need the following three lemmas to handle the normal derivatives and nilpotent homology parts in the parabolic stable filtration.

\begin{lemt}\label{Lem: char coeff vanishing}
Let $F=\BR$ or $\BC$, and let $\tau$ be a character of $F^\times$.
Suppose that $L(\,\cdot\,,\tau)$ is holomorphic at $s\in\BC$.
For any character $\kappa$ of $F^\times$ of the form
\[
    \kappa(x)=
    \begin{cases}
        x^r, & F=\BR,\quad r\in\BZ_{\geq0},\\
        x^a\bar{x}^b, & F=\BC,\quad a,b\in\BZ_{\geq0},
    \end{cases}
\]
we have
\[
    \oH_q^{\CS}\bigl(F^\times, \nu_1^s\otimes\tau\otimes\kappa \bigr)=0, \quad \forall q\geq0.
\]
\end{lemt}

\begin{proof}
We only need to check the coefficient character $\nu_1^s\otimes\tau\otimes\kappa$ is nontrivial.
For $F=\BR$, denote $\tau=\chi^{\BR}_{\epsilon,\lambda}$.
If the coefficient character is trivial, then
\[
 s+\lambda+r=0,\qquad r\equiv\epsilon\pmod2.
\]
Then $s+\lambda+\epsilon=\epsilon-r\in-2\BZ_{\geq0}$,
which contradicts the holomorphic condition.
For $F=\BC$, write $\tau=\chi^{\BC}_{p,\lambda}$.
If the coefficient character is trivial, then
\[
 p+a-b=0,\qquad 2(s+\lambda)+a+b=0,
\]
so $s+\lambda+ \frac{|p|}{2} =-\min\{a,b\}\in-\BZ_{\geq0}$,
which again contradicts the holomorphic condition.
\end{proof}

\begin{lemt}\label{Lem: deg2 coeff vanishing}
Let $G=\GL_2(\BR)$ or $\BH^\times$, and let $\tau$ be a relative
discrete series of $G$.  Let
\[
    E :=\left.(\Sym^a(\BC^2)\otimes\det^b)\right|_G,  \qquad a,b\in\BZ_{\geq0}.
\]
For $G=\BH^\times$, restriction is along the standard embedding $\BH^\times\hookrightarrow\GL_2(\BC)$.
If $L(\,\cdot\,,\tau)$ is holomorphic at $s\in\BC$, then
\[
 \oH_q^{\CS}\bigl(G,\nu^{s+\frac{1}{2}}\otimes\tau\otimes E\bigr)=0, \quad \forall q\geq0.
\]
\end{lemt}

\begin{proof}
Write $\tau=D_{k,\lambda}$ or $\tau_{k,\lambda}$, respectively.
For both groups, the $\sl_2$ infinitesimal characters of $\tau$
and $E^\vee$ are $k$ and $a+1$.
According to the infinitesimal character criterion \cite[Corollary~2.8]{Xue20Bessel}, these homology groups vanish unless $a+1=k$.

For the case when $a+1=k$, consider the central element $rI$ for $r\in \BR_{>0}$. It acts on $\nu^{s+\frac{1}{2}}\otimes\tau\otimes E$ by
\[
 r^{2s+1+2\lambda+a+2b}.
\]
If this character is trivial, then $s+\lambda+ \frac{k}{2}=-b\in-\BZ_{\geq0}$, which contradicts the holomorphic condition. Thus, the homology groups vanish in all the cases.
\end{proof}

\begin{lemt}\label{lem:finite-factor-components}
Suppose that $t\in\{1,2\}$ for $\RD=\BR$, and $t=1$ for
$\RD=\BC,\BH$. For every $\ell,j\geq0$, there is a finite
decomposition of $G_t\times G_{n-t}$-finite dimensional algebraic representations
\[
    \Sym^\ell((M_{t,m})_{\BC}^*)\otimes\wedge^j\n_t
    \cong\bigoplus_\alpha E_\alpha\boxtimes F_\alpha.
\]
Here, the action on the left hand side is described in Proposition~\ref{Prop: Type II para filtration homology}.
Moreover, $E_{\alpha}$ has the following form
\[
E_\alpha\cong
\begin{cases}
    x\mapsto x^{\ell+j},
        & G_t=\BR^\times;\\[3pt]
    z\mapsto z^c\bar z^e,
        & G_t=\BC^\times;\\[3pt]
    \left.(\Sym^a(\BC^2)\otimes\det^b)\right|_{G_t},
        & G_t=\GL_2(\BR)\text{ or }\BH^\times,
\end{cases}
\]
where $c,e\in\BZ_{\geq0}$ with $c+e=\ell+j$,
and $a,b\in\BZ_{\geq0}$ with $a+2b=\ell+j$.
\end{lemt}

\begin{proof}
Note that the actions in Proposition~\ref{Prop: Type II para filtration homology} are algebraic, which are completely reducible.  

Now we concentrate on its restriction to $G_t$. For $\BR^\times$, it is obvious that the action character is $x^{\ell+j}$.
For $\BC^\times$, since the module is complexified, the action character is a product of $z$ and $\bar z$.

For $\GL_2(\BR)$ and $\BH^\times$, denote $V:= \BC^2$. Note that $\BR^2 \otimes_{\BR}\BC \cong V$, $\BH\otimes_{\BR}\BC\cong M_2(\BC) \cong V \oplus V$. Thus $E_{\alpha}$ is contained in a finite direct sum of $V^{\otimes(\ell+j)}$. Thus its weights have forms $(h,\ell+j-h)$, $0\leq h\leq\ell+j$, so is its highest weight.
Now the result follows from the highest-weight classification of the algebraic representation.
\end{proof}

Using the above three lemmas, we first prove the vanishing of the homology of each graded piece in the boundary.

\begin{lemt}\label{Lem: GJ graded piece vanishing}
Under the hypotheses of Proposition~\ref{Prop: GJ discrete series and ind},
for every $0\leq i<t$ and $\ell\geq0$, we have
\[
 \oH_q^{\CS}\bigl(P_t, S(R_i,\CE_i^\ell)
     \otimes \xi_{n,m} \otimes \delta_{P_t}^{-\frac{1}{2}}
     \otimeshat(\tau\boxtimeshat\sigma)\bigr)=0,
 \qquad \forall q\geq0.
\]
\end{lemt}

\begin{proof}
Using the Hochschild--Serre spectral sequence, it suffices to show that 
\[
\oH_p^{\CS}\left(L_t,
   \oH_j^{\CS}\bigl(N_t, S(R_i,\CE_i^\ell)\bigr)
   \otimes\xi_{n,m} \otimes \delta_{P_t}^{-\frac{1}{2}}
   \otimeshat(\tau\boxtimeshat\sigma)\right) = 0, \quad \forall p,j \geq 0.
\]
According to Proposition~\ref{Prop: Type II para filtration homology} and Lemma~\ref{Lem: homology commute ind}, it suffices to show
\begin{multline}\label{Eq: GJ graded piece homology}
    \oH_p^{\CS}\Bigl(P_{t-i,i}\times G_{n-t}, \rho_i\otimeshat\sigma_{n-t,m-i} \otimes\Sym^\ell((M_{t-i,m-i})_{\BC}^*) \otimes\wedge^j\n_t^{(i)} \\
    \otimeshat(\tau\boxtimeshat\sigma) \otimes\xi_{n,m} \otimes \mu_{t,i} \otimes \delta_{P_t}^{-\frac{1}{2}} \otimes \delta_{P_{t-i,i}}^{-1}\Bigr) = 0, \quad \forall p,j \geq 0.
\end{multline}

We first consider the case $i=0$. In this case, $P_{t,0}=G_t$.
According to Lemma~\ref{lem:finite-factor-components}, consider one summand $E\boxtimes F$ of the $G_t\times G_{n-t}$-decomposition.
Note that
\[
(\xi_{n,m} \otimes \mu_{t,i} \otimes \delta_{P_t}^{-\frac{1}{2}}) |_{G_t} = \nu_t^{\frac{d(m-n+t)}{2}}
   = \nu_t^{s_0+\frac{dt-1}{2}}.
\]
According to Lemmas~\ref{Lem: char coeff vanishing} and
\ref{Lem: deg2 coeff vanishing}, we have
\[
 \oH_q^{\CS}\bigl(G_t,\nu_t^{s_0+\frac{dt-1}{2}}\otimes\tau\otimes E\bigr)=0,\quad \forall q\geq0.
\]
Using \kun formula and the associated long exact sequence, we know the whole homology groups \eqref{Eq: GJ graded piece homology} vanish.

We then consider the remaining case $\RD=\BR$, $t=2$, and $i=1$.
In this case, $\tau=D_{k,\lambda}$.
Note that the unipotent radical $N_{1,1}$ of $P_{1,1}$ acts trivially on every factor except $D_{k,\lambda}$ in \eqref{Eq: GJ graded piece homology}.
According to \cite[Lemma 5.2]{geng2025Shalika}, $\oH_i^{\CS}(N_{1,1}, D_{k,\lambda})$ vanishes for $i >0$ and
\[
 \oH_0^{\CS}(N_{1,1}, D_{k,\lambda}) \cong \bigl(\epsilon|\cdot|^{\lambda+\frac{k+1}{2}}
          \boxtimes|\cdot|^{\lambda-\frac{k+1}{2}}\bigr)
 \oplus
 \bigl(\epsilon\sgn|\cdot|^{\lambda+\frac{k+1}{2}}
          \boxtimes\sgn|\cdot|^{\lambda-\frac{k+1}{2}}\bigr),
\]
where $\epsilon$ is the sign character of $\BR^{\times}$ if $k$ is even and is the trivial character otherwise.
Using the Hochschild--Serre spectral sequence, we reduce to studying
\begin{multline}\label{Eq: GJ graded piece homology 02}
    \oH_p^{\CS}\Bigl(G_1 \times G_1\times G_{n-t}, \rho_i\otimeshat\sigma_{n-t,m-i} \otimes\Sym^\ell((M_{t-i,m-i})_{\BC}^*) \otimes\wedge^j\n_t^{(i)} \\
    \otimeshat(\oH_0^{\CS}(N_{1,1}, D_{k,\lambda})\boxtimeshat\sigma) \otimes\xi_{n,m} \otimes \mu_{t,i} \otimes \delta_{P_t}^{-\frac{1}{2}} \otimes \delta_{P_{t-i,i}}^{-1}\Bigr)
\end{multline}
Consider
\[
 A :=\{(a,1,I_{n-2}):a \in \BR_{>0}\},
\]
which is contained in the center of $G_1 \times G_1\times G_{n-t}$.
For $a\in A$, it acts on $\oH_0^{\CS}(N_{1,1}, D_{k,\lambda})$ by
$a^{\lambda+\frac{k+1}{2}}$, and acts on $\Sym^\ell((M_{1,m-1})_{\BC}^*)\otimes\bigwedge^j\n_2^{(1)}$ by $a^{\ell+j}$.
Consequently, $A$ acts on the coefficient in \eqref{Eq: GJ graded piece homology 02} by the character
\begin{equation}\label{Eq: rank one exp}
    (\delta_{P_{1,1}}^{-1} \otimes \xi_{n,m} \otimes \mu_{2,1} \otimes \delta_{P_2}^{-\frac{1}{2}})(a) \cdot a^{\lambda+\frac{k+1}{2}}\cdot a^{\ell+j}=a^{s_0+\lambda+\frac{k}{2}+\ell+j}.
\end{equation}
By the holomorphic assumption, we have
\[
 s_0+\lambda+\frac{k}{2}\notin-\BZ_{\geq0}.
\]
Hence the character in \eqref{Eq: rank one exp} is nontrivial.
Thus the homology groups \eqref{Eq: GJ graded piece homology 02} vanish.
\end{proof}

Recall that $M=M_{n,m}$ and $U_t$ is the open subset introduced in Subsection~\ref{Subsec: parabolic stable Filtration}. Let $Z:=M\setminus U_t$ and $S_Z(M):=S(M)/S(U_t)$.
Using the above lemma and the parabolic stable filtration, we obtain the following corollary.

\begin{cort}\label{Cor: GJ closed boundary vanish}
Under the hypotheses of Proposition~\ref{Prop: GJ discrete series and ind},
\[
\oH_q^{\CS}\left(P_t, S_Z(M) \otimes\xi_{n,m} \otimes \delta_{P_t}^{-\frac{1}{2}} \otimeshat(\tau\boxtimeshat\sigma)\right)=0,
 \quad \forall q\geq0.
\]
\end{cort}

\begin{proof}
This follows from Lemmas~\ref{Lem: GJ graded piece vanishing} and \ref{Lem: homological filtration}.
\end{proof}

Now we are ready to prove Proposition~\ref{Prop: GJ discrete series and ind}.

\begin{proof}[Proof of Proposition~\ref{Prop: GJ discrete series and ind}]
Using Shapiro's lemma, we need to calculate
\[
 \oH_q^{\CS}\bigl(P_t,
       \Omega_{n,m}
       \otimes\delta_{P_t}^{-\frac{1}{2}}
       \otimeshat(\tau\boxtimeshat\sigma)\bigr).
\]
Consider the short exact sequence
\[
 0\longrightarrow S(U_t) \otimes\xi_{n,m}\longrightarrow \Omega_{n,m} \longrightarrow S_Z(M)  \otimes\xi_{n,m} \longrightarrow 0.
\]
Then the proposition follows from Proposition~\ref{Prop: GJ open piece} and Corollary~\ref{Cor: GJ closed boundary vanish}.
\end{proof}

We now apply Proposition~\ref{Prop: GJ discrete series and ind}
to study the vanishing of higher homological theta lifts. We have the following corollary.

\begin{cort}\label{Cor: block products higher vanish}
Let $\tau_j$ be relative discrete series of $G_{t_j}$,
with $\sum_{j=1}^r t_j=n\leq m$.  Suppose that every $L(s,\tau_j)$ is holomorphic at $s_0 = \frac{d(m-n)+1}{2}$. Then
\[
 \oH_q^{\CS}\bigl(G_n,\Omega_{n,m}\otimeshat
          (\tau_1\times\cdots\times\tau_r)\bigr)=0, \quad \forall q>0.
\]
\end{cort}

\begin{proof}
    We argue by induction on $r$. When $r=1$, this follows from Proposition~\ref{Prop: GJ discrete series and ind} by taking $t=n$.
    For $r>1$, using Proposition~\ref{Prop: GJ discrete series and ind} on the first block $\tau_1$ of $G_{t_1}$, we reduce to   
    \[
    \oH_q^{\CS}\bigl(G_{n-t_1},\Omega_{n-t_1,m-t_1}\otimeshat
              (\tau_2\times\cdots\times\tau_r)\bigr).
    \]
    Note that the remaining homology is computed for the pair
    \[
        (G_{n-t_1},G'_{m-t_1}),
    \]
    whose critical point is still
    \[
        \frac{d((m-t_1)-(n-t_1))+1}{2}=s_0.
    \]
    Then the induction hypothesis implies that the remaining factors vanish. This proves the induction step.
\end{proof}

Now we show that the higher homological theta lifts
of standard modules vanish.

\begin{prpt}\label{Prop: GJ standard mod vanishing}
Assume $n \leq m$. For every standard module $\Std$ of $G_n$,
\[
 \oH_q^{\CS}(G_n,\Omega_{n,m}\otimeshat \Std)=0, \quad \forall q>0.
\]
\end{prpt}

\begin{proof}
    Denote $\Std = \tau_1\times\cdots\times\tau_r$, where $\tau_j$ is a relative discrete series representation of $G_{t_j}$, with $\sum_{j=1}^r t_j=n\leq m$. Denote the exponent of $\tau_i$ by $\lambda_i$.
    
    We argue by induction on $r$. For $r=1$, if $t_1=1$, then this is proved in \cite[Corollary~4.4]{GX2026CWtheta}. If $t_1 = 2$, when $\lambda_1 \geq 0$, this is proved in Corollary~\ref{Cor: block products higher vanish}. When $\lambda_1 < 0$, note that the MVW-involution of $\tau_1$ has exponent $-\lambda_1>0$. Then this follows from the compatibility of homological theta lifting with the MVW-involution, see Proposition~\ref{Prop: MVW Schwartz homology}.

    For $r > 1$, if $\lambda_1 \geq 0$, then we have $L(s,\tau_1)$ is holomorphic at $s_0>0$.
    Using Proposition~\ref{Prop: GJ discrete series and ind}, we have
    \[
    \oH_q^{\CS}\left(G_n,\Omega_{n,m}\otimeshat\Std
    \right)
    \cong
    \Ind_{P'_{t_1}}^{G'_m}\left( \tau_1\boxtimeshat
    \oH_q^{\CS}\left( G_{n-t_1}, \Omega_{n-t_1,m-t_1}\otimeshat
    (\tau_2\times\cdots\times\tau_r) \right) \right),
    \]
    with the right-hand side vanishing by the induction hypothesis.

    If $\lambda_1<0$, then every $\lambda_j$ is negative. Note that the MVW involution of $\Std$ is
    \[
        \tau_r^\vee\times\cdots\times\tau_1^\vee,
    \]
    which is a standard module with positive exponents
    $-\lambda_r\geq\cdots\geq-\lambda_1$.  Thus the vanishing follows from Proposition~\ref{Prop: MVW Schwartz homology} and the first case.
\end{proof}

We now prove the main vanishing theorem of this subsection.

\begin{thm}\label{Thm: GJ irr higher vanishing}
Let $\pi$ be an irreducible representation of $G_n$.
If either $L(s,\pi)$ or $L(s,\pi^\vee)$ is holomorphic at $s=s_0$, then
\[
    \oH_q^{\CS}\left(G_n,\Omega_{n,m}\otimeshat\pi \right)=0, \quad \forall q>0.
\]
\end{thm}

\begin{proof}
We first assume that $L(s,\pi)$ is holomorphic at $s_0$. Let
\[
    \Std : =\tau_1\times\cdots\times\tau_r
\]
be the standard module of $\pi$.  
Note that
\[
    L(s,\pi)=\prod_{j=1}^rL(s,\tau_j).
\]
Since $L(s,\pi)$ is holomorphic at $s_0$, every $L(s,\tau_j)$ is also holomorphic at $s_0$.  
Taking the contragredient and the MVW-involution, we get the costandard embedding
\[
0\longrightarrow\pi\longrightarrow
I^-(\pi) := \tau_r\times\cdots\times\tau_1
\longrightarrow C \longrightarrow0.
\]
According to Corollary~\ref{Cor: block products higher vanish}, we have
\[
    \oH_q^{\CS}\left(G_n,\Omega_{n,m}\otimeshat I^-(\pi)\right)=0,
    \quad \forall q \geq 1.
\]
Note that every irreducible constituent of $C$ is a subquotient of
$I^-(\pi)$, then by Proposition~\ref{Prop: L factor divisibility}, its $L$-factor is also holomorphic at $s_0$.

We prove this proposition by a descending induction on the homological degree. When $q > \dim(G_n/K_n)$, this homology group always vanishes.

Assume that the proposition has been proved in all degrees $k$ with $k \geq q+1$. Using the induction hypothesis and the finite-length property of $C$, we have 
\[
    \oH_{q+1}^{\CS}\left( G_n,\Omega_{n,m}\otimeshat C \right)=0.
\]
Using the associated long exact sequence, we obtain
\[
\oH_{q+1}^{\CS}\left(G_n,\Omega_{n,m}\otimeshat C\right)
\longrightarrow
\oH_q^{\CS}\left(G_n,\Omega_{n,m}\otimeshat\pi\right)
\longrightarrow
\oH_q^{\CS}\left(G_n,\Omega_{n,m}\otimeshat I^-(\pi)\right).
\]
Thus 
$$
\oH_q^{\CS}\left(G_n,\Omega_{n,m}\otimeshat\pi\right) = 0.
$$
This finishes the induction step.

Now we assume that $L(s,\pi^{\vee})$ is holomorphic at $s_0$. Then the theorem follows from the first case by the MVW-involution, see Proposition~\ref{Prop: MVW Schwartz homology}.
\end{proof}

\subsection{Godement--Jacquet zeta integrals and full theta lifts}
In this subsection, we study the upward full theta lifts using the Godement--Jacquet theory. We assume $n \leq m$ in this subsection.

Let $\pi$ be an irreducible representation of $G_n$. By Theorem~\ref{Thm: FSX GJ}, for each $s\in\BC$, the normalized zeta integral $Z^\natural(-,-,-;s)$ gives rise to a nonzero continuous map
\begin{equation}\label{eq:square-valued-zeta}
\Omega_{n,n}\longrightarrow
\bigl(\pi\otimes\nu_{G_n}^{s-\frac{1}{2}}\bigr)
\boxtimeshat
\bigl(\pi^\vee\otimes\nu_{G'_n}^{\frac{1}{2}-s}\bigr).
\end{equation}
We extend this construction to the non-equal rank case,
following \cite[Section~4.2]{ChenRui2025homologicaltheta}.
For $\varphi\in S(M_{n,m})$ and $X\in M_{n,n}$, define
\[
    \varphi^\flat(X):=\varphi(X\mid0),\qquad
    Z^\natural(\varphi,\lambda,v;s)
    :=Z^\natural(\varphi^\flat,\lambda,v;s).
\]
Since the restriction map $\varphi\mapsto\varphi^\flat$ is continuous and surjective, the resulting form $Z^\natural(-,-,-;s)$ is continuous, holomorphic and nonzero for every $s\in\BC$.
The equivariant property of the normalized zeta integral is described in the following lemma.

\begin{lemt}\label{lem:zeta-morphism}
For every $s\in\BC$, the normalized zeta integral $Z^\natural(-,-,-;s)$ yields a nonzero element of
\[
\Hom_{G_n\times\ov{P'_n}}
\left(
\Omega_{n,m},\,
\bigl(\pi\otimes \nu_{G_n}^{s-s_0}\bigr)\boxtimeshat
\bigl(\pi^\vee \otimes \nu_{G'_n}^{-s+\frac{1}{2}}
\boxtimes \nu_{G'_{m-n}}^{\frac{dn}{2}}\bigr)
\right).
\]
By Frobenius reciprocity, this gives a nonzero element of
\[
\Hom_{G_n\times G'_m}
\left(
\Omega_{n,m},\,
\bigl(\pi \otimes \nu_{G_n}^{s-s_0}\bigr)\boxtimeshat
\Ind_{\ov{P'_n}}^{G'_m}
\bigl(\pi^\vee \otimes \nu_{G'_n}^{-s+s_0}\boxtimes\one_{m-n}\bigr)
\right).
\]
\end{lemt}

\begin{proof}
The same argument as in \cite[Lemma~4.2]{ChenRui2025homologicaltheta} applies.
The equivariant property follows directly from the definition, and the nonvanishing follows from Theorem~\ref{Thm: FSX GJ} with the surjectivity of restriction.
\end{proof}

Specializing the above construction to $s=s_0$, we obtain a nonzero $G_n\times G'_m$-morphism
\[
\Omega_{n,m}\longrightarrow
\pi\boxtimeshat\bigl(\one_{m-n}\times\pi^\vee\bigr).
\]
Pairing the $\pi$-factor with $\pi^\vee$, we get a nonzero $G_n\times G'_m$-morphism
\[
Z^\circ:\Omega_{n,m}\otimeshat\pi^\vee
\longrightarrow\one_{m-n}\times\pi^\vee,
\]
where $G_n$ acts trivially on the target. Explicitly,
\[
\left\langle Z^\circ(\varphi\otimes\lambda)(g'),v\right\rangle
=Z^\natural(\Omega_{n,m}(1,g')\varphi,\lambda,v;s_0),
\qquad g'\in G'_m,\quad v\in\pi.
\]
This further descends to a nonzero $G'_m$-morphism
\[
\overline Z^\circ:
\Theta_{n,m}(\pi)
=\bigl(\Omega_{n,m}\otimeshat\pi^\vee\bigr)_{G_n}
\longrightarrow\one_{m-n}\times\pi^\vee.
\]

Recall that $U_n$ is the open subset of matrices of rank $n$ in $M_{n,m}$. The inclusion $S(U_n)\hookrightarrow S(M_{n,m})$ induces a $G'_m$-morphism
\[
i:
\bigl(\xi_{n,m}\otimes S(U_n)\otimeshat\pi^\vee\bigr)_{G_n}
\longrightarrow\Theta_{n,m}(\pi).
\]
On the other hand, Proposition~\ref{Prop: rank open homology} gives an isomorphism between the source of $i$ and the target of $\overline Z^\circ$. We now give an explicit description of this isomorphism and compare it with $\overline Z^\circ\circ i$.

\begin{prpt}\label{prop:comparison}
The integral
\[
B(f\otimes\lambda)(g')
=\nu(g')^{\frac{dn}{2}}
\int_{G_n}f((g\mid0)g')\nu(g)^{\frac{dm}{2}}
\pi^\vee(g^{-1})\lambda\,dg
\]
induces a $G'_m$-equivariant topological isomorphism
\[
\overline B:
\bigl(\xi_{n,m}\otimes S(U_n)\otimeshat\pi^\vee\bigr)_{G_n}
\xrightarrow{\ \sim\ }\one_{m-n}\times\pi^\vee.
\]
Moreover, we have
\[
\overline Z^\circ\circ i
=\left.\frac{1}{L(s,\pi)}\right|_{s=s_0}\overline B.
\]
\end{prpt}

\begin{proof}
Using the description of the open orbit in the rank filtration
and the integral realization in
Lemma~\ref{Lem: GL action on coinv}, a direct calculation shows
that $\overline B$ realizes the degree-zero isomorphism in
Proposition~\ref{Prop: rank open homology}.

For $f\in S(U_n)$ and $g'\in G'_m$, the function $X\mapsto f((X\mid0)g')$ belongs to $S(G_n)$. Thus the corresponding unnormalized zeta integral is absolutely convergent for every $s\in\BC$.
It follows from the definitions of $Z^\circ$ and $B$ that
\[
\begin{aligned}
\langle Z^\circ(f\otimes\lambda)(g'),v\rangle
&=\left.\frac{1}{L(s,\pi)}\right|_{s=s_0}
\nu(g')^{\frac{dn}{2}}
\int_{G_n}f((g\mid0)g')
\langle\lambda,\pi(g)v\rangle\nu(g)^{\frac{dm}{2}}\,dg\\
&=\left.\frac{1}{L(s,\pi)}\right|_{s=s_0}
\langle B(f\otimes\lambda)(g'),v\rangle.
\end{aligned}
\]
\end{proof}

Combining the above comparison with Howe duality, we obtain the following result on full theta lifts.

\begin{thm}\label{big theta upwards, thm}
    Assume $n \leq m$. Let $\pi$ be an irreducible representation of $G_n$. If $L(s,\pi)$ or $L(s,\pi^{\vee})$ is holomorphic at $s_0=\frac{d(m-n)+1}{2}$, then 
    \[
    \Theta_{n,m}(\pi) \cong \begin{cases}
        \mathbf{1}_{m-n}\times \pi^{\vee}, \qquad \text{ if } L(s,\pi) \text{ is holomorphic at }s_0;  \\
        \pi^{\vee}\times \mathbf{1}_{m-n},  \qquad \text{ if } L(s,\pi^{\vee}) \text{ is holomorphic at }s_0 .
    \end{cases}
    \]
    Moreover, if $L(s,\pi)$ and $L(s,\pi^{\vee})$ are both holomorphic at $s_0$, then 
    $$\Theta_{n,m}(\pi) \cong \mathbf{1}_{m-n}\times \pi^{\vee} \cong \pi^{\vee}\times \mathbf{1}_{m-n}$$
    is irreducible.
\end{thm}

\begin{proof}
    We first consider the case when $L(s,\pi)$ is holomorphic at $s=s_0$. By Proposition~\ref{prop:comparison}, we have a commutative diagram
    \begin{equation}\label{commutative diagram eq}
                \begin{tikzcd}
\bigl(\xi_{n,m}\otimes S(U_n)\otimeshat\pi^\vee\bigr)_{G_n}\ar[r,"i"]\ar[dr,"\cong"]& \Theta_{n,m}(\pi) \ar[d,"\ov{Z}^{\circ}"]\\
 &\mathbf{1}_{m-n}\times \pi^{\vee}.
        \end{tikzcd} 
    \end{equation}
    Since $\ov{Z}^{\circ}\circ i$ is an isomorphism, $\ov{Z}^{\circ}$ is a split surjection. By Howe duality, $\Theta_{n,m}(\pi)$ is indecomposable. It follows that $\ov{Z}^{\circ}$ is an isomorphism.
    
    Now we consider the case when $L(s,\pi^\vee)$ is holomorphic at $s=s_0$. Using the MVW-involution, we obtain
    \[
        \Theta_{n,m}(\pi) \cong \Theta_{n,m}(\pi^\vee)^{c} \cong (\one\times\pi)^{c} \cong \pi^\vee\times\one,
    \]
    where the second equality follows from the first case.

    Finally, suppose that both $L(s,\pi)$ and $L(s,\pi^\vee)$ are holomorphic at $s=s_0$. Then
    \[
        \Theta_{n,m}(\pi)\cong\one_{m-n}\times\pi^\vee
        \cong\pi^\vee\times\one_{m-n}.
    \]
    Consider the quotient map
    \[
        \pi^\vee\times\one_{m-n}\twoheadrightarrow\theta_{n,m}(\pi).
    \]
    Taking contragredients and applying the MVW-involution,
    we obtain an embedding
    \[
        \theta_{n,m}(\pi)\hookrightarrow\one_{m-n}\times\pi^\vee.
    \]
    By Theorem~\ref{Thm: theta mult one}, $\theta_{n,m}(\pi)$ occurs with multiplicity one in $\Theta_{n,m}(\pi)$. Therefore, the composition
    \[
        \theta_{n,m}(\pi)\hookrightarrow\one_{m-n}\times\pi^\vee
        \cong\pi^\vee\times\one_{m-n}
        \twoheadrightarrow\theta_{n,m}(\pi)
    \]
    is nonzero, which means that $\theta_{n,m}(\pi)$ is a direct summand of $\Theta_{n,m}(\pi)$.
    By Howe duality, we conclude that
    \[
        \Theta_{n,m}(\pi)\cong\theta_{n,m}(\pi),
    \]
    i.e. $\Theta_{n,m}(\pi)$ is irreducible.
\end{proof}

\subsection{Downward theta lifting}
In this subsection, we use the results on upward lifts to study downward lifts. The result in this subsection also holds in $p$-adic cases, with ordinary homology in the smooth representation category replacing the Schwartz homology. We assume $n>m$ in this subsection.
\begin{prpt}\label{downward theta prop}
       Assume $n>m$. Let $\sigma$ be an irreducible representation of $G_{m}$, and let $\tau$ be a Casselman-Wallach representation of $G_{n-m}$. If $L(s,\sigma^{\vee})$ is holomorphic at $s_0$, then as representations of $G_m'$,
    \[
    \oH_i^{\CS}(G_n, \Omega_{n,m}\otimeshat (\tau\times \sigma))\cong \sigma\otimes \oH_i^{\CS}(G_{n-m},\tau),\qquad \forall i\geq 0.
    \] 
\end{prpt}
\begin{proof}
    By Shapiro's Lemma, 
    \[
    \oH_i^{\CS}(G_n, \Omega_{n,m}\otimeshat (\tau\times \sigma))\cong \oH_i^{\CS}(P_{n-m}, \Omega_{n,m}\otimeshat (\tau\boxtimeshat \sigma)\otimes \delta_{P_{n-m}}^{-\frac{1}{2}}).
    \]
    Through the decomposition
    \[
    M_{n,m}\cong M_{n-m,m}\oplus M_{m,m} \quad \begin{bmatrix}
        a\\
        b
    \end{bmatrix} \mapsto (a,b),
    \]
    we identify $\Omega_{n,m}$ with $\xi_{n,m}\cdot(S(M_{n-m,m})\otimeshat S(M_{m,m}))$. Then, there is a $P_{n-m}$-stable filtration:
    \begin{equation}\label{filtration down eq}
            0\lra \xi_{n,m}(S(M_{n-m,m})\otimeshat S(U_m))\lra \Omega_{n,m}\lra \xi_{n,m}(S(M_{n-m,m})\otimeshat  \CB_m)\lra 0,
    \end{equation}
    where $U_m$ is the open subset of matrices of rank $m$ in $M_{m,m}$, and $\CB_m:=S(M_{m,m})/S(U_m)$. 
    
    We first prove that
    \begin{equation}\label{boundary vanishing}
           \oH_i^{\CS}(P_{n-m}, (S(M_{n-m,m})\otimeshat  \CB_m)\otimeshat (\tau\boxtimeshat \sigma)\otimes \xi_{n,m}\otimes \delta_{P_{n-m}}^{-\frac{1}{2}})=0 
    \end{equation}
    for any integer $i$. Note that
    \[
    (\xi_{n,m}\otimes \delta_{P_{n-m}}^{-\frac{1}{2}})|_{G_{m}} = \nu^{\frac{d(n-2m)}{2}}.
    \]
    To prove~\eqref{boundary vanishing}, it suffices to show the first page of the Hochschild-Serre spectral sequence vanishes
    \[
    \oH_p^{\CS}(L_{n-m}, \wedge^q\n_{n-m}\otimes   (S(M_{n-m,m})\otimeshat  \CB_m)\otimeshat (\tau\boxtimeshat \sigma)\otimes \xi_{n,m}\otimes \delta_{P_{n-m}}^{-\frac{1}{2}})=0.
    \]
    By the Hochschild-Serre spectral sequence again, we turn to study
    \begin{equation}\label{G_m factor eq}
            \oH_k^{\CS}\left(G_m, (\CB_m\otimes \nu^{-\frac{dm}{2}})\otimeshat(\wedge^q\n_{n-m}\otimes \sigma)\otimes \nu^{\frac{d(n-m)}{2}}\right).
    \end{equation}
    We observe that the matrix coefficient of $G_m$ on $\n_{n-m}^{\vee}$ can be extended to a polynomial on $M_{m,m}$. Let $\kappa$ be an irreducible component of $\wedge^q\n_{n-m}\otimes \sigma$. Therefore, for $\lambda\in \kappa^{\vee}$ and $v\in \kappa$, there exist $\lambda_i\in \sigma^{\vee},v_i\in \sigma$ and polynomials $f_i$ on $M_{m,m}$ for $i=1,\cdots,r$ such that
    \[
    L(s,\kappa^{\vee})Z^{\natural}(\Phi,v,\lambda,s)=L(s,\sigma^{\vee})\sum_{i=1}^rZ^{\natural}(\Phi f_i, v_i,\lambda_i,s)\quad \forall \Phi\in S(M_{m,m})
    \]
    holds first for $\Re(s) \gg 0$, then meromorphically for $s\in \BC$ by meromorphic continuation. Since $L(s,\sigma^{\vee})$ is holomorphic at $s=s_0$, and $Z^{\natural}(-,-,-;s)$ is non-zero by Theorem~\ref{Thm: FSX GJ}, we obtain that $L(s,\kappa^{\vee})$ is also holomorphic at $s=s_0$. Hence, we can simply assume $q=0$. Observe that
    \[
    L\left(s,(\sigma\otimes \nu^{\frac{d(n-m)}{2}})^{\vee}\right)=L\left(s+\frac{d(m-n)}{2},\sigma^{\vee}\right),
    \]
   which is holomorphic at $s=\frac{1}{2}$. Then the homology group~\eqref{G_m factor eq} vanishes for any integer $k$ by the proof of Theorem~\ref{big theta upwards, thm} (the commutative diagram~\eqref{commutative diagram eq}) and higher homology vanishing (Proposition~\ref{Prop: rank open homology} and Theorem~\ref{Thm: GJ irr higher vanishing}).

    We then prove that as representations of $G_m'$,
    \begin{equation}\label{open iso eq}
        \oH_i^{\CS}(P_{n-m}, (S(M_{n-m,m})\otimeshat  S(U_m))\otimeshat (\tau\boxtimeshat \sigma)\otimes \xi_{n,m}\otimes\delta_{P_{n-m}}^{-\frac{1}{2}}) \cong\sigma\otimes \oH_i^{\CS}(G_{n-m},\tau).
    \end{equation}
By the Hochschild-Serre spectral sequence, we consider the $L_{n-m}$ representation
\[
\oH_q^{\CS}(N_{n-m}, S(M_{n-m,m})\otimeshat  S(U_m)).
\]
There is a $P_{n-m}\times G_m'$ equivariant isomorphism
\[
 S(M_{n-m,m})\otimeshat  S(U_m) \lra S(M_{n-m,m})\otimeshat  S(U_m) \quad f\mapsto( (a,b)\mapsto f(ab, b)),
\]
where on the right hand side, the $P_{n-m}\times G_m'$ action is given by
\[
( n\cdot f)(a,b):= f(a-n,b) \quad n\in  N_{n-m}\cong M_{n-m,m}
\]
and
\[
 ((g,g')\cdot f)(a,b):= f(g_1^{-1}a g_2, g_2^{-1}bg') \quad g=\begin{bmatrix}
     g_1 &\\
     & g_2
 \end{bmatrix}\in L_{n-m},g'\in G_m'.
\]
Therefore, on the right hand side of the isomorphism, we have
\[
\oH_q^{\CS}(N_{n-m}, S(M_{n-m,m})\otimeshat  S(U_m))\cong \begin{cases}
     S(U_m) & q=0\\
     0 & q>0,
\end{cases}
\]
with the identification for $q=0$ given by
\[
(S(M_{n-m,m})\otimeshat  S(U_m))_{N_{n-m}} \stackrel{\sim}{\lra} S(U_m) \quad f\mapsto (b\mapsto \int_{M_{n-m,m}} f(a,b) \, da).
\]
Under this identification, the $L_{n-m}\times G_m'$ action on $\varphi\in S(U_m)$ is given by
\[
((g,g')\cdot \varphi)(b)= \varsigma(g)\cdot\varphi(g_2^{-1}bg') \quad g=\begin{bmatrix}
     g_1 &\\
     & g_2
 \end{bmatrix}\in L_{n-m},g'\in G_m' ,
\]
where $\varsigma$ is a character of $L_{n-m}$ such that
\[
\varsigma\otimes\xi_{n,m}\otimes\delta_{P_{n-m}}^{-\frac{1}{2}} =\begin{cases}
    \mathbf{1} &\text{on } G_{n-m}\\
    \nu^{-\frac{dn}{2}}  &\text{on } G_{m}\\
    \nu^{\frac{dn}{2}}&\text{on } G_{m}'
\end{cases}.
\]
Therefore, the isomorphism~\eqref{open iso eq} follows from Proposition~\ref{Prop: rank open homology}. This implies the Proposition by the long exact sequence associated with~\eqref{filtration down eq}.
\end{proof}

Following Theorem~\ref{big theta upwards, thm}, Proposition~\ref{downward theta prop} can be applied to compute the non-zero downward full theta lifts with holomorphic assumption.
\begin{thm}\label{theta downward thm}
  Assume $n > m$. Let $\pi$ be an irreducible representation of $G_n$ such that $\sigma := \theta_{n,m}(\pi) \neq 0$. 
  If at least one of $L(s,\sigma)$ and $L(s,\sigma^\vee)$ is holomorphic at both $s_0$ and $1-s_0$, then
    \[
        \Theta_{n,m}(\pi) \cong \sigma.
    \]
    Moreover, if $L(s,\sigma)$ and $L(s,\sigma^{\vee})$ are both holomorphic at $1 - s_0$ and at least one of them is holomorphic at $s_0$, then
    \[
        \oH^{\CS}_i(G_n, \Omega_{n,m} \otimeshat \pi^{\vee}) \cong \sigma \otimes \oH^{\CS}_i(G_{n-m}, \mathbf{1}_{n-m}), \quad \forall i \geq 0.
    \]
\end{thm}

\begin{proof}
    By the MVW involution (Proposition~\ref{Prop: MVW Schwartz homology}), $\theta_{n,m}(\pi^{\vee})=\sigma^{\vee}$ and we may simply assume that the holomorphy condition holds for $L(s,\sigma)$. 

    By Howe duality, $\theta_{m,n}(\sigma)=\pi$. Since $L(s,\sigma)$ is holomorphic at $1-s_0$, by Theorem~\ref{big theta upwards, thm}, we have
    \[
    \Theta_{m,n}(\sigma)=\mathbf{1}_{n-m}\times \sigma^{\vee}\twoheadrightarrow \pi.
    \]
    Then Proposition~\ref{downward theta prop} shows that there is a surjection:
    \[
    \oH_0(G_n,\Omega_{n,m}\otimeshat (\mathbf{1}_{n-m}\times \sigma^{\vee}))\cong \sigma^{\vee} \twoheadrightarrow \oH_0(G_n,\Omega_{n,m}\otimeshat \pi)=\Theta_{n,m}(\pi^{\vee}).
    \]
    Therefore, $\Theta_{n,m}(\pi^{\vee})=\sigma^{\vee}$, which implies that $\Theta_{n,m}(\pi)=\sigma$ by the MVW involution. If in addition that $L(s,\sigma^{\vee})$ is holomorphic at $1-s_0$, then by Theorem~\ref{big theta upwards, thm}, 
    \[
    \Theta_{m,n}(\sigma)= \mathbf{1}_{n-m}\times\sigma^{\vee} \cong\pi,
    \]
    which implies the theorem by Proposition~\ref{downward theta prop} and the MVW involution.
\end{proof}

\begin{rremark}
   Assume $\mathrm{D}=\BH$ or $\mathrm{D}=\BC$. Let $\sigma$ be an irreducible representation of $G_m$. By the definition of L-factor~\eqref{Eq: LLC Weil L factors}, if $L(s,\sigma)$ is holomorphic at $s=s_1$, then it is also holomorphic at any $s=s_2$ such that $s_2-s_1\in \BZ_{\geq 0}$. In particular, when $n>m$, $L(s,\sigma)$ is holomorphic at $s_0$ can imply that $L(s,\sigma)$ is holomorphic at $1-s_0$. However, when $\mathrm{D}=\BR$, the assumption of holomorphy at $1-s_0$ is necessary. To illustrate this, consider the following example. Let $n=3$ and $m=2$. Let $\pi=\nu_2^{\frac{1}{2}}\times \nu^{-2}$. Then by Theorem~\ref{explicit small theta}, $\sigma=\theta(\pi)=LQ(\nu^2\times \nu^{-1})$, whose standard L-function $L(s,\sigma)$ is holomorphic at $s_0$ but has a pole at $1-s_0$. Moreover, one can compute that $\Theta(\pi)=\nu^2\times \nu^{-1}$, which is reducible.
\end{rremark}

\subsection{Applications}\label{Subsec: application}
In this subsection, we determine the full theta lifts of generic representations under~\eqref{assum on m} and of essentially tempered representations for $n \leq m$, which generalizes~\cite[Theorem 1.7]{FSX2018godement}. Since  $G_n$ is not quasi-split when $\mathrm{D}=\BH$, we introduce the notion of \emph{generic} by Local Langlands transfer.
\begin{dfnt}
    Let $\pi$ be an irreducible representation of $\GL_n(\BH)$ with Langlands parameter
    \[
    \phi: W_{\BR}\lra \GL_{2n}(\BC).
    \]
    It is called generic if the irreducible representation of $\GL_{2n}(\BR)$ whose Langlands parameter is $\phi$ is generic.
\end{dfnt}

Recall that we have fixed an ordered pair of integers $(n,m)$ and define $s_0:=\frac{d(m-n)+1}{2}$. Consider the following condition:
\begin{equation}\label{assum on m}
    \begin{cases}
       \text{ when } \mathrm{D}=\BR, \quad & m-n\in 2\BZ_{\geq 0}\, ,\\
       \text{ when } \mathrm{D}=\BC \text{ or } \BH, \quad&  m-n\in \BZ_{\geq 0}\, .
    \end{cases}
\end{equation}
\begin{prpt}\label{generic rep L-func}
  Assume that condition~\eqref{assum on m} holds. Let $\pi$ be an irreducible generic representation of $G_n$. Then $L(s,\pi)$ or $L(s,\pi^{\vee})$ is holomorphic at $s_0$.
\end{prpt}
We first treat the case $\mathrm{D}=F$. We shall use the following lemma, which generalizes~\cite[ Proposition 1.8]{FSX2018godement}.
\begin{lemt}\label{pole lem}
Assume that condition~\eqref{assum on m} holds. Let $\sigma_1, \sigma_2$ be irreducible representations of $\GL_{n_1}(F)$ and $\GL_{n_2}(F)$, respectively. Assume that  both $L(s,\sigma_1)$ and  $L(s,\sigma_2)$ have a pole at $s_0=\frac{d(m-n)+1}{2}$. Then the Rankin-Selberg L-function $L(s,\sigma_1\times \sigma_2)$ has a pole at $s=1$.
  \end{lemt}
  \begin{proof}
      By the compatibility of the local Langlands correspondence with standard and Rankin--Selberg $L$-functions, it suffices to consider the case where both $\sigma_1$ and $\sigma_2$ are relative discrete series.\\
      \textbf{Case 1: $n_1=n_2=1$.} Assume that 
      \begin{equation}\label{char form}
                \sigma_i=\chi^F_{k_i,\lambda_i}:=|\det|_{F}^{\lambda_i}\left( \frac{\det}{|\det|}\right)^{k_i},
      \end{equation}
      where $\lambda_i\in\BC$, $k_i\in\{0,1\}=\BZ/2\BZ$ when $F=\BR$ and $k_i\in\BZ$ when $F=\BC$. First, consider $F=\BR$. Then $L(s,\sigma_i)$ having a pole at $s_0$ implies that
      \[
      \frac{\lambda_i+k_i+s_0}{2}\in \BZ_{\leq 0}.
      \]
      Therefore,
      \[
      \frac{\lambda_1+\lambda_2+k_1+k_2+2s_0}{2}\in \BZ_{\leq 0}.
      \]
      Under the assumption~\eqref{assum on m}, we know that $2s_0-1\in 2\BZ_{\geq 0}$, hence 
      \[
      L(s,\sigma_1\times\sigma_2) =L(s,\sigma_1\otimes \sigma_2)
      \]
      has a pole at $s=1$. The case for $F=\BC$ is similar.\\
      \textbf{Case 2: $F=\BR$ and $n_1=2, n_2=1$.}  
      Under the local Langlands correspondence, the representation $\sigma_1$ corresponds to a representation of the Weil group $W_\BR$ of the form $\Ind_{\BC^\times}^{W_\BR} \chi^{\BC}_{k_1,\lambda_1}$, where $k_1\geq 1$. Write $\sigma_2\cong \chi^{\BR}_{k_2,\lambda_2}$  as in \eqref{char form}.
Then
\[
\frac{|k_1|}{2}+\lambda_1+s_0\in \BZ_{\leq 0}
\]
and
\[
k_2+\lambda_2+s_0\in 2\BZ_{\leq 0}.
\]
This implies that
\[
\frac{|k_1|}{2}+2s_0+\lambda_1+\lambda_2\in \BZ_{\leq 0}.
\]
Thus
\[
L(s,\sigma_1\times \sigma_2)=2(2\pi)^{-s-(\lambda_1+\lambda_2)-\frac{|k_1|}{2}}\Gamma(s+\lambda_1+\lambda_2+\frac{|k_1|}{2})
\]
has a pole at $s=1$.\\
 \textbf{Case 3: $F=\BR$ and $n_1=n_2=2$.} 
      Under the local Langlands correspondence, the representation $\sigma_i$ ($i=1,2$) corresponds to a representation of the Weil group $W_\BR$ of the form $\Ind_{\BC^\times}^{W_\BR} \chi^{\BC}_{k_i,\lambda_i}$, where $k_i\geq 1$ for $i=1,2$.
Then
\[
\frac{|k_i|}{2}+\lambda_i+s_0\in \BZ_{\leq 0} \quad \text{for } i=1,2,
\]
which implies that
\begin{equation}\label{pole case 3}
    \frac{|k_1+k_2|}{2}+2s_0+\lambda_1+\lambda_2\in \BZ_{\leq 0}.
\end{equation}
Consequently,
\[
\begin{aligned}
       \Ind_{\BC^\times}^{W_\BR} \chi^{\BC}_{k_1,\lambda_1}\otimes &\Ind_{\BC^\times}^{W_\BR} \chi^{\BC}_{k_2,\lambda_2}\cong \Ind_{\BC^\times}^{W_\BR} \left(\chi^{\BC}_{k_1,\lambda_1}\otimes (\Ind_{\BC^\times}^{W_\BR} \chi^{\BC}_{k_2,\lambda_2})|_{\BC^\times} \right)\\
   &\cong  \Ind_{\BC^\times}^{W_\BR} \chi^{\BC}_{k_1+k_2,\lambda_1+\lambda_2}\oplus \Ind_{\BC^\times}^{W_\BR} \chi^{\BC}_{k_1-k_2,\lambda_1+\lambda_2}.
\end{aligned}
\]
This implies that
\[
L(s,\sigma_1\times \sigma_2)=L(s,  \chi^{\BC}_{k_1+k_2,\lambda_1+\lambda_2})\cdot  L(s, \chi^{\BC}_{k_1-k_2,\lambda_1+\lambda_2})
\]
has a pole at $s=1$ since $L(s,  \chi^{\BC}_{k_1+k_2,\lambda_1+\lambda_2})$ has a pole at $s=1$ by \eqref{pole case 3} and the fact that $2s_0-1\in\BZ_{\geq 0}$.
  \end{proof}
\begin{proof}[Proof of Proposition~\ref{generic rep L-func}]
    When $\mathrm{D}=F$, it follows directly from Lemma~\ref{pole lem} and the same argument as in~\cite[Proof of Proposition 1.6, page 10]{FSX2018godement}. The quaternion case follows from the definition and the case of $\BR$ immediately.
\end{proof}

\begin{rremark}
    Proposition~\ref{generic rep L-func} is not true in general for $p$-adic groups when $m\neq n$. Let $F$ be a non-archimedean local field. For instance, let $m=4$ and 
    \[
    \pi=LQ(|\det|_F^{\frac{3}{2}}\times |\det|_F^{-\frac{3}{2}})
    \]
    be an irreducible generic representation of $\GL_2(F)$. Then $L(s,\pi)$ and $L(s,\pi^{\vee})$ both have a pole at $s_0=\frac{3}{2}$. 
\end{rremark}

An irreducible representation $\pi$ of $G_n$ is called \emph{essentially tempered} if there exists a real number $e(\pi)$ such that $\pi\otimes\nu_n^{-e(\pi)}$ is tempered.
Such a real number is unique and is called the \emph{exponent} of $\pi$.

\begin{prpt}\label{tempered L-function prop}
Assume $n \leq m$. Let $\pi$ be an essentially tempered representation of $G_n$. If $e(\pi)\geq 0$, then $L(s,\pi)$ is holomorphic at $s_0$. If $e(\pi)\leq 0$, then $L(s,\pi^{\vee})$ is holomorphic at $s_0$. 
\end{prpt}
\begin{proof}
	Note that an irreducible representation is tempered if and only if its Langlands parameter has a bounded image. Then, by the discussion in Subsection~\ref{Subsec: LLC}, an essentially tempered representation of $\GL_{n}(\BH)$ transfers to an essentially tempered representation of $\GL_{2n}(\BR)$, which allows us to assume $\mathrm{D}=F$. 	
	
	It is not hard to see that $L(s,\pi)$ is holomorphic for $\mathrm{Re}(s)>0$ when $\pi$ is a tempered representation of $\GL_n(F)$. The statement thus follows.
\end{proof}

According to Propositions~\ref{generic rep L-func},~\ref{tempered L-function prop} and Theorems~\ref{Thm: GJ irr higher vanishing},~\ref{big theta upwards, thm}, we have the following theorem.
\begin{thm}\label{big theta for generic and tempered thm}
    Assume $n \leq m$. Let $\pi$ be an irreducible representation of $G_n$ that is either generic (under assumption~\eqref{assum on m}) or essentially tempered. Then
    \[
        \oH_i^{\CS}(G_n, \Omega_{n,m}\widehat{\otimes} \pi) = 0 \quad \text{for all } i > 0.
    \]
    Moreover, at least one of the following two cases holds:
    \begin{equation}
        \begin{cases}
            \Theta_{n,m}(\pi) = \mathbf{1}_{m-n}\times \pi^{\vee}, & \text{if } L(s,\pi) \text{ is holomorphic at } s_0,\\
            \Theta_{n,m}(\pi) = \pi^{\vee}\times \mathbf{1}_{m-n}, & \text{if } L(s,\pi^{\vee}) \text{ is holomorphic at } s_0.
        \end{cases}
    \end{equation}
\end{thm}

By Howe duality, this theorem has the following corollary.
\begin{cort}\label{socle irr coro}
    Assume $n < m$. Let $\pi$ be an irreducible representation of $G_n$ that is either generic (under assumption~\eqref{assum on m}) or essentially tempered. Let $\chi$ be a character of $F^{\times}$, which we also regard as a character of $G_k$ via the reduced norm for any $k \in \BZ_{> 0}$.
    Then the following assertions hold for the induced representations $\chi\times\pi$ and $\pi\times\chi$ of $G_m$.
    \begin{enumerate}
        \item If $L(s,\chi\otimes\pi^\vee)$ is holomorphic at $s_0$, then $\chi\times\pi$ is cosocle irreducible and $\pi\times\chi$ is socle irreducible.

        \item If $L(s,\chi^{-1}\otimes\pi)$ is holomorphic at $s_0$, then $\pi\times\chi$ is cosocle irreducible and $\chi\times\pi$ is socle irreducible.
    \end{enumerate}
    Moreover, at least one of the above two holomorphy
    conditions is satisfied.
\end{cort}

\begin{proof}
Define the exact contravariant duality for a Casselman-Wallach representation $\tau$ of general linear groups:
\[
\BD(\tau):= (\tau^{\vee})^c,
\]
where $c$ denotes the MVW involution.
It is compatible with parabolic induction. Namely, when $\sigma$ and $\tau$ are irreducible,
\[
\BD(\tau\times \sigma)\cong \sigma\times \tau.
\]
Moreover, for any Casselman--Wallach representation $\tau$, we have $\mathrm{soc}(\BD(\tau)) \cong \mathrm{cos}(\tau)$ and $\mathrm{cos}(\BD(\tau)) \cong \mathrm{soc}(\tau)$.

Since $\chi\times \pi \cong \chi\otimes (\mathbf{1}_{m-n}\times \chi^{-1}\pi)$ and $\pi\times \chi \cong \chi\otimes (\chi^{-1}\pi\times \mathbf{1}_{m-n})$, it suffices to prove the corresponding assertions for $\mathbf{1}_{m-n}\times \chi^{-1}\pi$ and $\chi^{-1}\pi\times \mathbf{1}_{m-n}$. If $L(s,\chi\otimes \pi^{\vee})$ is holomorphic at $s_0$, then by Theorems~\ref{big theta upwards, thm} and~\ref{Thm: theta mult one}, the representation $\mathbf{1}_{m-n}\times \chi^{-1}\pi$ is cosocle irreducible. Consequently,
\[
  \BD(\mathbf{1}_{m-n}\times \chi^{-1}\pi) \cong \chi^{-1}\pi\times \mathbf{1}_{m-n}
\]
is socle irreducible. The second assertion follows by the same argument,
\end{proof}

\section{Quasi-projectivity of the Weil representation}\label{Sec: projective Weil rep}

In this section, we study the quasi-projectivity of the smooth Weil representation. The main result in this section is the following theorem.

\begin{thm}\label{Thm: quasi-projectivity}
    The smooth Weil representation $\Omega_{n,m}|_{G_n}$ is $G_n$-quasi-projective if and only if $m\geq 2n-1$.
\end{thm}

The two directions of the theorem will be proved separately in Theorems~\ref{Thm: quasi-projective bound} and \ref{Thm: non-quasi-projective bound}.

\subsection{Quasi-projectivity for \texorpdfstring{$m\geq 2n-1$}{m >= 2n-1}}
In this subsection, we show that if $m \geq 2n-1$, then $\Omega_{n,m}|_{G_n}$ is $G_n$-projective.
We first study the projectivity of the algebraic Weil representation, and then deduce the quasi-projectivity of the smooth Weil representation by comparing algebraic and smooth full theta lifts. 

We use the same notation as in Section~\ref{Sec: alg theta}. Recall from~\eqref{compact theta} that
\[
    \Omega^{alg}|_{K' \times \widetilde{M}}
    \cong \bigoplus_{\gamma\in\widehat{K'}} \gamma \boxtimes F_{\gamma},
\]
where $F_{\gamma}$ is the irreducible lowest weight module with lowest weight space $E_{\gamma}$ whenever $\gamma$ occurs in $\Omega^{alg}$.
We first recall the following result of Lang.

\begin{lemt}[Section 4, \cite{Lang2020ProjectiveWeilRep}]
    When $m\geq 2n-1$, $\RU(\widetilde{\m})\otimes_{\RU(\widetilde{\q})} E_{\gamma}$ is an irreducible $(\widetilde{\m},\widetilde{J})$-module for every $\gamma\in\widehat{K'}$ occurring in $\Omega^{\mathrm{alg}}$.
\end{lemt}

As a consequence, we obtain the following proposition.

\begin{prpt}\label{Prop: alg weil proj}
    When $m\geq 2n-1$, $\Omega^{alg}_{n,m}|_{(\g_n, K_n)}$ is a projective $(\g,K)$-module.
\end{prpt}

\begin{proof}
    By the above lemma, for every $\gamma\in\widehat{K'}$ occurring in $\Omega^{alg}$, we have
    \[
        F_{\gamma}\cong
        \RU(\widetilde{\m})\otimes_{\RU(\widetilde{\q})} E_{\gamma}.
    \]
    Therefore, by Lemma~\ref{restriction iso cover lem},
    as a $(\g,K)$-module,
    \[
        F_{\gamma}\cong
        \RU(\g)\otimes_{\RU(\k)}\tau(\gamma)|_K,
    \]
    which is projective by Frobenius reciprocity.
    The proposition now follows from~\eqref{compact theta}.
\end{proof}

We now turn to the quasi-projectivity of the smooth Weil representation. We first reduce the problem to the vanishing of the first homological theta lifts of irreducible representations.

\begin{lemt}\label{reduce lem}
    Suppose that
    \[
        \oH_1^{\CS}(G_n,\Omega_{n,m}\otimeshat\pi)=0
    \]
    for every irreducible representation $\pi$ of $G_n$.
    Then $\Omega_{n,m}|_{G_n}$ is $G_n$-quasi-projective.
\end{lemt}

\begin{proof}
    It suffices to show that
    \[
        \oH_i^{\CS}(G_n,\Omega_{n,m}\otimeshat\pi)=0,
        \quad \forall i\geq 1,
    \]
    for every irreducible representation $\pi$ of $G_n$.
    We argue by induction on $i$. The case $i=1$ holds by assumption.
    Consider the short exact sequence
    \begin{equation}\label{seq pi}
        0\lra\kappa\lra\Std(\pi)\lra\pi\lra 0,
    \end{equation}
    where $\Std(\pi)$ is the standard module of $\pi$.
    By Proposition~\ref{Prop: GJ standard mod vanishing} and the associated long exact sequence, we have
    \[
        \oH_{i+1}^{\CS}(G_n,\Omega_{n,m}\otimeshat\pi)
        \cong
        \oH_i^{\CS}(G_n,\Omega_{n,m}\otimeshat\kappa),
        \quad \forall i\geq 1.
    \]
    Note that the right-hand side vanishes by the induction hypothesis. This proves the induction step.
\end{proof}

The following lemma allows us to deduce the vanishing of the first homological theta lifts in the smooth setting from that in the algebraic setting.

\begin{lemt}\label{vanishing-lem}
    Suppose that the following two conditions hold.
    \begin{enumerate}
        \item For every irreducible representation $\pi$ of $G_n$,
        \[
            \oH_1(\g,K;\Omega^{alg}_{n,m}\otimes\pi^{\alg})=0.
        \]

        \item For every standard module $\Std$ of $G_n$,
        the natural map
        \[
            \Theta_{n,m}^{\alg}(\Std^\vee)
            \lra\Theta_{n,m}(\Std^\vee)^{\alg}
        \]
        is an isomorphism.
    \end{enumerate}
    Then for every irreducible representation $\pi$ of $G_n$, we have
    \[
        \oH_1^{\CS}(G_n,\Omega_{n,m}\otimeshat\pi)=0.
    \]
\end{lemt}

\begin{proof}
    Let $\pi$ be an irreducible representation of $G_n$. Consider the short exact sequence~\eqref{seq pi}.
    Comparing the associated long exact sequences in the algebraic and smooth settings, we obtain the following commutative diagram with exact rows.
    \[
    \begin{tikzcd}[column sep=small]
        \oH_1(\g,K;\Omega^{alg}_{n,m}\otimes\Std(\pi)^{\alg})
        \ar[r]\ar[d,"f_1"]
        &
        \oH_1(\g,K;\Omega^{alg}_{n,m}\otimes\pi^{\alg})
        \ar[r]\ar[d,"f_2"]
        &
        \Theta_{n,m}^{\alg}(\kappa^\vee)
        \ar[r]\ar[d,"f_3"]
        &
        \Theta_{n,m}^{\alg}(\Std(\pi)^\vee)
        \ar[d,"f_4"]
        \\
        \oH_1^{\CS}(G_n,\Omega_{n,m}\otimeshat\Std(\pi))^{\alg}
        \ar[r]
        &
        \oH_1^{\CS}(G_n,\Omega_{n,m}\otimeshat\pi)^{\alg}
        \ar[r]
        &
        \Theta_{n,m}(\kappa^\vee)^{\alg}
        \ar[r]
        &
        \Theta_{n,m}(\Std(\pi)^\vee)^{\alg}.
    \end{tikzcd}
    \]
    By Proposition~\ref{Prop: GJ standard mod vanishing}, we have
    \[
        \oH_1^{\CS}(G_n,\Omega_{n,m}\otimeshat\Std(\pi))=0.
    \]
    Thus $f_1$ is surjective.
    Moreover, $f_3$ is surjective by~\eqref{Eq: natural comparison}, and $f_4$ is an isomorphism by the second assumption. Thus, $f_2$ is surjective by the five lemma.
    Using the first assumption, we have
    \[
        \oH_1^{\CS}(G_n,\Omega_{n,m}\otimeshat\pi)^{\alg}=0,
    \]
    and the lemma follows.
\end{proof}

We are now ready to prove the main result of this subsection.

\begin{thm}\label{Thm: quasi-projective bound}
    Assume $m\geq 2n-1$.
    Then the smooth Weil representation $\Omega_{n,m}|_{G_n}$
    is $G_n$-quasi-projective.
\end{thm}

\begin{proof}
    By Proposition~\ref{Prop: alg weil proj}, we have
    \[
        \oH_1(\g,K;\Omega^{alg}_{n,m}\otimes\pi^{\alg})=0
    \]
    for every irreducible representation $\pi$ of $G_n$.

    On the other hand, by Proposition~\ref{Prop: GJ standard mod vanishing}, for every standard module $\Std$ of $G_n$, we have
    \[
        \oH_i^{\CS}(G_n,\Omega_{n,m}\otimeshat\Std)=0,
        \quad\forall i\geq 1.
    \]
    Therefore, by Proposition~\ref{Prop: comparison smooth alg theta}, the natural map
    \[
        \Theta_{n,m}^{\alg}(\Std^\vee)
        \lra\Theta_{n,m}(\Std^\vee)^{\alg}
    \]
    is an isomorphism.
    Thus both conditions in Lemma~\ref{vanishing-lem} are satisfied. The theorem now follows from Lemmas~\ref{vanishing-lem} and~\ref{reduce lem}.
\end{proof}

\subsection{Non-quasi-projectivity for \texorpdfstring{$m\leq 2n-2$}{m <= 2n-2}}
In this subsection, we show that if $m \leq 2n-2$, then $\Omega_{n,m}|_{G_n}$ is not $G_n$-quasi-projective.

We first consider the case when $m < n$. By the explicit theta correspondence, there exists $\pi \in \Irr(G_n)$ such that 
\[
\oH_0^{\CS}\left(G_n,\Omega_{n,m}\otimeshat \pi\right) \neq 0.
\]
According to Theorem~\ref{Thm: rank EP}, the Euler--\poin characteristic vanishes, thus we have
\[
    \oH_j^{\CS}(G_n,\Omega_{n,m}\otimeshat\pi)\neq 0
\]
for some $j>0$. 
Therefore, $\Omega_{n,m}|_{G_n}$ is not $G_n$-quasi-projective.

Now we consider the case when $2\leq n\leq m\leq2n-2$.
Let
\begin{equation}\label{non-proj chara eq}
  \chi_{n,m}:=\nu_n^{\frac{d(m-2n+2)}{2}}.  
\end{equation}
Using the rank filtration, we will show that some higher homological theta lift of $\chi_{n,m}$ is nonzero. We use the same notation as in Subsection~\ref{Subsec: rank filtration}.

The related homology group of the open piece has been calculated in Proposition~\ref{Prop: rank open homology}. We now consider the boundary terms.

\begin{lemt}\label{Lem: Character closed grading piece}
For $0\leq i<n$, $k\geq0$ and $j\geq0$, as a representation of $G'_m$
\[
\oH_j^{\CS}\bigl(G_n, \xi_{n,m}\otimes S(R_i,\CE_i^k)\otimes\chi_{n,m}\bigr)
\cong
\begin{cases}
\nu_{m-n+1}^{\frac{d}{2}}\times\nu_{n-1}^{\frac{d(m-2n+1)}{2}},
&i=n-1,\ k=0,\ j=0,1;\\
0,&\text{otherwise}.
\end{cases}
\]
\end{lemt}

\begin{proof}
    Using the rank filtration and Lemma~\ref{Lem: homology commute ind}, it suffices to consider
    \[
    \begin{aligned}
    \oH_j^{\CS}\bigl(G_n,
    \xi_{n,m}\otimes S(R_i,\CE_i^k)\otimes\chi_{n,m}\bigr)
    &\cong \oH_j^{\CS}\bigl(G_n,
    \xi_{n,m}\otimes \ind_{P_i\times\ov{P'_i}}^{G_n\times G'_m} \bigl(\rho_i\otimes \CE_{i,0}^k  \bigr)\otimes\chi_{n,m}\bigr)
    \\
    &\cong \ind_{\ov{P'_i}}^{G'_m}\Bigl(\oH_j^{\CS}\bigl(P_i,\rho_i\otimes\CE_{i,0}^k\otimes\delta_{P_i}^{-1}\otimes\nu_{G_n}^{-\frac{dm}{2}} \otimes\chi_{n,m}\bigr) \otimes \nu_{G'_m}^{\frac{dn}{2}} \Bigr).
    \end{aligned}
    \]
    Using the Hochschild-Serre spectral sequence, we now calculate
    \[
    \oH_b^{\CS}\bigl(G_i\times G_{n-i},\wedge^e(\n_i) \otimes\CE_{i,0}^k \otimes \rho_i \otimes \delta_{P_i}^{-1}\otimes \nu_{G_n}^{-\frac{dm}{2}} \otimes\chi_{n,m}\bigr).
    \]
    Note that
    \[
    (\delta_{P_i}^{-1}\otimes\nu_{G_n}^{-\frac{dm}{2}} \otimes\chi_{n,m})|_{G_i \times G_{n-i}}
    =\nu_{G_i}^{d(i-2n+1)}\boxtimes\nu_{G_{n-i}}^{d(i-n+1)}.
    \]
    We take a filtration on $\wedge^e(\n_i)$ such that each graded piece is an irreducible representation of $G_i\times G_{n-i}$, denoted by $F^e_{i,1} \boxtimes F^e_{i,2}$. Using the \kun formula, we reduce to studying
    \[
    \oH_p^{\CS}\bigl(G_i,F^e_{i,1} \otimes \rho_i \otimes \nu_{G_i}^{d(i-2n+1)}\bigr) \otimes
    \oH_q^{\CS}\bigl(G_{n-i},F^e_{i,2} \otimes\CE_{i,0}^k \otimes \nu_{G_{n-i}}^{d(i-n+1)}\bigr).
    \]
    Let
    \[
    A_{n-i}:=\{aI_{n-i}\mid a\in\BR_{>0}^{\times}\}
    \subset G_{n-i}.
    \]
    This subgroup acts on $\CE_{i,0}^k$ by $a\mapsto a^{-k}$, and on $\wedge^e(\n_i)$ (hence on $F^e_{i,2}$) by $a\mapsto a^{-e}$.
    Thus its action on $F^e_{i,2} \otimes\CE_{i,0}^k \otimes \nu_{G_{n-i}}^{d(i-n+1)}$ is 
    \[
    aI_{n-i} \mapsto a^{\,d^2[F:\BR](n-i)(i-n+1)-e-k},
    \]
    which is non-trivial unless $i=n-1$ and $e=k=0$. Thus, we know that
    \[
    \oH_j^{\CS}\bigl(G_n,
    \xi_{n,m}\otimes S(R_i,\CE_i^k)\otimes\chi_{n,m}\bigr) = 0
    \]
    unless $i=n-1$ and $k=0$.

    For the case when $i=n-1$ and $k=0$, using the above analysis, we have
    \[
    \oH_j^{\CS}(P_{n-1},\rho_{n-1}\otimes\delta_{P_{n-1}}^{-1}\otimes\nu_{G_n}^{-\frac{dm}{2}} \otimes\chi_{n,m})
    \cong
    \begin{cases}
        \nu_{G'_{n-1}}^{-dn}, & j=0,1;\\
        0, & j \geq 2.
    \end{cases}
    \]
    The lemma now follows from these calculations.
\end{proof}

Recall that $M=M_{n,m}$ and $U_n$ is the open subset of matrices of rank $n$. Let $Z:=M\setminus U_n$ and $S_Z(M):=S(M)/S(U_n)$.
Using the above lemma and the rank filtration, we obtain the following corollary.

\begin{cort}\label{Lem: Character closed piece}
As a representation of $G'_m$,
\[
\oH_a^{\CS}(G_n,\xi_{n,m}\otimes S_Z(M)\otimes\chi_{n,m})
\cong
\begin{cases}
\nu_{m-n+1}^{\frac{d}{2}}\times\nu_{n-1}^{\frac{d(m-2n+1)}{2}},&a=0,1;\\
0,&a\geq2.
\end{cases}
\]
\end{cort}

\begin{proof}
    According to Lemmas~\ref{Lem: Character closed grading piece} and \ref{Lem: homological filtration}, for $0 \leq i <n$, we have
    \[
    \oH_j^{\CS}\bigl(G_n, \xi_{n,m}\otimes  S_{R_i}(U_i)\otimes\chi_{n,m}\bigr)
    \cong
    \begin{cases}
    \nu_{m-n+1}^{\frac{d}{2}}\times\nu_{n-1}^{\frac{d(m-2n+1)}{2}},
    &i=n-1,\ j=0,1;\\
    0,&\text{otherwise}.
    \end{cases}
    \]
    Note that we have the filtration
    \[
    S_Z(M)=S(U_0)/S(U_n)\supset\cdots
    \supset S(U_{n-1})/S(U_n)\supset0
    \]
    with graded pieces $S_{R_i}(U_i)$.
    Now the corollary follows from the associated long exact sequence.
\end{proof}

Using the homology calculations for the open piece and the boundary term, we obtain the following nonvanishing result.

\begin{prpt}\label{Prop: character nonvanishing homology}
For $2\leq n\leq m\leq2n-2$, we have
\[
\oH_1^{\CS}(G_n,\Omega_{n,m}\otimes\chi_{n,m})\neq0.
\]
\end{prpt}

\begin{proof}
Using the rank filtration, we have the short exact sequence
\[
0\longrightarrow S(U_n) \otimes \xi_{n,m} \longrightarrow \Omega_{n,m} \longrightarrow S_Z(M) \otimes \xi_{n,m} \longrightarrow0.
\]
Tensoring by $\chi_{n,m}$ and taking homology, we obtain
\[
0\longrightarrow
\oH_1^{\CS}(G_n,\Omega_{n,m}\otimes\chi_{n,m})
\longrightarrow
\nu_{m-n+1}^{\frac{d}{2}}\times\nu_{n-1}^{\frac{d(m-2n+1)}{2}}
\xrightarrow{\partial}\one_{m-n}\times\chi_{n,m} \longrightarrow \cdots.
\]
Here, we have used Proposition~\ref{Prop: rank open homology} and Corollary~\ref{Lem: Character closed piece}.
According to \cite[Theorem 1.1]{Gourevitch2017degenerate} and \cite[Theorem~3.13.1]{Lee2007quaternion}, $\mathbf{1}_{m-n} \times \chi_{n,m}$ is irreducible, while $\nu_{m-n+1}^{\frac{d}{2}}\times\nu_{n-1}^{\frac{d(m-2n+1)}{2}}$ is reducible, thus the connecting map $\partial$ must have a non-trivial kernel, which means that
$$
\oH_1^{\CS}\left(
    G_n,\Omega_{n,m}\otimes\chi_{n,m}
\right) \neq 0.
$$
\end{proof}

Combining the above proposition with the case $n>m$ considered at the beginning of this subsection, we obtain the following theorem.

\begin{thm}\label{Thm: non-quasi-projective bound}
    Assume $m\leq 2n-2$. Then the smooth Weil representation $\Omega_{n,m}|_{G_n}$ is not $G_n$-quasi-projective.
\end{thm}

\appendix
\section{Branching Laws of compact classical groups}\label{com-app}
In this appendix, we prove results on branching laws for compact classical groups, which are needed to prove Proposition~\ref{Prop: comparison smooth alg theta}. We first introduce some notations that will be freely used in this appendix. Let $\mathscr{P}(n)$ be the set of partitions of $n$. And let $\mathscr{P}:=\cup_{n\geq 0} \mathscr{P}(n)$ be the set of partitions, where $\mathscr{P}(0)=\{\emptyset\}$.
\subsection{Unitary group}\label{unitary group sec appendix}
The irreducible finite dimensional representation of $\RU(m)$ can be parametrized by a non-increasing $m$-tuple of integers:
\[
\gamma= (a_1,\dots,a_m),
\]
which corresponds to the highest weight. 

\begin{rremark}
    A partition $\lambda\in \mathscr{P}$ will be regarded as a representation of $\RU(m)$ for any $m\geq \ell(\lambda)$ by adding some zeros if necessary. Conversely, if $a_m\geq 0$, $\gamma$ will correspond to a partition. Given $\lambda,\mu,\eta\in \mathscr{P}$, the \textbf{Littlewood-Richardson coefficient} is defined by
    \[
    c^{\lambda}_{\mu,\eta}:= \dim \Hom_{\RU(m)}(\eta\otimes \mu, \lambda),
    \]
    where $m\geq \max \{\ell(\lambda),\ell(\mu),\ell(\eta)\}$. It is well-known that the definition is independent of the choice of $m$.
\end{rremark}

By Weyl's branching law, the restriction of $\gamma$ to $\RU(m-1)$ has an irreducible component $\lambda=(b_1,\dots ,b_{m-1})$ if and only if $\lambda$ \textbf{interlaces} $\gamma$, that is
\[
 a_1\geq b_1\geq a_2\geq b_2\geq \dots\geq b_{m-1}\geq a_m.
\]
Therefore, by induction on $n$, we obtain the following lemma.
\begin{lemt}\label{unitary trivial type}
    Let $n< m$ be two positive integers, and
    \[
    (a_1,\dots,a_{l},0,\dots,0,b_k,\dots,b_1)
    \]
    be an irreducible $\RU(m)$-representation, where $a_i$ are positive integers for $1\leq i\leq l $ and $b_j$ are negative integers for $1\leq j\leq k $. Then $\gamma^{\RU(m-n)}\neq 0$ if and only if $l \leq n$ and $k\leq n$.
\end{lemt}
Now we introduce some notation to simplify the parametrization.
For any 
\[\gamma=(a_1,\dots,a_{l},0,\dots,0,b_k,\dots,b_1)\in \widehat{\RU(m)},\]
it is determined by two partitions $\gamma^+:=(a_1,\dots,a_{l})$ and $\gamma^-:=(-b_1,\dots,-b_k)$. Hence, we simply denote $\gamma$ by $(\gamma^+,\gamma^-)$. Recall that when $\ell(\gamma^+)\leq n$ and $\ell(\gamma^-)\leq n$, the map in Proposition~\ref{computation of tau} is defined by
\begin{equation}\label{theta compact unitary}
    \tau:\gamma^{\vee}\mapsto (\gamma^+,0)\boxtimes (0,\gamma^-)\in \widehat{\RU(n)\times\RU(n)}.
\end{equation}
We use $\RU(n)^{\triangle}$ to denote the diagonal embedding of $\RU(n)$ into $\RU(n)\times \RU(n)$.
\begin{prpt}\label{K-type inclusion complex case}
   Assume $m>n$. Let $\gamma\in \widehat{\RU(m)}$ as in~\eqref{theta compact unitary}. If $\min\{\ell(\gamma^+),\ell(\gamma^-)\}\leq m-n$, then there is an isomorphism as representations of $\RU(n)$:
    \[
   \tau(\gamma^{\vee})|_{\RU(n)^{\triangle}} \cong \gamma^{\RU(m-n)}\ .
    \]
\end{prpt}

To convince the reader, we note that in some restricted cases, the proposition can be proved by formulas in~\cite[Theorems 2.1.1, 2.2.1]{HTW2005StableBranching}. To prove the proposition in general, we introduce the universal character of a pair of partitions $\lambda,\mu$ due to Koike(\cite{Koike1989universalcharacter},\cite{KT1990complex}), which extends the character theory when $\ell(\lambda)+\ell(\mu)>n$. 

Let $\Lambda:=\varprojlim \BC[x_1,\dots,x_m]^{S_m}$ be the projective limit of
\[
p_{m,n}: \BC[x_1,\dots,x_m]^{S_m} \lra \BC[x_1,\dots,x_n]^{S_n}, x_i\mapsto \delta_i x_i,
\]
where $\delta_i=1$ if $i\leq n$ and $\delta_i=0$ if $i>n$. It is called the universal character ring. 

 Koike defines a specialization map in~\cite[Section 2]{Koike1989universalcharacter}
    \[
    \Pi_n: \Lambda \otimes \Lambda \lra R(\RU(n)),
    \]
    where $R(\RU(n))$ is the character ring of $\RU(n)$, which we regard as a subring of $\BC[x_1^{\pm 1},\cdots,x_n^{\pm 1}]^{S_n}$, and $(x_1,\dots,x_n)$ is the coordinate of the diagonal Cartan subgroup. The restriction of $\Pi_n$ to $\Lambda\otimes \BC$, which is denoted by $\pi_n$, is simply taking $x_i=0$ for $i>n$
    
    Given two partitions $\lambda,\mu$, \cite[Definition 2.1]{Koike1989universalcharacter} defines $[\lambda,\mu]\in \Lambda \otimes \Lambda$. When $\mu=\emptyset$, $[\lambda,\mu]\in \Lambda\otimes \BC$ and is simply denoted by $[\lambda]$. It satisfies the following properties.
\begin{lemt} [\cite{Koike1989universalcharacter}, Definition 2.1, Proposition 2.2]\label{unitary universal character lem} Let $\lambda,\mu\in \mathscr{P}$.
\begin{enumerate}
\item If $\ell(\lambda)>n$, then $\pi_n([\lambda])=0$.
    \item
  When $n\geq \ell(\lambda)+\ell(\mu)$,
    \[
    \Pi_n([\lambda,\mu]) =\chi_{(\lambda,\mu)},
    \]
    where $\chi$ is the character function of $(\lambda,\mu)\in \widehat{\RU(n)}$.
\end{enumerate}
\end{lemt} 

\begin{proof}[Proof of Proposition~\ref{K-type inclusion complex case}] 
    By Lemma~\ref{unitary universal character lem} (2) and~\cite[Theorem 2.4]{Koike1989universalcharacter}, in $R(\RU(n))$:
    \[
    \chi_{(\gamma^+,0)}\cdot\chi_{(0,\gamma^-)}= \sum_{\lambda,\mu,\kappa \in \mathscr{P}} c_{\kappa,\lambda}^{\gamma^+} c_{\kappa, \mu}^{\gamma^-} \Pi_n([\lambda,\mu]).
    \]
    On the other hand, the branching law in~\cite[Proposition 2.6]{Koike1989universalcharacter} shows that when $m>n$,
    \begin{equation}\label{branching character}
        \begin{split}
           \chi_{\gamma}(x,y)&=\sum_{\alpha,\xi,\beta,\eta,\tau,\nu,\delta\in \mathscr{P}} c_{\alpha,\xi}^{\gamma^+} c_{\beta,\eta}^{\gamma^-} c_{\tau,\nu}^{\xi}c_{\tau,\delta}^{\eta} \Pi_n([\alpha,\beta])(x)\Pi_{m-n}([\nu,\delta])(y)\\
          & =\sum_{\alpha,\beta,\xi,\eta\in\mathscr{P}} c_{\alpha,\xi}^{\gamma^+} c_{\beta,\eta}^{\gamma^-} \Pi_n([\alpha,\beta])(x)\sum_{\tau,\nu,\delta\in\mathscr{P}}c_{\tau,\nu}^{\xi}c_{\tau,\delta}^{\eta}\Pi_{m-n}([\nu,\delta])(y).
        \end{split} 
    \end{equation}
  By~\cite[Theorem 2.4]{Koike1989universalcharacter} again, we have
\[
\pi_{m-n}([\xi])(y)\cdot \pi_{m-n}([\eta])(y^{-1})=\sum_{\tau,\nu,\delta\in\mathscr{P}}c_{\tau,\nu}^{\xi}c_{\tau,\delta}^{\eta}\Pi_{m-n}([\nu,\delta])(y).
  \]
Then, by Lemma~\ref{unitary universal character lem} (1), (2) and Schur's orthogonality, we have
\[
\int_{\RU(m-n)}\pi_{m-n}([\xi])(y)\cdot \pi_{m-n}([\eta])(y^{-1}) \, dy=\begin{cases}
    1 \quad \xi=\eta, \ell(\xi)\leq m-n\\
    0 \quad \text{otherwise}.
\end{cases}
\]
Therefore, when $\min\{\ell(\gamma^+),\ell(\gamma^-)\}\leq m-n$, equation~\eqref{branching character} yields
\[
  \chi_{\gamma^{\RU(m-n)}}(x)=\int_{\RU(m-n)}\chi_{\gamma}(x,y) \, dy= \sum_{\lambda,\mu,\kappa \in \mathscr{P}} c_{\kappa,\lambda}^{\gamma^+} c_{\kappa,\mu}^{\gamma^-} \Pi_n([\lambda,\mu])(x),
\]
which proves the Proposition.
 \end{proof}

\subsection{Orthogonal group}\label{App: orthogonal}
The irreducible finite dimensional representation of $\mathrm{O}(m)$ can be parametrized by a non-increasing $[\frac{m}{2}]$-tuple of non-negative integers with a sign:
\[
\gamma=(a_1,\dots,a_{[\frac{m}{2}]}; \epsilon), a_1\geq a_2\geq \dots\geq a_{[\frac{m}{2}]}\geq 0 \text{ and } \epsilon=\pm1.
\]
Moreover, 
\[
(a_1,\dots,a_{[\frac{m}{2}]}; \epsilon) \text{ and } (a_1',\dots,a_{[\frac{m}{2}]}'; \epsilon')
\]
corresponds to the same representation if and only if $m$ is even, 
\[
a_i=a_i' \text{ for } 1\leq i\leq \frac{m}{2}, a_{\frac{m}{2}}\neq0, \text{ and } \epsilon=-\epsilon'.
\]
See~\cite[Section 5.5.5]{GW2009SymRepInv} for more details. From now on, we always assume that $\epsilon=1$ when $m$ is even and $a_{\frac{m}{2}}\neq 0$. There is another way to parametrize irreducible representations by embedding $\mathrm{O}(m)$ into $\RU(m)$. Consider the subset of irreducible representations of $\RU(m)$ consisting of partitions
\[
^{\circ} \gamma=(a_1,\dots,a_m)
\]
such that $a_1^t+a_2^t\leq m$, where $(a_1^t,a_2^t,\cdots)$ is the transpose of the partition $^{\circ}\gamma$. There are exactly two cases.
\begin{enumerate}
    \item $a_1^t\leq [\frac{m}{2}]$, that is $^{\circ}\gamma=(a_1,\dots, a_{k},0,\dots,0)$, where $a_{k}\geq 1$ and $k\leq [\frac{m}{2}]$. Then the corresponding $\mathrm{O}(m)$ representation is $\gamma=(a_1,\dots,a_k,0,\dots,0; +1)$.
    \item  $a_1^t>  [\frac{m}{2}]$, that is 
    \[^{\circ}\gamma=(a_1,\dots, a_{k},\underbrace{1,\dots,1}_{\ell},0,\dots,0) \] such that $2k+\ell =m$ and $a_k\geq 1$. Then the corresponding $\mathrm{O}(m)$ representation is $\gamma=(a_1,\dots,a_k,0,\dots,0;-1)$.
\end{enumerate}
This correspondence $\gamma\leftrightarrow {}^{\circ}\gamma$ is defined by taking the unique $\mathrm{O}(m)$ irreducible submodule of $^{\circ}\gamma$ that contains the highest weight vector.

\begin{lemt}[{\cite[Proposition 10.1]{Proctor1994young}}]\label{Weyl braching law ortho}
    Let $\gamma$ be an irreducible $\mathrm{O}(m)$ representation. Then the restriction of $\gamma$ to $\mathrm{O}(m-1)$ contains irreducible component $\mu$ if and only if $^{\circ}\mu$ interlaces $^{\circ}\gamma$ .
\end{lemt}
Hence, similar as Lemma~\ref{unitary trivial type}, we have the following lemma.
\begin{lemt}\label{orthogonal trivial type}
    Let $\gamma$ be an irreducible $\mathrm{O}(m)$ representation. Then $\gamma^{\mathrm{O}(m-n)}\neq 0$ if and only if $\ell({}^{\circ}\gamma)\leq n$.
\end{lemt}
Let $\gamma\in\widehat{\mathrm{O}(m)}$ such that $\ell({}^{\circ}\gamma)\leq n$. Recall that the map in Proposition~\ref{computation of tau} is defined by
\begin{equation}\label{theta compact orthogonal}
     \tau: \gamma^{\vee}\cong\gamma\mapsto  ({}^{\circ}\gamma,0)\in \widehat{\RU(n)}.
\end{equation}
\begin{prpt}\label{K-type inclusion real case}
    Assume $m>n$. Let $\gamma\in\widehat{\mathrm{O}(m)}$ as in~\eqref{theta compact orthogonal}. If ${}^{\circ}\gamma^t_2\leq m-n$, then there is an isomorphism as representations of $\mathrm{O}(n)$:
    \begin{equation}\label{ortho-eq}
            \tau(\gamma^{\vee}) |_{\mathrm{O}(n)}\cong \gamma^{\mathrm{O}(m-n)}.
    \end{equation}
\end{prpt}
The proof of this Proposition and Proposition~\ref{symplectic case prop} involves universal character formalism. We recall necessary information here. In order to match the literature, we prefer to study the \textbf{algebraic representations} of \textbf{complex groups}, which is equivalent to study finite dimensional representations of corresponding compact real form. Let 
\[
A_m:=\begin{pmatrix} 0 & \dots & 0 & 1\\ 0 & \dots & 1 & 0\\ \vdots &  \iddots & \vdots & \vdots \\ 1 & \dots & 0 & 0\end{pmatrix}
\]
be an $m\times m$ matrix with anti-diagonal elements $1$. Then we realize 
\begin{enumerate}
       \item $\mathrm{O}_m(\BC)$ as the invariant subgroup of $\mathrm{GL}_m(\BC)$ with respect to the quadratic form defined by $A_m$.;
    \item $\Sp_{2m}(\BC)$ as 
    \begin{equation}\label{realization of symplectic group eq}
            \left\{ g\in\GL_{2m}(\BC) \bigg| g\begin{pmatrix}
        0 & I_m\\
        -I_m & 0
    \end{pmatrix} {}^t g=\begin{pmatrix}
        0 & I_m\\
        -I_m & 0
    \end{pmatrix} \right\}.
    \end{equation}
\end{enumerate}

Let $R(\mathrm{O}(m))$ and $R(\Sp(m))$ be the character ring of $\mathrm{O}_m(\BC)$ and $\Sp_{2m}(\BC)$. Given $\lambda\in\mathscr{P}$, Koike--Terada defines the universal symplectic character $[\lambda]_{\mathrm{Sp}} \in \Lambda$ in~\cite[Definition 2.1.1]{KT1987classical}. Consider the specialization map
\[
 \pi_m^{Sp}:= \mathrm{res}_{Sp} \circ \pi_{2m} : \Lambda \lra R^+(\GL_{2m}(\BC)) \lra R(\Sp(m)),
\]
where $\mathrm{res}$ is the restriction of the character function. 
\begin{lemt}[\cite{KT1987classical}, Proposition 2.4.1]\label{symplectic universal character lem}
Let $\lambda\in \mathscr{P}$. If $\ell(\lambda) \leq m$, then
\[
\pi_m^{Sp}\bigl([\lambda]_{\mathrm{Sp}}\bigr)
= \chi_\lambda,
\]
where $\chi_\lambda$ is the irreducible character of $\Sp_{2m}(\BC)$ with the highest weight $\lambda$.
\end{lemt}

For orthogonal groups, the specialization map is applied to ${}^{\circ}\gamma$ to fit the disconnected nature. Given a partition $\lambda$, in~\cite[Definition 2.1.1]{KT1987classical}, they define the universal character $[\lambda]_{\mathrm{O}}\in \Lambda$. We define the specialization map as follows:
    \[
    \pi_m^O:= \mathrm{res}_O\circ \pi_m: \Lambda \lra R^+(\GL_m(\BC)) \lra R(\mathrm{O}(m)).
    \]
    \begin{lemt}[\cite{KT1987classical}, Proposition 2.4.1]\label{orthogonal universal character lem}
Let $\gamma=(\lambda;\epsilon)$ be a partition with a signature. If  $\gamma$ is a parameter for an irreducible representation of $\mathrm{O}_m(\BC)$, then
    \[\chi_{\gamma}=\pi_m^O([\lambda]_{\mathrm{O}})\cdot \det^{\frac{1-\epsilon}{2}} =\pi_m^O([{}^{\circ}\gamma]_{\mathrm{O}}). \]
    \end{lemt}
    
\begin{proof}[Proof of Proposition~\ref{K-type inclusion real case}]
  Let $r:=m-n$. Let $V$ be an $r$-dimensional orthogonal subspace such that $\mathrm{O}_{r}(\BC) \subset \GL(V)$ and $\mathrm{O}_n(\BC) \subset \GL(V^{\perp})$. We adopt the following coordinates:
   \[
   (x,y)\in \GL(V^{\perp})\times \GL(V)\subset \GL_m(\BC).
   \]
   By the interrelation Theorem~\cite[Theorem 2.3.1, (4)]{KT1987classical}, in $\Lambda$ we have 
   \begin{equation}\label{interrelation orthogonal eq}
            [{}^{\circ}\gamma]
=
\sum_{\lambda,\delta\in\mathscr{P}}
c^{{}^{\circ}\gamma}_{2\delta,\lambda}
\, [\lambda]_{\mathrm{O}}.
   \end{equation}
   We apply $\pi_n^{O}$ to~\eqref{interrelation orthogonal eq}. Since $\ell({}^{\circ}\gamma) \leq n$, the universal character $[{}^{\circ}\gamma]$, specialized to $n$ variables, is the character of the irreducible $\GL_{n}(\BC)$-representation ${}^{\circ}\gamma$. Then restricting through the embedding $\mathrm{O}_{n}(\BC) \subset \GL_{n}(\BC)$, we obtain
\begin{equation}\label{specialized inter ortho eq}
    \chi_{{}^{\circ}\gamma}|_{\mathrm{O}_n(\BC)}
=
\sum_{\lambda,\delta\in\mathscr{P}}
c^{{}^{\circ}\gamma}_{2\delta,\lambda}
\, \pi_n^{O}
\bigl([\lambda]_{\mathrm{O}}\bigr).
\end{equation}

We now compute the other side. When $m>n$, the branching rule for orthogonal universal characters (\cite[equation (2.1)]{KT1990complex})  and Lemma~\ref{orthogonal universal character lem} imply:
\begin{equation*}
       \chi_{\gamma}(x,y)=\sum_{\beta,\lambda\in\mathscr{P}} c_{\beta,\lambda}^{{}^{\circ}\gamma}      \pi_n^{O}([\lambda]_{\mathrm{O}})(x)  \cdot \pi_r([\beta])(y).
\end{equation*}
By~\cite[Lemma 2.8]{PWZ2026Galois} and Lemma~\ref{unitary universal character lem} (1), we have
\[
\int_{\RO(r)} \pi_r([\beta])(y)\, dy=\begin{cases}
  1\quad    \beta= 2\xi, \ell(\beta)\leq r;\\
  0\quad \text{otherwise}.
\end{cases}
\]
Therefore, when ${}^{\circ}\gamma^t_2\leq m-n$, 
\[
\chi_{\gamma^{\RO_r(\BC)}}(x)=\sum_{\substack{\xi,\lambda\in\mathscr{P}\\ \ell(\xi)\leq r}} c_{2\xi,\lambda}^{{}^{\circ}\gamma}      \pi_n^{O}([\lambda]_{\mathrm{O}})(x)  =\sum_{\xi,\lambda\in\mathscr{P}} c_{2\xi,\lambda}^{{}^{\circ}\gamma}      \pi_n^{O}([\lambda]_{\mathrm{O}})(x),
\]
where the second identification follows from the fact that if $2\xi\subseteq {}^{\circ}\gamma$, then $\ell(\xi)\leq r$.
\end{proof}

\subsection{Symplectic group}\label{symplectic sec}
The symplectic group is defined as the isometry group of the positive definite Hermitian form over the Hamiltonian quaternion:
\[
\Sp(n):= \{g\in \GL_n(\BH)\mid  {}^tg g=I_n\}.
\]
Since the right $\BH$-space $\BH^n$ can be regarded as $2n$-dimensional complex vector space by $\BH=\BC\oplus  j\BC$, we identify $\GL_n(\BH)$ as a subgroup of $\GL_{2n}(\BC)$:
\[
  \left\{ \begin{pmatrix}
      X & -\ov{Y}\\
      Y & \ov{X}
  \end{pmatrix} \bigg| \, X,Y\in M_{n,n}(\BC) 
       \right\}\bigcap  \GL_{2n}(\BC).
\]
Under this identification, $\Sp(n)$ is identified with a subgroup of $\RU(2n)$: 
\begin{equation}\label{realization of sp eq}
    \left\{ \begin{pmatrix}
      X & -\ov{Y}\\
      Y & \ov{X}
  \end{pmatrix} \bigg| \, X,Y\in M_{n,n}(\BC) 
       \right\}\bigcap  \RU(2n)
\end{equation}
such that $\Sp(n)= \RU(2n)\cap \Sp_{2n}(\BC)$ when $\Sp_{2n}(\BC)$ is realized as~\eqref{realization of symplectic group eq}.

The irreducible finite dimensional representation of $\Sp(m)$ can be parameterized by a non-increasing $m$-tuple of non-negative integers:
\[
\gamma=(a_1,\cdots, a_m), \quad a_1\geq\cdots \geq a_m \geq 0.
\]
By~\cite[Theorem 8.1.5]{GW2009SymRepInv}, the restriction of $\gamma$ to $\Sp(m-1)$ has an irreducible component $\lambda=(b_1,\cdots,b_{m-1})$ if and only if
\begin{equation}\label{double interlace condition}
     a_i\geq b_i\geq a_{i+2},\text{ for } m-1\geq i\geq 1,
\end{equation}
where we set $a_{m+1}=0$. Note that if this condition~\eqref{double interlace condition} is satisfied, then $\ell(\gamma)\leq \ell(\lambda)+2$. Conversely, given $\gamma$, there always exists some $\lambda$ such that $\ell(\lambda)=\ell(\gamma)-2$ and the condition~\eqref{double interlace condition} is satisfied. Thus, by induction on $n$, we get the following Lemma.
\begin{lemt}\label{symplectic case lem}
    Let $\gamma$ be an irreducible $\Sp(m)$ representation. Then $\gamma^{\Sp(m-n)}\neq 0$ if and only if $\ell(\gamma)\leq 2n$.
 \end{lemt}
Let $\gamma\in \widehat{\Sp(m)}$ such that $\ell(\gamma)\leq 2n$. we consider the map 
\begin{equation}\label{symplectic case eq}
    \tau: \gamma\cong \gamma^{\vee} \longmapsto (\gamma, 0)\in\widehat{\RU(2n)}+m \mathbf{1}_{2n}.
\end{equation}
obtained in Proposition~\ref{computation of tau}. We remark that the restriction of the irreducible representation $m \mathbf{1}_{2n}= (\det)^m$ of $\RU(2n)$ to $\Sp(n)$ is trivial since $\Sp(n)$ is connected and semi-simple. The proof of the following Proposition is similar to Proposition~\ref{K-type inclusion real case} according to the so-called orthogonal–symplectic duality introduced in~\cite{KT1987classical}. 
\begin{prpt}\label{symplectic case prop}
    Assume $m>n$. Let $\gamma\in \widehat{\Sp(m)}$ as in~\eqref{symplectic case eq}. If $\ell(\gamma)\leq 2(m-n)+1$, then there is an isomorphism as representations of $\Sp(n)$:
    \[
    \tau(\gamma^{\vee})|_{\Sp(n)}\cong \gamma^{\Sp(m-n)}.
    \]
\end{prpt}
\begin{proof}
   Let $r=m-n$.  Let $V$ be an $2r$-dimensional symplectic subspace such that $\Sp_{2r}(\BC) \subset \GL(V)$ and $\Sp_{2n}(\BC) \subset \GL(V^{\perp})$. We adopt the following coordinates:
   \[
   (x,y)\in \GL(V^{\perp})\times \GL(V)\subset \GL_m(\BC).
   \]

The interrelation formula between the universal character $[\gamma]$ and the symplectic universal character is
\begin{equation}\label{interrelation symplectic eq}
    [\gamma]
=
\sum_{\lambda,\delta\in\mathscr{P}}
c^{\gamma}_{(2\delta)^t,\lambda}
\, [\lambda]_{\mathrm{Sp}},
\end{equation}
where $(2\delta)^t$ denotes the transpose of the even partition $2\delta$. See~\cite[Theorem 2.3.1]{KT1987classical}.

We apply $\pi_n^{Sp}$ to~\eqref{interrelation symplectic eq}. Since $\ell(\gamma) \leq 2n$, the universal character $[\gamma]$, specialized to $2n$ variables, is the character of the irreducible $\GL_{2n}(\BC)$-representation $(\gamma,0)$. Then, restricting through the embedding $\Sp_{2n}(\BC) \subset \GL_{2n}(\BC)$, we obtain
\begin{equation}\label{specialized inter eq}
    \chi_{(\gamma,0)}|_{\Sp_{2n}(\BC)}
=
\sum_{\lambda,\delta\in\mathscr{P}}
c^{\gamma}_{(2\delta)^t,\lambda}
\, \pi_n^{Sp}
\bigl([\lambda]_{\mathrm{Sp}}\bigr).
\end{equation}

We now compute the other side. When $m>n$, the branching rule for symplectic universal characters (\cite[Proof of Theorem 3.1]{KT1990complex}) with Lemma~\ref{symplectic universal character lem} implies:
\[
\chi_{\gamma}(x,y)= \sum_{\beta,\lambda\in\mathscr{P}} c_{\beta,\lambda}^{\gamma}  \pi_n^{Sp}([\lambda]_{\Sp})(x) \pi_{2r}([\beta])(y).
\]
By~\cite[Corollary~12.3.15]{GW2009SymRepInv}, when $\ell(\beta)\leq 2r$, the multiplicity of the symplectic model is given by
\[
\dim\Hom_{\Sp(r)}(\beta,\BC) = \begin{cases}
    1, & \text{if } \beta=(2\xi)^t \text{ for some partition } \xi,\\
    0, & \text{otherwise},
\end{cases}
\]
where $\beta$ is regarded as an irreducible representation of $\RU(2r)$. Therefore, when $\ell(\gamma)\leq 2(m-n)+1$, by Lemma~\ref{unitary universal character lem} (1), we obtain
\[
\begin{aligned}
    \chi_{\gamma^{\Sp_{2r}(\BC)}}(x)&=\sum_{\beta,\lambda\in\mathscr{P}} c_{\beta,\lambda}^{\gamma}  \pi_n^{Sp}([\lambda]_{\Sp})(x) \int_{\Sp(r)}\pi_{2r}([\beta])(y) \, dy\\
&=  \sum_{\substack{\xi,\lambda\in\mathscr{P}\\ \ell((2\xi)^t)\leq 2r}} c_{(2\xi)^t,\lambda}^{\gamma}  \pi_n^{Sp}([\lambda]_{\Sp})(x) =\sum_{\xi,\lambda\in\mathscr{P}} c_{(2\xi)^t,\lambda}^{\gamma}  \pi_n^{Sp}([\lambda]_{\Sp})(x),
\end{aligned}
\]
where the second equality follows from the fact that if $(2\xi)^t\subseteq {}^{\circ}\gamma$, then $\ell((2\xi)^t)\leq 2r$.
\end{proof}

\printbibliography

\end{document}